\documentclass[11pt]{amsart}
\usepackage{amssymb}
\usepackage[margin=1.1in]{geometry}
\usepackage{enumitem}
\newtheorem{theorem}{Theorem}[section]
\newtheorem{proposition}[theorem]{Proposition}
\newtheorem{lemma}[theorem]{Lemma}
\newtheorem{corollary}[theorem]{Corollary}
\theoremstyle{definition}
\newtheorem{definition}[theorem]{Definition}
\newtheorem{example}[theorem]{Example}

\theoremstyle{remark}
\newtheorem{remark}[theorem]{Remark}
\numberwithin{equation}{section}
\newcommand{\N}{\mathbb N}
\newcommand{\C}{\mathbb C}
\newcommand{\T}{\mathbb T}
\DeclareMathOperator{\tr}{tr}
\DeclareMathOperator{\supp}{supp}
\DeclareMathOperator{\spn}{span}
\DeclareMathOperator{\cl}{cl}
\title[Cyclically nuclear operators on Banach $C(K)$-modules]{Cyclically compact and cyclically nuclear disjointness preserving operators on Banach $C(K)$-modules}
\author{H. Duru}
\address{Department of Mathematics, Faculty of Science, Istanbul University, Istanbul, Turkiye}
\email{hduru@istanbul.edu.tr}
\author{A. Kitover}
\address{Department of Mathematics, Community College of Philadelphia, Philadelphia, PA 19130, USA}
\email{akitover@ccp.edu}
\author{M. Orhon}
\address{Department of Mathematics and Statistics, University of New Hampshire, Durham, NH 03824, USA}
\email{mo@unh.edu}
\date{December 5, 2026}

\begin{document}
\begin{abstract}
Let $T$ be a disjointness preserving operator between Banach $C(K)$-modules $X$ and $Y$. We study when properties of the restrictions of $T$ to the cyclic subspaces $X(x)$ of $X$ pass to $T$. For finitely generated modules, cyclic compactness implies compactness. For nuclearity the answer depends on the target of the restrictions. If each $T|_{X(x)}$ is only required to be nuclear as an operator into $Y$, the answer is negative: for central operators $D_\lambda$ on the Kalton--Peck space $Z_2$ we show that $D_\lambda$ is nuclear on every cyclic subspace iff $\sum_n\lambda^*_n/\log(n+1)<\infty$, where $\lambda^*$ is the decreasing rearrangement of $(|\lambda_n|)$, while $D_\lambda$ is nuclear iff $\sum_n|\lambda_n|<\infty$. If each $T|_{X(x)}$ is required to be nuclear as an operator into the cyclic subspace $Y(Tx)$, the answer is positive for complex modules with a Bade complete Boolean algebra of projections whose atoms have bounded dimension, under a mild condition on the target; the dimension bound enters as a sharp factor. We extend this to integral operators, to injective operator ideals and to minimal kernels of maximal right-accessible ideals, and show that complete continuity and, for atomic Boolean algebras, weak compactness also pass from the cyclic subspaces to $T$.
\end{abstract}
\maketitle

\section{Introduction}\label{s:intro}

A disjointness preserving operator between Banach lattices that is compact has a very rigid structure: by a theorem of Arenson and the second-named author \cite{AK}, extending results of de Pagter \cite{dP} and Wickstead \cite{W1} for lattice homomorphisms, it is a norm convergent series $\sum_j\delta_j\otimes u_j$ of rank-one operators with pairwise disjoint atoms $\delta_j$ of the dual and pairwise disjoint vectors $u_j$. In \cite{DKO} this representation was used to describe membership of such operators in operator ideals, in particular nuclearity, in terms of the coefficient sequence.

Banach $C(K)$-modules \cite{AAK} are a natural generalization of Banach lattices. A Banach lattice with a quasi-interior point is a cyclic module over its ideal center, and every cyclic subspace $X(x)=\cl(C(K)x)$ of a Banach $C(K)$-module is a Banach lattice. A finitely generated module is thus ``locally'' a lattice, but globally it may be far from one. The compact disjointness preserving operators on finitely generated modules were described in \cite{KO}, \cite{KOarx}: they are norm convergent sums of blocks of rank at most $p$, the number of generators, sitting at distinct points of $K$.

The purpose of this paper is to compare an operator with its restrictions to cyclic subspaces. Let $T:X\to Y$ be disjointness preserving. By \cite{KO6}, $T$ maps each cyclic subspace $X(x)$ into $Y(Tx)$, and the restriction is a disjointness preserving operator between Banach lattices. For a property $\mathcal P$ of operators (compactness, nuclearity, integrality, membership in an operator ideal) we ask:

\smallskip
\noindent\emph{If every restriction $T|_{X(x)}$ has $\mathcal P$, does $T$ have $\mathcal P$?}
\smallskip

For compactness it makes no difference whether $T|_{X(x)}$ is regarded as an operator into $Y$ or into $Y(Tx)$. For nuclearity it does, and we distinguish the \emph{weak form} (each $T|_{X(x)}:X(x)\to Y$ is nuclear) from the \emph{strict form} (each $T|_{X(x)}:X(x)\to Y(Tx)$ is nuclear); see Section~\ref{s:cyc}. Our main results are the following.

\begin{enumerate}[leftmargin=*]
\item \emph{Compactness} (Theorem~\ref{t:cc}). If $X$ is finitely generated and every $T|_{X(x)}$ is compact, then $T$ is compact. This is proved in the revised arXiv version \cite{KOarx} of \cite{KO}; we recall the statements in Section~\ref{s:compact}. Compactness on the cyclic subspaces generated by a set of generators is not enough (Example~\ref{e:gen}).
\item \emph{Positive results in the weak form} (Sections~\ref{s:weakpos} and~\ref{s:block}): for resolvable modules (modules whose identity is a finite sum of bounded operators into cyclic subspaces, Definition~\ref{d:res}; for example K\"othe--Bochner spaces $E(F)$ with $\dim F<\infty$ and modules of continuous sections of locally trivial vector bundles, such as the non-decomposable modules of Examples~\ref{e:S2} and~\ref{e:hopf}) and every operator ideal, and also for complete continuity and weak compactness; for modules of AM-type; for modules with an unconditional finite-dimensional decomposition and $c_0$-type targets.
\item \emph{The weak form fails} (Theorem~\ref{t:ce}): for the central operators $D_\lambda=\sum_n\lambda_nP_n$ on the Kalton--Peck space $Z_2$, a reflexive Banach $\ell_\infty$-module generated by two elements, we prove that $D_\lambda$ is weakly cyclically nuclear iff $\sum_n\lambda^*_n/\log(n+1)<\infty$, where $\lambda^*$ is the decreasing rearrangement of $(|\lambda_n|)$, while $D_\lambda$ is nuclear iff it is integral iff $\sum_n|\lambda_n|<\infty$. So $\lambda_n=1/((n+1)\log(n+1))$ gives an operator that is nuclear on every cyclic subspace as an operator into $Z_2$, but not nuclear, and not even integral; it is, however, $1$-summing and $r$-nuclear for every $r>1$ (Proposition~\ref{p:Dpi1}). The proof rests on a quantitative, block-compatible form of the Kalton--Peck theorem that $Z_2$ has no complemented subspaces with an unconditional basis (Theorem~\ref{t:proj}), which shows that the supremum of the nuclear norms of the inclusions of the cyclic subspaces into the span of $n$ blocks is of exact order $n/\log n$ (Corollary~\ref{c:so}), and on the boundedness of the weighted Kalton--Peck map $(x,y)\mapsto((x_n/\log(n+1))_n,0)$ (Lemma~\ref{l:weight}).
\item \emph{The strict form holds} (Theorem~\ref{t:strict}): let $X$ be a complex Banach space with a Bade complete Boolean algebra of projections whose atoms $\chi$ satisfy $\dim\chi X\le p$, for instance of multiplicity at most $p$. This covers finitely generated modules whose cyclic subspaces have order continuous norm, in particular reflexive finitely generated modules. If the target has a finite projection constant $\kappa(T)$ (Definition~\ref{d:kappa}; $\kappa(T)=1$ for most natural targets), then every strictly cyclically nuclear $T$ is nuclear, and $\nu(T)\le p\,\kappa(T)\sup_x\nu\bigl(T|_{X(x)}:X(x)\to Y(Tx)\bigr)$. The converse fails: the module map $\ell_2\to Z_2$, $e_n\mapsto\lambda_n(e_n,0)$, is nuclear iff $\sum_n\lambda^*_n/\log(n+1)<\infty$, but strictly cyclically nuclear iff $\sum_n|\lambda_n|<\infty$ (Example~\ref{e:conv}). If $X'$ has the Radon--Nikod\'ym property, for instance if $X$ is reflexive, the tail argument can be bypassed (Remark~\ref{r:refl}). Independently, $\kappa(T)$ can be replaced by a smaller extension constant $e(T)$ (Remark~\ref{r:ext}). For real scalars the theorem holds under an additional domain condition, e.g.\ for K\"othe--Bochner sums of the blocks (Proposition~\ref{p:real}). The key is an eigenvector argument on finite windows (Theorem~\ref{t:eig}) together with the observation that in the strict form the tails are automatically small (Lemma~\ref{l:Qtail}).
\item \emph{Other operator ideals} (Section~\ref{s:ideals}): the strict form holds for integral operators under the same condition $\kappa(T)<\infty$, without any tail argument. For other maximal right-accessible ideals, e.g.\ $r$-integral operators, and for injective ideals, e.g.\ $p$-summing operators (for which the weak and strict forms coincide), we need in addition, or instead, a projection constant $\kappa_X$ of the domain (Definition~\ref{d:kappaX}); with it, the strict form also holds for the minimal kernel $\mathfrak A^{\min}$ of every maximal right-accessible ideal $\mathfrak A$, for instance for the $r$-nuclear operators (Theorem~\ref{t:min} and Corollary~\ref{t:Nr}), because in the strict form the tails are small in every minimal kernel (Lemma~\ref{l:mintail}). If $\mathfrak A$ is injective, even the weak form holds for $\mathfrak A^{\min}$ when $\kappa_X<\infty$, without any condition on the target and without the Radon--Nikod\'ym property of $X'$ (Theorem~\ref{t:min}(c)); here the tails are controlled by a compact factorization, as in \cite[Theorem~3.6(ii)]{DKO}; $\kappa_X=1$ for multiplicity one and for K\"othe--Bochner sums of the blocks, but $\kappa_X=\infty$ on $Z_2$.
\item \emph{Completely continuous operators} (Section~\ref{s:ccop}): if $X$ has a Bade complete Boolean algebra of projections whose atoms have finite-dimensional ranges, then every disjointness preserving operator that is completely continuous on each cyclic subspace is completely continuous (Theorem~\ref{t:ccop}). The proof rests on the fact that a completely continuous disjointness preserving operator on an order continuous lattice without atoms is zero (Lemma~\ref{l:rad}).
\item \emph{Weakly compact operators} (Section~\ref{s:wc}): if the Boolean algebra is atomic with finite-dimensional atoms, cyclically weakly compact disjointness preserving operators are weakly compact (Theorem~\ref{t:wc}). For the identity this is the atomic case of the reflexivity theorem of \cite{KO14}; the case without atoms is open.
\item \emph{Finite multiplicity} (Section~\ref{s:fm}): if the Boolean algebra has finite, possibly unbounded, multiplicity in the sense of Bade, or more generally if its atoms have finite-dimensional ranges, then cyclically compact operators are compact (Theorem~\ref{t:ccfm}). For nuclearity the multiplicity is a sharp factor: a central operator on $\ell_2=(\bigoplus_n\ell_2^n)_{\ell_2}$ is strictly cyclically nuclear but not nuclear (Example~\ref{e:unb}), and a weighted summability condition over the dimensions of the atoms is sufficient (Proposition~\ref{p:weighted}).
\end{enumerate}

Section~\ref{s:prel} collects the notions we use, in some detail, because the paper combines techniques from Banach lattices, Banach modules, Boolean algebras of projections, operator ideals and the local theory of Banach spaces. Section~\ref{s:open} lists open problems.

\section{Preliminaries}\label{s:prel}

Unless stated otherwise the scalars are complex. Complex scalars are used only in Sections~\ref{s:strict} and~\ref{s:ideals} (through eigenvectors); all other results hold for real scalars as well. $L(X,Y)$ denotes the bounded operators, $X'$ the dual space, $k_X:X\to X''$ the canonical embedding, and $B_X$ the closed unit ball. For $\varphi\in X'$ and $y\in Y$, $\varphi\otimes y$ is the rank-one operator $x\mapsto\varphi(x)y$. For a finite set $A$, $|A|$ is its cardinality, and for finite $A,B\subseteq\N$ we write $A<B$ if $\max A<\min B$.

\subsection{Banach lattices}
We use \cite{MN}, \cite{Sch}, \cite{AB}. Elements $x,y$ of a (complex) Banach lattice are \emph{disjoint}, $x\perp y$, if $|x|\wedge|y|=0$. For disjoint $x,y$ we have $|x+y|=|x|+|y|$, hence
\begin{equation}\label{e:disjnorm}
\|x\|\le\|x+y\|\quad\text{and}\quad\|x\|\le\|x-y\| .
\end{equation}
Consequently a norm convergent sequence of pairwise disjoint elements converges to $0$, and a bounded operator that maps a bounded sequence onto a sequence of pairwise disjoint elements of norm $\ge\delta>0$ is not compact.

An \emph{ideal} is a solid subspace, a \emph{band} an order closed ideal, and a \emph{projection band} a band $B$ with $X=B\oplus B^\perp$; the corresponding \emph{band projection} $P$ satisfies $0\le P\le I$ and $\|P\|\le1$. An element $e\ge0$ is a \emph{quasi-interior point} if the ideal it generates is dense. If $e=e_1+e_2$ with $e_1\perp e_2$, then every $x$ in the ideal generated by $e$ splits uniquely as $x=x_1+x_2$ with $x_i$ in the ideal generated by $e_i$ (Riesz decomposition), and $|x_i|\le|x|$; so $x\mapsto x_1$ extends to a band projection of norm at most one. An \emph{atom} is an element $a>0$ such that $0\le x\le a$ implies $x\in\mathbb R_+a$; equivalently, the ideal generated by $a$ is one-dimensional. A Banach lattice is \emph{order continuous} if every decreasing net with infimum $0$ converges to $0$ in norm; equivalently, every order interval is weakly compact \cite[2.4.2]{MN}. In an order continuous Banach lattice every band is a projection band. A reflexive Banach lattice is order continuous.

The \emph{ideal center} $Z(X)$ of a Banach lattice consists of the operators $S$ with $|Sx|\le c|x|$ for some $c$ and all $x$; its elements are band preserving, and $\|S\|=\min c$.

An operator $T:X\to Y$ between Banach lattices is \emph{disjointness preserving} if $x\perp y$ implies $Tx\perp Ty$.

\begin{theorem}[\cite{AK}]\label{t:AK}
Let $X,Y$ be Banach lattices and $T:X\to Y$ a compact disjointness preserving operator. Then $T=\sum_j\delta_j\otimes u_j$, a finite or countable sum converging in operator norm, where the $\delta_j$ are pairwise disjoint atoms of $X'$ and the $u_j\in Y$ are pairwise disjoint.
\end{theorem}

If $X$ is order continuous, the atoms of $X'$ are, up to scalar factors, the coordinate functionals of the atoms of $X$ \cite[Lemma~4.1(d)]{DKO}. In particular a compact disjointness preserving operator on an order continuous Banach lattice without atoms is zero.

\subsection{Banach $C(K)$-modules}
We follow \cite{AAK}, \cite{KO}, \cite{KO14}. Let $K$ be a compact Hausdorff space. A \emph{Banach $C(K)$-module} is a Banach space $X$ together with a unital algebra homomorphism $m:C(K)\to L(X)$ which is contractive and one-to-one; we write $fx=m(f)x$. Contractivity is not a restriction: a bounded $m$ becomes contractive after passing to the equivalent norm $\sup\{\|fx\|:\|f\|\le1\}$. Since $m$ is contractive, $\|fx\|\le\|gx\|$ whenever $|f|\le|g|$ \cite{KO14}.

The \emph{center} $Z(X)$ is the closure of $m(C(K))$ in the strong operator topology \cite[p.~33]{AAK}; since $m(C(K))$ is a subspace, this is also its closure in the weak operator topology. Throughout we assume $Z(X)=C(K)$. This is no loss of generality for our questions: the closed submodules, in particular the cyclic subspaces, are the same for $C(K)$ and for its closure \cite{KO14}.

For $x\in X$ the \emph{cyclic subspace} $X(x)=\cl\{fx:f\in C(K)\}$ is a Banach lattice with positive cone $\cl\{fx:f\ge0\}$, in which $x$ is a quasi-interior point, the norm of $X$ is a lattice norm, $f\mapsto fx$ is a lattice homomorphism of $C(K)$ onto a dense sublattice, and $C(K)$ acts by elements of the ideal center \cite[4.6]{AAK}, \cite{KO14}, \cite{Sch}. A module is \emph{finitely generated} if there are $x_1,\dots,x_p$ with $\cl\{\sum_jf_jx_j\}=X$, and \emph{cyclic} if $p=1$ is possible.

Two elements are \emph{disjoint}, $x_1\,d\,x_2$, if $x_1,x_2\in X(x_1+x_2)$ and they are disjoint in the Banach lattice $X(x_1+x_2)$ \cite{AAK}. An operator $T:X\to Y$ from a Banach $C(K_1)$-module into a Banach $C(K_2)$-module is \emph{disjointness preserving} if $x_1\,d\,x_2$ implies $Tx_1\,d\,Tx_2$.

\begin{theorem}[\cite{KO6}]\label{t:KO6}
A linear operator $T:X\to Y$ between Banach modules is disjointness preserving iff for every $x\in X$ we have $T(X(x))\subseteq Y(Tx)$ and $T:X(x)\to Y(Tx)$ is a disjointness preserving operator between Banach lattices.
\end{theorem}

Every element of $C(K)$ acting on $X$ is disjointness preserving \cite{AAK}; we call such operators \emph{central}. An element $x$ is an \emph{atom} of the module if $X(x)$ is one-dimensional.

A module is a \emph{Kaplansky module} if $K$ is extremally disconnected and for every $x$ the annihilator $\{f:fx=0\}$ is a band of $C(K)$. We use the following facts \cite{AAK}, \cite[Section~1]{KOarx}:
\begin{enumerate}[label=(K\arabic*)]
\item\label{K1} For every Banach $C(K)$-module $Y$ the bidual $Y''$ is a Kaplansky module over its center \cite[Proposition~11.31]{AAK}.
\item\label{K2} The canonical embedding $Y\to Y''$ preserves disjointness \cite[Lemma~11.34]{AAK}; conversely, elements of $Y$ that are disjoint in $Y''$ are disjoint in $Y$ \cite[(K3)]{KOarx}.
\item\label{K4} In a Kaplansky module every element has a clopen support, the center contains $\chi_U$ for every clopen $U$, and two elements are disjoint iff their supports are disjoint \cite[11.19.1, 11.20, 11.22.3]{AAK}.
\item\label{K5} If $Y$ is a Kaplansky $C(K_2)$-module and $T:X\to Y$ is disjointness preserving, then $E=\supp(TX)$ is clopen and there is a continuous $\varphi:E\to K_1$ with $T(fx)=(f\circ\varphi)Tx$ for $f\in C(K_1)$ \cite[Proposition~11.23]{AAK}.
\end{enumerate}

\emph{Fibres.} For $s\in K$ let $m_s=\{f\in C(K):f(s)=0\}$, let $X_s=X/\cl(m_sX)$ be the \emph{fibre} at $s$, and $Q_s:X\to X_s$ the quotient map. Then $Q_s(fx)=f(s)Q_sx$. If $X$ is generated by $x_1,\dots,x_p$, then $X_s=\spn\{Q_sx_j\}$ and $\dim X_s\le p$. A module is of \emph{AM-type} if $\|x\|=\sup_{s\in K}\|Q_sx\|$ for every $x$.

\subsection{Boolean algebras of projections}\label{ss:bade}
We follow \cite{Ba1}, \cite{Ba2}, \cite[Chapters~XVII--XVIII]{DS3}, \cite{KO14}. A \emph{Boolean algebra of projections} on a Banach space $X$ is a commuting family $\mathcal B$ of idempotents in $L(X)$ containing $0$ and $I$, closed under $P\wedge Q=PQ$, $P\vee Q=P+Q-PQ$ and $P\mapsto I-P$. It is \emph{Bade complete} if it is complete as a Boolean algebra and, whenever $(P_\alpha)$ is an increasing net in $\mathcal B$ with supremum $P$, $P_\alpha x\to Px$ for every $x\in X$ (``complete'' in \cite[Definition~XVII.3.1]{DS3}). A Boolean algebra of projections that is $\sigma$-complete as an abstract Boolean algebra is bounded, $\|P\|\le M$ for $P\in\mathcal B$ \cite[Lemma~XVII.3.3]{DS3}. Then
\[
|||x|||=\sup\Bigl\{\Bigl\|\sum_i\alpha_iP_ix\Bigr\|:P_1,\dots,P_k\in\mathcal B\ \text{disjoint},\ |\alpha_i|\le1\Bigr\}
\]
is an equivalent norm, $\|x\|\le|||x|||\le4M\|x\|$ ($2M$ for real scalars, since real $\sum_i\alpha_iP_i$ with $|\alpha_i|\le1$ is a convex combination of differences $P-Q$ of disjoint $P,Q\in\mathcal B$), and $|||\sum_i\alpha_iP_ix|||\le\max_i|\alpha_i|\,|||x|||$. We always use this norm; all projections in $\mathcal B$ are then contractive. The closed linear span of $\mathcal B$ is an algebra $C(K)$ with $K$ hyperstonian, it is closed in the weak operator topology \cite[Lemma~XVII.3.9, Corollary~XVII.3.17]{DS3}, and, in the norm $|||\cdot|||$, $X$ is a Banach $C(K)$-module with $Z(X)=C(K)$. Conversely, if $Z(X)=C(K)$ is generated by a Bade complete Boolean algebra, we say that \emph{the module is Bade complete}. In a Bade complete module every cyclic subspace is order continuous, \cite[V.3.6]{Sch}, and its ideal center is the restriction of $C(K)$ \cite[6.2.3]{AAK}, \cite[Theorem~1]{Or10}, \cite{KO14}.

\begin{proposition}\label{p:bade}
Let $X$ be a Banach $C(K)$-module with $Z(X)=C(K)$ whose cyclic subspaces are all order continuous. Then $X$ is Bade complete. If $X$ is generated by $p$ elements, then for every idempotent $\chi\in C(K)$ the submodule $\chi X$ is generated by $p$ elements.
\end{proposition}

\begin{proof}
For $x\in X$, the map $f\mapsto fx$ maps $B_{C(K)}$ into the set $\{y\in X(x):|y|\le|x|\}$, which is weakly compact because $X(x)$ is order continuous. So the action of $C(K)$ is weakly compact in the sense of \cite{Or83}, and by \cite[Theorem~3]{Or83} the weak operator closure of $C(K)$, which is $Z(X)=C(K)$, is generated by a Bade complete Boolean algebra of projections. The second statement is clear: $\chi x_1,\dots,\chi x_p$ generate $\chi X$.
\end{proof}

\emph{Atoms and the embedding of $\ell_\infty$.} Let $X$ be Bade complete and $\mathcal B$ the Boolean algebra of idempotents of $C(K)$. Every $x\in X$ has a \emph{support} $s(x)=\inf\{\chi\in\mathcal B:\chi x=x\}\in\mathcal B$, and $\chi x\ne0$ for every $0\ne\chi\le s(x)$. An \emph{atom of $\mathcal B$} is a minimal nonzero element; atoms correspond to isolated points $k\in K$, and we write $\chi_k$ for them. If $(\zeta_n)$ are pairwise disjoint nonzero elements of $\mathcal B$, then for $(a_n)\in\ell_\infty$ there is a unique $\sum_na_n\zeta_n\in C(K)$ with $(\sum a_n\zeta_n)\zeta_m=a_m\zeta_m$ and $(\sum a_n\zeta_n)(I-\sup_n\zeta_n)=0$, and $\Phi:(a_n)\mapsto\sum_na_n\zeta_n$ is an isometric algebra homomorphism of $\ell_\infty$ into $C(K)$ with $\Phi(\mathbf 1)=\sup_n\zeta_n$ \cite[Section~4]{KO14}; it is unital iff $\sup_n\zeta_n=I$. By Bade completeness, $\sum_n\zeta_nx$ converges unconditionally to $(\sup_n\zeta_n)x$ for every $x$.

\begin{lemma}\label{l:atoms}
Let $X$ be Bade complete and $x\in X$. Every nonzero $\chi_kx$, where $\chi_k$ is an atom of $\mathcal B$, is an atom of the Banach lattice $X(x)$, and every atom of $X(x)$ is a positive multiple of such an element.
\end{lemma}

\begin{proof}
If $\chi_k$ is an atom of $\mathcal B$ and $\chi_kx\ne0$, then $C(K)$ acts on $\chi_kx$ by scalars, so $X(\chi_kx)$, the ideal generated by $\chi_kx$, is one-dimensional. Conversely, let $a$ be an atom of $X(x)$ and $P$ the band projection of $X(x)$ onto $\mathbb Ca$. $P$ belongs to the ideal center of $X(x)$, which is the restriction of $C(K)$, so $P=f|_{X(x)}$ with $f\in C(K)$. Since $P^2=P$, $f(1-f)$ vanishes on the clopen support of $x$, so we may replace $f$ by an idempotent $\chi\in\mathcal B$. As $x$ is a quasi-interior point, $\chi x=Px$ is a nonzero, hence positive, multiple of $a$. Let $s=s(\chi x)\le\chi$. If $0\ne\chi'<s$ in $\mathcal B$, then $\chi'\chi x$ and $(s-\chi')\chi x$ are nonzero, disjoint, and lie in $P(X(x))=\mathbb Ca$, which is impossible. So $s$ is an atom $\chi_k$ of $\mathcal B$, $\chi_k\le\chi$, and $\chi_kx=\chi_k\chi x=\chi x$ is a positive multiple of $a$.
\end{proof}

\emph{Multiplicity} \cite{Ba2}, \cite[XVIII.3]{DS3}. Let $X$ be Bade complete. $\mathcal B$ is of \emph{uniform multiplicity $n$} on $X$ if there is a disjoint family $(\chi_\alpha)$ in $\mathcal B$ with $\sup\chi_\alpha=I$ such that for every $0\ne\chi\le\chi_\alpha$ the space $\chi X$ is generated, as a module, by $n$ but not by fewer elements. It is of \emph{finite multiplicity} if there is a disjoint family $(\chi_\alpha)$ with $\sup\chi_\alpha=I$ such that each $\chi_\alpha X$ is generated by finitely many elements. By a theorem of Bade \cite[Theorem~XVIII.3.8]{DS3}, \cite{Ba2} (see also \cite[Definition~XVIII.3.1, Theorem~XVIII.3.3]{DS3}) there are then pairwise disjoint $e_n\in\mathcal B$, $n\in\N$, with $\sup_ne_n=I$, such that $\mathcal B$ has uniform multiplicity $n$ on $e_nX$ (some $e_n$ may be $0$). We say that $\mathcal B$ has \emph{multiplicity at most $p$} if $e_n=0$ for $n>p$. By Proposition~\ref{p:bade}, a finitely generated module with $p$ generators whose cyclic subspaces are order continuous is Bade complete of multiplicity at most $p$. If $\chi_k$ is an atom of $\mathcal B$ with $\chi_k\le e_n$, then $C(K)$ acts on $\chi_kX$ by scalars, so $\dim\chi_kX=n$. By \cite[Theorem~1]{KO14}, a finitely generated module is reflexive iff all its cyclic subspaces are reflexive, and by \cite[Theorem~2]{KO14} the same holds for Bade complete modules of finite multiplicity.

\subsection{Finite-dimensional tools}
\emph{Auerbach bases.} Let $F$ be a normed space of dimension $d<\infty$. An \emph{Auerbach basis} of $F$ is a basis $e_1,\dots,e_d$ together with its biorthogonal functionals $e_1^*,\dots,e_d^*\in F'$ such that $\|e_i\|=\|e_i^*\|=1$ for all $i$. Every finite-dimensional normed space has one (Auerbach's lemma; choose $e_1,\dots,e_d$ in $B_F$ maximizing $|\det(e_1,\dots,e_d)|$ with respect to a fixed basis, and let $e_i^*(x)$ be the determinant with $e_i$ replaced by $x$, divided by the maximum), see e.g.\ \cite{LT1}, \cite{DJT}. Consequences used below:
\begin{itemize}
\item every $x\in F$ is $x=\sum_ie_i^*(x)e_i$ with $|e_i^*(x)|\le\|x\|$;
\item every operator $U$ from $F$ into a Banach space $Y$ is $U=\sum_ie_i^*\otimes Ue_i$, so its nuclear norm (below) satisfies $\nu(U)\le d\,\|U\|$; the same holds for every Banach operator ideal norm;
\item the maps $x\mapsto e_i^*(x)e_i$ are projections of norm one.
\end{itemize}

\emph{Trace.} On finite rank operators the trace is the linear functional with $\tr(\varphi\otimes x)=\varphi(x)$. A Banach space has the \emph{approximation property} if the identity is a uniform limit on compact sets of finite rank operators; spaces with a basis, or with an unconditional finite-dimensional decomposition, have it. On a space with the approximation property the trace extends continuously to the nuclear operators, $|\tr S|\le\nu(S)$ \cite[Section~5]{DF}.

\emph{Trace duality on finite-dimensional spaces.} If $M,N$ are finite-dimensional, every operator $U:M\to N$ satisfies
\[
\nu(U)=\sup\{|\tr(UB)|:\ B:N\to M,\ \|B\|\le1\},
\]
and more generally $\|U\|_{\mathfrak A}=\sup\{|\tr(UB)|:\|B\|_{\mathfrak A^*}\le1\}$ for every Banach operator ideal $\mathfrak A$ with adjoint ideal $\mathfrak A^*$ \cite[17.9]{DF}.

\subsection{Operator ideals}
We use \cite{P}, \cite{DF}, \cite{DJT}; see also \cite[Section~2]{DKO}. A \emph{Banach operator ideal} $(\mathfrak A,\alpha)$ assigns to all Banach spaces $X,Y$ a subspace $\mathfrak A(X,Y)\subseteq L(X,Y)$ with a complete norm $\alpha$ such that finite rank operators belong to $\mathfrak A$ with $\alpha(\varphi\otimes y)=\|\varphi\|\|y\|$, $\|S\|\le\alpha(S)$, and $\alpha(RSU)\le\|R\|\alpha(S)\|U\|$.
\begin{itemize}
\item \emph{Nuclear operators} $\mathfrak N$: $S=\sum_k\varphi_k\otimes y_k$ with $\sum_k\|\varphi_k\|\|y_k\|<\infty$; $\nu(S)$ is the infimum of these sums. Note that $\nu$ depends on the target space: if $Y_0\subseteq Y$ is a closed subspace containing $S(X)$, the nuclear norm of $S$ as an operator into $Y_0$ may be larger than as an operator into $Y$, and $S$ may even fail to be nuclear into $Y_0$. If $Y_0$ is the range of a projection $R$, then $\nu(S:X\to Y_0)\le\|R\|\,\nu(S:X\to Y)$.
\item \emph{Integral operators} $\mathfrak I$ (norm $i$), \emph{$r$-integral} $\mathfrak I_r$, \emph{$p$-summing} $\Pi_p$ (norm $\pi_p$), \emph{$r$-nuclear} $\mathfrak N_r$, as in \cite{DJT}, \cite[Section~2]{DKO}. We have $\mathfrak N\subseteq\mathfrak I\subseteq\Pi_1\subseteq\Pi_p$, with $\pi_p\le\pi_1\le i\le\nu$.
\item The \emph{adjoint ideal} $\mathfrak A^*$ is defined by trace duality on finite-dimensional spaces \cite[Section~17]{DF}. $\mathfrak A$ is \emph{maximal} if it is determined by its finite-dimensional pieces, i.e.\ $\alpha(S)=\sup\alpha(Q_LSI_M)$ over finite-dimensional subspaces $M$ and finite-codimensional subspaces $L$. $\mathfrak I$, $\mathfrak I_r$, $\Pi_p$ are maximal; $\mathfrak N$, $\mathfrak N_r$ are not. The \emph{minimal kernel} $\mathfrak A^{\min}$ satisfies $\mathfrak I^{\min}=\mathfrak N$, $\mathfrak I_r^{\min}=\mathfrak N_r$.
\item $\mathfrak A$ is \emph{injective} if $\alpha(JS)=\alpha(S)$ for every isometric embedding $J$; then the $\mathfrak A$-norm of an operator does not depend on the target space. $\Pi_p$ is injective; $\mathfrak N$ and $\mathfrak I$ are not. $\mathfrak A$ is \emph{right-accessible} if operators with finite-dimensional domain $G$ can be computed inside finite-dimensional subspaces of the target up to $\varepsilon$ \cite[21.2]{DF}; injective ideals are right-accessible, and $\mathfrak I$ and $\mathfrak I_r$ are accessible because the associated tensor norms are \cite[21.2, 21.3, 21.12]{DF}, \cite[Section~2]{DKO}.
\end{itemize}
We use the following facts \cite[(F1), (F3)]{DKO}, \cite[17.21, 22.1]{DF}.
\begin{enumerate}[label=(F\arabic*)]
\item\label{F1} If $\mathfrak A$ is maximal and right-accessible, $G$ is finite-dimensional and $U:G\to Y$, then $\alpha(U)=\sup\{|\tr(SU)|:S\in L(Y,G),\ \alpha^*(S)\le1\}$, and $\alpha(U)=\|U\|_{\mathfrak A^{\min}}$. In particular, for $\mathfrak A=\mathfrak I$: $i(U)=\nu(U)$ for operators with finite-dimensional domain.
\item\label{F3} If $\mathfrak A$ is maximal, $S_n\to S$ in the strong operator topology and $\sup_n\alpha(S_n)<\infty$, then $S\in\mathfrak A$ and $\alpha(S)\le\liminf_n\alpha(S_n)$.
\end{enumerate}

\subsection{Finite-dimensional decompositions and the Kalton--Peck space}\label{ss:Z2}
A sequence $(F_n)$ of finite-dimensional subspaces of a Banach space $X$ is a \emph{finite-dimensional decomposition (FDD)} if every $x$ has a unique expansion $x=\sum_nx_n$, $x_n\in F_n$. It is \emph{unconditional} (a UFDD) if the expansions converge unconditionally; then the multipliers $\sum_na_nx_n$, $(a_n)\in\ell_\infty$, are bounded, $\|\sum a_nx_n\|\le C\|(a_n)\|_\infty\|x\|$, and $X$ is a Banach $\ell_\infty=C(\beta\N)$-module (after renorming) with $\ell_\infty$ acting blockwise. An FDD is \emph{shrinking} if $\|\varphi\circ P_{>N}\|\to0$ for every $\varphi\in X'$, where $P_{>N}$ is the tail projection; a UFDD of a reflexive space is shrinking.

The \emph{Kalton--Peck space} \cite{KP} is
\[
Z_2=\{(x,y):\ y\in\ell_2,\ x-F(y)\in\ell_2\},\qquad\|(x,y)\|_0=\|x-F(y)\|_2+\|y\|_2,
\]
where $F(y)_j=y_j\log(|y_j|/\|y\|_2)$ if $y_j\ne0$ and $F(y)_j=0$ if $y_j=0$. The quasi-norm $\|\cdot\|_0$ is invariant under permutations and unimodular multipliers of the blocks $F_n=\spn\{(e_n,0),(0,e_n)\}$, since $F$ commutes with both, and it is equivalent to a norm \cite{KP}. The Minkowski functional of the convex hull of its unit ball is therefore an equivalent norm $\|\cdot\|$ with the same invariance: there is $C_0\ge1$ with $C_0^{-1}\|z\|_0\le\|z\|\le C_0\|z\|_0$ on $Z_2$. In particular, if $S:E_m\to E_m$ satisfies $\|Sz\|_0\le C\|z\|_0$, then $\|Sz\|\le CC_0^2\|z\|$, with constants independent of $m$; so bounds with universal constants may be computed with either $\|\cdot\|_0$ or $\|\cdot\|$. Moreover $\ell_\infty$ acts contractively for $\|\cdot\|$: every $f$ with $\|f\|_\infty\le1$ is the mean of two unimodular sequences (in the real case, an average of sign sequences, with respect to the product measure whose $n$-th factor has mean $f_n$), multiplication by a unimodular sequence is a $\|\cdot\|$-isometry, and $\|\cdot\|$ is convex; so $\|fz\|\le\|f\|_\infty\|z\|$, and in particular every block projection $P_A$ has norm at most one. The blocks form a UFDD with $\dim F_n=2$, $Z_2$ is reflexive, contains the isometric copy $\{(x,0)\}$ of $\ell_2$, and has $\ell_2$ as the quotient $(x,y)\mapsto y$. On a single block the quasi-norm is $|a|+|b|$, since $F(be_n)=0$. $Z_2$ has no unconditional basis, and its subspace $\{(x,0)\}$ spanned by the first vectors of the blocks is not complemented; quantitatively, projections of $\spn\{F_j:j\le n\}$ onto $\spn\{(e_j,0):j\le n\}$ have norm at least $c\log n$ \cite[Theorem~6.3]{KP}. We use two facts:
\begin{enumerate}[label=(Z\arabic*)]
\item\label{Z1} $F$ is quasi-linear: $\|F(a+b)-F(a)-F(b)\|_2\le K_0(\|a\|_2+\|b\|_2)$ \cite{KP};
\item\label{Z2} $\|F(v)\|_2\le(1+\log m)\|v\|_2$ for $v\in\C^m$. Indeed, with $q_k=|v_k|^2/\|v\|^2$, $\|F(v)\|^2=\frac14\|v\|^2\sum_kq_k\log^2(1/q_k)$; the terms with $q_k\ge m^{-2}$ contribute at most $4\log^2m$, the others at most $4m^{-1}\log^2m$.
\end{enumerate}
Consequently $\|x\|_2\le(2+\log m)\|(x,y)\|_0$ on the span $E_m$ of $m$ blocks. The algebra $\ell_\infty$ acts boundedly and blockwise on $Z_2$: for $\|f\|_\infty\le1$, $fF(y)-F(fy)=-fy\log|f|+fy\log(\|fy\|/\|y\|)$, and both terms have norm at most $\|y\|/e$. After renorming, $Z_2$ is a reflexive Banach $\ell_\infty$-module with $Z(Z_2)=\ell_\infty$, generated by the two elements $(c,0)$ and $(0,c)$ with $c_n=2^{-n}$ (for $(0,c)\in Z_2$ we need $F(c)\in\ell_2$, which holds for this rapidly decreasing $c$, but not for every $c\in\ell_2$). Its cyclic subspaces are the closed spans of \emph{direction fields} $(z_n)$, $0\ne z_n\in F_n$ or $z_n=0$.

\section{Cyclic properties of operators}\label{s:cyc}

Let $X$ be a Banach $C(K_1)$-module, $Y$ a Banach $C(K_2)$-module and $T:X\to Y$ a disjointness preserving operator. By Theorem~\ref{t:KO6}, for every $x\in X$ the restriction $T|_{X(x)}$ maps $X(x)$ into $Y(Tx)$.

\begin{definition}\label{d:cyc}
Let $(\mathfrak A,\alpha)$ be a Banach operator ideal.
\begin{enumerate}[label=(\alph*)]
\item $T$ is \emph{cyclically compact} if $T|_{X(x)}$ is compact for every $x\in X$. (It makes no difference whether $Y$ or $Y(Tx)$ is taken as the target.)
\item $T$ is \emph{weakly cyclically in $\mathfrak A$} if $T|_{X(x)}\in\mathfrak A(X(x),Y)$ for every $x\in X$. We write $\alpha_w(T;x)=\alpha(T|_{X(x)}:X(x)\to Y)$.
\item $T$ is \emph{strictly cyclically in $\mathfrak A$} if $T|_{X(x)}\in\mathfrak A(X(x),Y(Tx))$ for every $x\in X$. We write $\alpha_s(T;x)=\alpha(T|_{X(x)}:X(x)\to Y(Tx))$.
\end{enumerate}
For $\mathfrak A=\mathfrak N$ we speak of weakly and strictly cyclically nuclear operators and write $\nu_w(T;x)$, $\nu_s(T;x)$; similarly for integral operators.
\end{definition}

Clearly $\alpha_w(T;x)\le\alpha_s(T;x)$, and $T\in\mathfrak A$ implies that $T$ is weakly cyclically in $\mathfrak A$ with $\alpha_w(T;x)\le\alpha(T)$. If $\mathfrak A$ is injective, the two notions coincide: $\alpha_w(T;x)=\alpha_s(T;x)$. For the nuclear and the integral norm they are different, and so are the answers to our question (Theorems~\ref{t:ce} and~\ref{t:strict}). A nuclear $T$ need not be strictly cyclically nuclear, because the nuclear norm depends on the target (Example~\ref{e:conv}, Remark~\ref{r:conv}(1)).

The following example shows that every quantitative statement must contain a factor that grows with the number of generators.

\begin{example}\label{e:Cp}
Let $K$ be a single point and $X=Y=\C^p$ with any norm, a Banach $C(K)$-module generated by $p$ elements. Every cyclic subspace is at most one-dimensional, so every operator on $X$ is disjointness preserving, and for the identity $I$ we have $\alpha_s(I;x)\le1$ for every ideal norm $\alpha$ and every $x$. But $\nu(I)\ge|\tr I|=p$; for the Euclidean norm $\pi_2(I)=\sqrt p$.
\end{example}

\section{Cyclically compact operators are compact}\label{s:compact}

In this section $X$ is a Banach $C(K_1)$-module with $Z(X)=C(K_1)$, generated by $x_1,\dots,x_p$, $Y$ is a Banach $C(K_2)$-module, and $T:X\to Y$ is a bounded disjointness preserving operator. We put $X_0=\sum_jC(K_1)x_j$, a dense subspace. We recall the results of \cite{KOarx} that we use; the proofs are given there. They correct \cite[Theorem~2.1]{KO}; see also the corrigendum \cite{KOc}.

\begin{theorem}[\cite{KOarx}]\label{t:blocks}
Suppose that the restrictions $T:X(x_j)\to Y(Tx_j)$, $j=1,\dots,p$, are compact. Then there are pairwise distinct points $s_n\in K_1$, pairwise disjoint band projections $P_n$ in $Y''$, and operators $T_n=P_nT$, $n\in\N$, such that
\begin{enumerate}[label=(\roman*)]
\item $T_n(X)\subseteq Y$, $\operatorname{rank}T_n=k(n)\le p$, and $T_n(fy)=f(s_n)T_ny$ for $f\in C(K_1)$, $y\in X$;
\item the ranges of $T_n$ and $T_m$, $n\ne m$, consist of mutually disjoint elements of $Y$;
\item $Tx=\sum_nT_nx$, with unconditional convergence, for every $x\in X_0$;
\item for finite $A\subseteq\N$, $P_A=\sum_{n\in A}P_n$ has norm at most one, and $P_AT=\sum_{n\in A}T_n$.
\end{enumerate}
Moreover, $T$ is compact iff $\|T-\sum_{n\le N}T_n\|\to0$; then $T=\sum_n\sum_{j\le k(n)}H_{j,n}\otimes y_{j,n}$ in operator norm, with $H_{j,n}(fy)=f(s_n)H_{j,n}(y)$.
\end{theorem}

For finite $A\subseteq\N$ put $S_A=\{s_n:n\in A\}$. The proof of the next theorem rests on a gliding hump argument: if there were $\varepsilon>0$, finite sets $A_k$, pairwise disjoint open sets $U_k\supseteq S_{A_k}$ and $y_k\in B_X$ with $\|P_{A_k}Ty_k\|\ge\varepsilon$, then a single cyclic subspace $X(x)$ would contain a bounded disjoint sequence $(u_k)$ with $\|Tu_k\|\ge\varepsilon$. From this one obtains the following local smallness property, which we use again in Section~\ref{s:weakpos}.

\begin{proposition}[\cite{KOarx}]\label{p:local}
Let $T$ be cyclically compact. For every $s\in K_1$ and $\varepsilon>0$ there are an open $V\ni s$ and $N\in\N$ such that $\|P_AT\|\le\varepsilon$ for every finite $A\subseteq(N,\infty)$ with $S_A\subseteq V$.
\end{proposition}

\begin{theorem}[\cite{KOarx}]\label{t:cc}
Let $X$ be a finitely generated Banach $C(K_1)$-module, $Y$ a Banach $C(K_2)$-module and $T:X\to Y$ a disjointness preserving operator. If $T$ is cyclically compact, then $T$ is compact.
\end{theorem}

Compactness on the cyclic subspaces generated by a set of generators is not enough.

\begin{example}[\cite{KOarx}, \cite{KOc}]\label{e:gen}
Let $K=\N\cup\{\infty\}$, $X=\{x=(x^{(1)},x^{(2)})\in C(K;\C^2):x^{(2)}(\infty)=0\}$ with the supremum of the maximum norms and the pointwise action, and $Y=C(K)$. Let $\varepsilon_k\in(0,1]$, $\varepsilon_k\to0$, $\varepsilon(\infty)=0$. Then $Z(X)=Z(Y)=C(K)$, $x_1=(1,0)$ and $x_2=(1,\varepsilon)$ generate $X$, and $Tx=x^{(2)}$ is disjointness preserving. $T$ vanishes on $X(x_1)$, and $T:X(x_2)\to Y(Tx_2)$, $gx_2\mapsto\varepsilon g$, is compact. But $T(0,h)=h$ for $h\in C(K)$ with $h(\infty)=0$, so $T$ is not compact, and it is not compact on $X((0,h))$ if $h(k)\ne0$ for all $k\in\N$. Replacing $\varepsilon_k$ by a sequence in $\ell_1$, the same example shows that nuclearity on $X(x_1)$ and $X(x_2)$ does not imply nuclearity.
\end{example}

\section{First positive results}\label{s:weakpos}

In this section $X$ is finitely generated by $x_1,\dots,x_p$, and the positive results hold in the weak form, hence a fortiori in the strict form.

\subsection{Reduction to the blocks}
\begin{proposition}\label{p:red}
Let $T$ be weakly cyclically nuclear (or just cyclically compact). Then $T$ is compact and $T=\sum_nT_n$ in operator norm, with the blocks $T_n$ of Theorem~\ref{t:blocks}. Each $T_n$ factors as $T_n=\tilde T_nQ_{s_n}$ through the fibre $X_{s_n}$, with $\|\tilde T_n\|=\|T_n\|$ and $\nu(T_n)\le p\|T_n\|$. Consequently, for every compact disjointness preserving $T$,
\[
\sum_n\|T_n\|<\infty\ \Longrightarrow\ T\ \text{is nuclear, and}\ \nu(T)\le p\sum_n\|T_n\| .
\]
In this case $T$ is also strictly cyclically nuclear, with $\nu_s(T;x)\le\sum_n\|T_n\|$ for every $x$.
\end{proposition}

\begin{proof}
Nuclear operators are compact, so $T$ is compact by Theorem~\ref{t:cc}, and $T=\sum_nT_n$ in operator norm by Theorem~\ref{t:blocks}. Since $T_n(fy)=f(s_n)T_ny$, $T_n$ vanishes on $\cl(m_{s_n}X)$ and factors through $Q_{s_n}$ with the same norm. Let $(e_i,e_i^*)_{i\le d}$, $d=\dim X_{s_n}\le p$, be an Auerbach basis of $X_{s_n}$. Then $\tilde T_n=\sum_ie_i^*\otimes\tilde T_ne_i$, so $\nu(T_n)\le\nu(\tilde T_n)\le d\|T_n\|$. If $\sum\|T_n\|<\infty$, the series $\sum T_n$ converges in nuclear norm, to $T$.

For the last statement fix $x$. $T_n|_{X(x)}$ has rank at most one, since $T_n(fx)=f(s_n)T_nx$. The elements $T_nx$ and $Tx-T_nx$ lie in $Y$ and are disjoint in $Y''$, hence in $Y$ by \ref{K2}; by the definition of disjointness both lie in $Y(Tx)$. So $T_n|_{X(x)}$ is a rank-one operator into $Y(Tx)$, with nuclear norm equal to its norm, and $T|_{X(x)}=\sum_nT_n|_{X(x)}$ converges in nuclear norm in $\mathfrak N(X(x),Y(Tx))$.
\end{proof}

So the question is when cyclic nuclearity forces $\sum_n\|T_n\|<\infty$, or forces nuclearity in another way. The condition $\sum\|T_n\|<\infty$ is not necessary for nuclearity: the diagonal map $\ell_1\to c_0$ with coefficients $\lambda\in c_0\setminus\ell_1$ is nuclear \cite[Theorem~4.4]{To}, \cite[Section~7]{DKO}.

\subsection{Decomposable modules}
We call $X$ \emph{decomposable} if $X=X(z_1)\oplus\dots\oplus X(z_q)$ is a topological direct sum of finitely many cyclic subspaces. The projections $R_i$ onto the summands are bounded, by the closed graph theorem, and commute with $C(K)$.

\begin{proposition}\label{p:dec}
Let $X$ be decomposable, let $(\mathfrak A,\alpha)$ be a Banach operator ideal, and let $T:X\to Y$ be a bounded operator (disjointness preservation is not needed). If $T|_{X(z_i)}\in\mathfrak A(X(z_i),Y)$ for $i\le q$, then $T\in\mathfrak A(X,Y)$ and
\[
\alpha(T)\le\sum_{i=1}^q\|R_i\|\,\alpha\bigl(T|_{X(z_i)}\bigr).
\]
In particular, for decomposable modules weak cyclic membership in $\mathfrak A$ implies membership in $\mathfrak A$.
\end{proposition}

\begin{proof}
$T=\sum_iT|_{X(z_i)}\circ R_i$.
\end{proof}

The proof uses neither that the sum is direct nor that the $R_i$ are projections.

\begin{definition}\label{d:res}
A Banach $C(K)$-module $X$ is \emph{resolvable} if there are $z_1,\dots,z_q\in X$ and bounded linear operators $R_i:X\to X(z_i)$ with $\sum_{i=1}^qR_i=I_X$. We call
\[
\rho_{\mathrm{res}}(X)=\inf\Bigl\{\sum_{i=1}^q\|R_i\|:\ q\in\N,\ z_1,\dots,z_q\in X,\ R_i\in L(X,X(z_i)),\ \sum_{i=1}^qR_i=I_X\Bigr\}
\]
the \emph{resolution constant}; here $\|R_i\|$ is the norm of $R_i$ as an operator from $X$ into $X(z_i)$ with the norm of $X$, and $\rho_{\mathrm{res}}(X)=\infty$ if $X$ is not resolvable.
\end{definition}

Equivalently, the summation map $\bigoplus_iX(z_i)\to X$ has a bounded linear right inverse. Decomposable modules are resolvable, and resolvable modules are finitely generated (by $z_1,\dots,z_q$).

\begin{proposition}\label{p:res}
Let $X$ be resolvable, $Y$ a Banach space and $T:X\to Y$ bounded (disjointness preservation is not needed).
\begin{enumerate}[label=(\alph*)]
\item If $(\mathfrak A,\alpha)$ is a Banach operator ideal and $T|_{X(z)}\in\mathfrak A(X(z),Y)$ for every $z$, then $T\in\mathfrak A(X,Y)$ and $\alpha(T)\le\rho_{\mathrm{res}}(X)\sup_z\alpha_w(T;z)$; in fact the $q$ cyclic subspaces $X(z_i)$ of a resolution suffice.
\item If every $T|_{X(z_i)}$ is completely continuous, resp.\ weakly compact, then so is $T$.
\end{enumerate}
\end{proposition}

\begin{proof}
$T=\sum_iT|_{X(z_i)}\circ R_i$, and each of the classes in question is stable under composition with bounded operators on the right and under finite sums.
\end{proof}

\begin{example}\label{e:dec}
The following modules are decomposable.
\begin{enumerate}[label=(\arabic*)]
\item $C(K;F)$ with $\dim F=q<\infty$: $X=\bigoplus_iX(\mathbf 1\otimes e_i)$ for a basis $(e_i)$ of $F$.
\item The module $X$ of Example~\ref{e:gen}: $X=X((1,0))\oplus X((0,h))$, where $h(n)\ne0$ for $n\in\N$ and $h(\infty)=0$.
\item \emph{K\"othe--Bochner spaces.} Let $E$ be a Banach function space over a $\sigma$-finite measure space $(\Omega,\mu)$, not necessarily order continuous, and $F$ a normed space with $\dim F=d<\infty$. Let $E(F)=\{f:\Omega\to F\ \text{measurable}:\ \|f(\cdot)\|_F\in E\}$ with $\|f\|=\|\,\|f(\cdot)\|_F\|_E$, a Banach $L_\infty(\mu)$-module, and suppose that it is finitely generated. Let $(e_i,e_i^*)$ be an Auerbach basis of $F$ and $R_if=e_i^*(f(\cdot))e_i$. Then the $R_i$ commute with $L_\infty(\mu)$, $\sum_iR_i=I$, $R_iR_j=\delta_{ij}R_i$, and $\|R_i\|\le1$ because $|e_i^*(f(t))|\le\|f(t)\|_F$ and $E$ is solid. $R_iE(F)=E\,e_i$ is lattice isometric to $E$ and finitely generated, say by $y_1,\dots,y_q$; with $y=\sum_j2^{-j}|y_j|$ we have $y_j=(y_j/y)y$, $|y_j/y|\le2^j$, so $E=\cl(L_\infty(\mu)y)$ is cyclic and $E\,e_i=X(y\,e_i)$. Hence, for every operator ideal and every bounded $T:E(F)\to Y$,
\[
\alpha(T)\le d\,\sup_x\alpha_w(T;x).
\]
If moreover $Y=G(H)$ is a K\"othe--Bochner space with $\dim H=d'$, decomposed by projections $S_k$ in the same way, a disjointness preserving $T$ splits into the $dd'$ disjointness preserving operators $T_{ki}=S_kT|_{E\,e_i}$ between the Banach lattices $E$ and $G$, and $\max_{k,i}\alpha(T_{ki})\le\alpha(T)\le\sum_{k,i}\alpha(T_{ki})$. For compact $T$ and maximal right-accessible $\mathfrak A$, membership of each $T_{ki}$ is described by \cite[Theorem~A]{DKO}.
\item The same holds for a measurable field $(F_t)_{t\in\Omega}$ of normed spaces with $\dim F_t\le p$, provided Auerbach bases $(e_i(t),e_i^*(t))$ can be chosen measurably in $t$, and in particular for the K\"othe--Bochner sequence modules $\{x=(x(n)):(\|x(n)\|_{F_n})_n\in E\}$ over a Banach sequence lattice $E$.
\end{enumerate}
\end{example}

\subsection{Modules of AM-type}
Recall that $X$ is of AM-type if $\|x\|=\sup_s\|Q_sx\|$. Examples are $C(K;F)$, the module of Example~\ref{e:gen}, and the modules of continuous sections of finite-dimensional normed vector bundles with the supremum norm. The only consequence of the AM property that we use is: if $\varphi_1,\dots,\varphi_m\in C(K)$, $0\le\varphi_n\le1$, have pairwise disjoint supports and $w_n\in X$, then
\begin{equation}\label{e:AM}
\Bigl\|\sum_nt_n\varphi_nw_n\Bigr\|\le\max_n|t_n|\,\|w_n\| ,
\end{equation}
because $\|Q_s(\varphi w)\|=|\varphi(s)|\,\|Q_sw\|$ and at each $s$ at most one $\varphi_n(s)$ is nonzero.

\begin{lemma}\label{l:pieces}
Let $u_1,\dots,u_m\in X(x)$ with $\|\sum_nt_nu_n\|\le\max_n|t_n|$ for all scalars. Then $\sum_n\|Tu_n\|\le\pi_1(T|_{X(x)})\le\nu_w(T;x)$.
\end{lemma}

\begin{proof}
$J:\ell_\infty^m\to X(x)$, $Je_n=u_n$, has norm at most one, and the unit vectors of $\ell_\infty^m$ are weakly $1$-summable with constant one. So $\sum_n\|TJe_n\|\le\pi_1(TJ)\le\pi_1(T|_{X(x)})$.
\end{proof}

\begin{lemma}\label{l:humpAM}
Let $X$ be of AM-type and $T$ weakly cyclically nuclear, with blocks $T_n=P_nT=\tilde T_nQ_{s_n}$. There do not exist $\varepsilon>0$, pairwise disjoint open sets $U_k$ and finite sets $A_k$ with $S_{A_k}\subseteq U_k$ and $\sum_{n\in A_k}\|T_n\|\ge\varepsilon$ for all $k$.
\end{lemma}

\begin{proof}
Suppose they exist. For $n\in A_k$ choose pairwise disjoint open $W_n\subseteq U_k$ with $s_n\in W_n$, $\varphi_n\in C(K)$ with $0\le\varphi_n\le1$, $\varphi_n(s_n)=1$, $\supp\varphi_n\subseteq W_n$, and $v_n\in X$ with $\|v_n\|\le2$ and $\|\tilde T_nQ_{s_n}v_n\|\ge\frac12\|T_n\|$. By \eqref{e:AM}, $x=\sum_k2^{-k}\sum_{n\in A_k}\varphi_nv_n$ converges. For $n\in A_k$, $u_n=2^{k-1}\varphi_nx=\frac12\varphi_n^2v_n\in X(x)$, $\|\sum t_nu_n\|\le\max|t_n|$ by \eqref{e:AM}, and $\|Tu_n\|\ge\|P_nTu_n\|\ge\frac14\|T_n\|$. Lemma~\ref{l:pieces} gives $\nu_w(T;x)\ge\frac14\sum_{j\le k}\sum_{n\in A_j}\|T_n\|\ge k\varepsilon/4$ for all $k$.
\end{proof}

\begin{theorem}\label{t:AM}
Let $X$ be a finitely generated Banach $C(K)$-module of AM-type, $Y$ a Banach $C(K_2)$-module and $T:X\to Y$ disjointness preserving. The following are equivalent: $T$ is nuclear; $T$ is weakly cyclically nuclear; $T$ is strictly cyclically nuclear; $T$ is compact and $\sum_n\|T_n\|<\infty$. Moreover
\[
\sum_n\|T_n\|\le\sup_x\nu_w(T;x)\le\nu(T)\le p\sum_n\|T_n\| .
\]
\end{theorem}

\begin{proof}
Let $T$ be weakly cyclically nuclear; it is compact by Proposition~\ref{p:red}. As in Proposition~\ref{p:local}, Lemma~\ref{l:humpAM} gives, for every $s\in K$, an open $V\ni s$ and $N$ with $\sum_{n>N,\ s_n\in V}\|T_n\|\le1$. Covering $K$ by finitely many such $V$ we get $\sum_n\|T_n\|<\infty$. Proposition~\ref{p:red} gives nuclearity, strict cyclic nuclearity and the right-hand inequality; the middle one is the ideal property. For the left-hand one repeat the construction of Lemma~\ref{l:humpAM} for a single finite set $A$, with $\|v_n\|\le1+\eta$, $\|\tilde T_nQ_{s_n}v_n\|\ge(1-\eta)\|T_n\|$ and $x=\sum_{n\in A}\varphi_nv_n$.
\end{proof}

\begin{remark}
The lower bound uses only $\alpha(R)\ge\sum_n\|Re_n\|$ for $R:\ell_\infty^m\to Y$, which holds for $\alpha=\pi_1$. So for AM-type $X$ and compact disjointness preserving $T$: $T$ is nuclear iff integral iff $1$-summing iff weakly cyclically $1$-summing iff $\sum_n\|T_n\|<\infty$. This agrees with \cite[Corollary~6.2]{DKO} for AM-spaces. Compactness has to be assumed: the identity $C[0,1]\to L_1[0,1]$ is an integral lattice homomorphism that is not compact.
\end{remark}

\begin{example}[AM-type does not imply decomposable: real scalars]\label{e:S2}
Let $X$ be the real module of continuous tangent vector fields on $S^2$ with $\|x\|=\sup_s|x(s)|$. It is generated by the three fields $x_j(s)=e_j-\langle e_j,s\rangle s$, its center is $C(S^2)$, and $X_s=T_sS^2$ with $\|Q_sx\|=|x(s)|$. Theorem~\ref{t:AM} applies. But $X$ is not decomposable. One checks that $X(z)_s\ne0$ iff $z(s)\ne0$. If $X=\bigoplus_{i\le q}X(z_i)$, then $X_s=\bigoplus_iX(z_i)_s$, so at every $s$ exactly two of the $z_i$ are nonzero. The sets $Z_{ij}=\{s:z_i(s)\ne0\ne z_j(s),\ z_k(s)=0\ (k\ne i,j)\}$ partition $S^2$ and are closed. By connectedness one of them is $S^2$, so $z_i$ is a nowhere vanishing tangent field, contradicting the hairy ball theorem.

The argument uses real scalars in an essential way. The complexification of this module is the module of continuous sections of the complexified tangent bundle $TS^2\otimes\C$, which is a trivial complex bundle (its first Chern class vanishes, and complex vector bundles on $S^2$ are classified by it); so the complexified module is isomorphic to $C(S^2;\C^2)$ and is decomposable. The next example works for complex scalars.
\end{example}

\begin{example}[AM-type does not imply decomposable: complex scalars]\label{e:hopf}
Let $K=S^2=\{s=(a,b,c)\in\mathbb R^3:a^2+b^2+c^2=1\}$ and, for $s\in K$,
\[
P_s=\frac12\begin{pmatrix}1+c&a-ib\\ a+ib&1-c\end{pmatrix}.
\]
Since $a^2+b^2+c^2=1$, $P_s$ is a rank-one orthogonal projection on $\C^2$ ($P_s^2=P_s=P_s^*$, $\tr P_s=1$), $s\mapsto P_s$ is continuous, and every rank-one orthogonal projection on $\C^2$ is of this form for exactly one $s$. Let
\[
X=\{x\in C(K;\C^2):P_sx(s)=x(s)\ \text{for all }s\in K\},\qquad\|x\|=\sup_{s\in K}\|x(s)\|_2,
\]
the module of continuous sections of the tautological line bundle over $\C P^1\cong S^2$, with the pointwise action of $C(K)$.
\begin{enumerate}[label=(\alph*)]
\item $X$ is a closed subspace of $C(K;\C^2)$ invariant under $C(K)$, and $\|fx\|\le\|f\|_\infty\|x\|$. For $s_0\in K$ and a unit vector $v\in P_{s_0}\C^2$, the section $x_v(t)=P_tv$ has norm one and $x_v(s_0)=v$; hence $\|fx_v\|\ge|f(s_0)|$, so $f\mapsto(x\mapsto fx)$ is isometric.
\item $X$ is generated by $u_1(s)=P_se_1$ and $u_2(s)=P_se_2$: for $x\in X$, $x(s)=P_sx(s)=x^{(1)}(s)u_1(s)+x^{(2)}(s)u_2(s)$, where $x^{(j)}$ are the coordinates of $x$.
\item $Z(X)=C(K)$: if $f_\alpha\in C(K)$ and $f_\alpha x\to Sx$ for all $x$, then $f_\alpha(s)=\langle f_\alpha(s)u_1(s),u_1(s)\rangle+\langle f_\alpha(s)u_2(s),u_2(s)\rangle$, since $\|u_1(s)\|_2^2+\|u_2(s)\|_2^2=\tr P_s=1$, so $(f_\alpha)$ converges uniformly to some $f\in C(K)$ and $S$ is multiplication by $f$.
\item $X$ is of AM-type, with one-dimensional fibres $X_s=P_s\C^2$ and $\|Q_sx\|=\|x(s)\|_2$. So Theorem~\ref{t:AM} applies, with $p=2$.
\item $X$ is not decomposable, and in particular not cyclic. As in Example~\ref{e:S2}, $X(z)_s\ne0$ iff $z(s)\ne0$. Since every fibre is one-dimensional, a decomposition $X=\bigoplus_{i\le q}X(z_i)$ would give, at each $s$, exactly one $i$ with $z_i(s)\ne0$; the corresponding sets are closed and partition the connected space $S^2$, so some $z_i$ vanishes nowhere. Then $\sigma(s)=z_i(s)/\|z_i(s)\|_2$ is a continuous map $S^2\to S^3\subseteq\C^2$ with $\sigma(s)\in P_s\C^2$, and $(s,\lambda)\mapsto\lambda\sigma(s)$ is a continuous bijection, hence a homeomorphism, of $S^2\times S^1$ onto $S^3$ (each unit vector of $\C^2$ lies in exactly one line $P_s\C^2$). This is impossible, since $S^3$ is simply connected and $S^2\times S^1$ is not. Equivalently, the Hopf fibration has no section.
\end{enumerate}
All fibres of $X$ are one-dimensional, yet $X$ is not cyclic: the number of generators is not determined by the dimensions of the fibres.
\end{example}

Although the modules of Examples~\ref{e:S2} and~\ref{e:hopf} are not decomposable, they are resolvable, so Proposition~\ref{p:res} applies to them. This is a special case of the following observation.

\begin{proposition}\label{p:bundle}
Let $K$ be a compact Hausdorff space, $E\to K$ a locally trivial real or complex vector bundle of finite positive rank, with a continuous function $v\mapsto\|v\|$ on the total space $E$ whose restriction $\|\cdot\|_s$ to each fibre $E_s$ is a norm, and $X=\Gamma(E)$ the Banach $C(K)$-module of continuous sections with $\|x\|=\sup_s\|x(s)\|_s$ and the pointwise action. Then $X$ is resolvable.
\end{proposition}

\begin{proof}
Choose open sets $U_1,\dots,U_r$ covering $K$ over each of which $E$ is trivial, with continuous frames $e_{i1},\dots,e_{id_i}$ on $U_i$ and continuous coordinate functionals $a_{ij}$, so that $v=\sum_ja_{ij}(v)e_{ij}(s)$ for $v$ in the fibre over $s\in U_i$. Let $(\varphi_i)$ be a partition of unity with $\supp\varphi_i\subseteq U_i$, and let $\psi_i\in C(K)$, $0\le\psi_i\le1$, with $\psi_i=1$ on $\supp\varphi_i$ and $\supp\psi_i\subseteq U_i$. By compactness of $\supp\psi_i$ there is $C_i$ with $\|e_{ij}(s)\|_s\le C_i$ and $|a_{ij}(v)|\le C_i\|v\|_s$ for $s\in\supp\psi_i$. Put $z_{ij}=\psi_ie_{ij}$, extended by $0$, so $z_{ij}\in X$, and
\[
R_{ij}x=g_{ij}(x)\,z_{ij},\qquad g_{ij}(x)(s)=\varphi_i(s)\,a_{ij}(x(s))\quad(s\in U_i),\qquad g_{ij}(x)=0\ \text{off}\ U_i .
\]
Then $g_{ij}(x)\in C(K)$, so $R_{ij}x\in X(z_{ij})$, and $\|R_{ij}x\|\le\|g_{ij}(x)\|_\infty\|z_{ij}\|\le C_i^2\|x\|$. Since $\psi_i=1$ on $\supp\varphi_i$, $\sum_jR_{ij}x=\varphi_ix$, and $\sum_{i,j}R_{ij}x=x$.
\end{proof}

\begin{corollary}\label{c:bundle}
For the modules of Examples~\ref{e:S2} and~\ref{e:hopf}, and more generally for every module $\Gamma(E)$ as in Proposition~\ref{p:bundle}, an operator $T$ that is weakly cyclically in a Banach operator ideal $\mathfrak A$, resp.\ cyclically completely continuous, resp.\ cyclically weakly compact, belongs to $\mathfrak A$, resp.\ is completely continuous, resp.\ weakly compact.
\end{corollary}

For nuclearity and disjointness preserving $T$ this also follows from Theorem~\ref{t:AM}, but Corollary~\ref{c:bundle} needs no disjointness preservation; for complete continuity and weak compactness it is new, and it answers for these modules the question raised in Remark~\ref{r:ccop}(5) below. Finitely generated modules of AM-type correspond to continuous fields of finite-dimensional normed spaces whose dimension may jump, and such fields need not be locally trivial; we do not know whether all of them are resolvable.

\section{Modules with an unconditional decomposition}\label{s:block}

By Proposition~\ref{p:res} and Theorem~\ref{t:AM}, a counterexample to the weak form needs a module that is neither resolvable nor of AM-type. In this section we study the model in which the blocks are given in advance.

\emph{The block model.} $X$ is a Banach space with a finite-dimensional decomposition $(F_n)$, $\dim F_n\le p$, on which $\ell_\infty$ acts blockwise with $\|fv\|\le C\|f\|_\infty\|v\|$ (equivalently, the decomposition is unconditional). We write $v_n=\mathbf 1_{\{n\}}v\in F_n$ and $P_A$ for the block projections. After renorming, $X$ is a Banach $C(\beta\N)$-module; its cyclic subspaces are the closed spans $X(z)$ of direction fields $z=(z_n)$, $z_n\in F_n$. Block-diagonal operators $T=\sum_nT_nP_n$ whose blocks $T_n:F_n\to Y$ have pairwise disjoint ranges are disjointness preserving. By Section~\ref{s:fm}, the part of a Bade complete module of multiplicity at most $p$ on which a compact disjointness preserving operator acts is of this form.

\begin{lemma}\label{l:c0}
Let $w\in X$ and let $R:X(w)\to Z$ be nuclear. For norm-one functionals $\eta_n\in Z'$,
\[
\sum_{n\le N}\bigl|\eta_n\bigl(R(\mathbf 1_{\{n\}}w)\bigr)\bigr|\le C\,\|w\|\,\nu(R)\qquad(N\in\N).
\]
\end{lemma}

\begin{proof}
Let $R=\sum_kf_k\otimes c_k$. The left side is at most $\sum_k\|c_k\|\sum_{n\le N}|f_k(\mathbf 1_{\{n\}}w)|$, and $\sum_{n\le N}|f(\mathbf 1_{\{n\}}w)|=f(\epsilon\mathbf 1_{[1,N]}w)\le C\|f\|\|w\|$ for suitable unimodular $\epsilon\in\ell_\infty$.
\end{proof}

\subsection{$c_0$-type targets}
Let $Y=c_0(Y_n)$ be the $c_0$-sum of Banach spaces $Y_n$, with block projections $P^Y_n$, and $T:X\to Y$ block-diagonal, $Tv=(T_nv_n)_n$. Consider
\[
\tau_N:=\sup_{\|v\|\le1}\sum_{n>N}\|T_nv_n\|\longrightarrow0\qquad(N\to\infty).\tag{U}
\]

\begin{lemma}\label{l:tail}
Let $W\subseteq X$ be a closed $\ell_\infty$-invariant subspace and $T|_W=\sum_kf_k\otimes c_k$ nuclear into $Y$. Then for $v\in W$,
$\sum_{n>N}\|T_nv_n\|\le C\|v\|\sum_k\|f_k\|\,\|P^Y_{>N}c_k\|$, and the right side tends to $0$ uniformly for $\|v\|\le1$.
\end{lemma}

\begin{proof}
$T_nv_n=\sum_kf_k(\mathbf 1_{\{n\}}v)P^Y_nc_k$, $\sup_{n>N}\|P^Y_nc_k\|=\|P^Y_{>N}c_k\|$ in a $c_0$-sum, and $\sum_n|f_k(\mathbf 1_{\{n\}}v)|\le C\|f_k\|\|v\|$ as in Lemma~\ref{l:c0}. Dominated convergence gives the last claim.
\end{proof}

\begin{theorem}\label{t:ufdd}
In the block model with $Y=c_0(Y_n)$, the following are equivalent: \textup{(a)} $T$ is nuclear; \textup{(b)} $T$ is weakly cyclically nuclear; \textup{(c)} condition \textup{(U)} holds.
\end{theorem}

\begin{proof}
(a)$\Rightarrow$(b) is trivial. (b)$\Rightarrow$(c): by Lemma~\ref{l:tail} with $W=X(v)$, $\sum_n\|T_nv_n\|<\infty$ for every $v$. If (U) fails, $\tau_N>2\delta$ for all $N$, and we find $N_1<N_2<\cdots$, unit vectors $v^{(k)}$ and finite $A_k\subseteq(N_k,N_{k+1}]$ with $\sum_{n\in A_k}\|T_nv^{(k)}_n\|>\delta$. Put $w=\sum_k2^{-k}\mathbf 1_{A_k}v^{(k)}$. Then $\mathbf 1_{A_k}v^{(k)}=2^k\mathbf 1_{A_k}w\in X(w)$ has norm at most $C$, contradicting Lemma~\ref{l:tail} for $W=X(w)$. (c)$\Rightarrow$(a): choose $N_0=0<N_1<\cdots$ with $\tau_{N_k}\le4^{-k}$ for $k\ge1$, and put $t_n=2^{-k}$, $S_n=2^kT_n$ for $N_k<n\le N_{k+1}$. Since $\tau_0\le C\sum_{n\le N_1}\|T_n\|+\tau_{N_1}<\infty$, the map $R:v\mapsto(S_nv_n)$ maps $X$ boundedly into $\ell_1(Y_n)$, with $\|R\|\le\tau_0+\sum_{k\ge1}2^k4^{-k}$, and $T=J_tR$, where $J_t:\ell_1(Y_n)\to c_0(Y_n)$ multiplies the $n$-th block by $t_n\to0$. Replacing $Y_n$ by $T_n(F_n)$, of dimension at most $p$, and choosing Auerbach bases $(y_{n,i},y^*_{n,i})$, $J_t=\sum_{i\le p}A_iD_tB_i$ with $B_i:(u_n)\mapsto(y^*_{n,i}(u_n))\in\ell_1$, $A_i:e_n\mapsto y_{n,i}$ of norm at most one, and $D_t:\ell_1\to c_0$ nuclear because $t\in c_0$, with $\nu(D_t)=\sup_n|t_n|$. This is the case $q=1$, $s=\infty$ of \cite[Theorem~4.4]{To}; Tong states it with target $\ell_\infty$, but his proof works verbatim in $\mathfrak N(\ell_1,c_0)$, since the finite sections take values in $\ell_\infty^n$, which is $1$-complemented in $c_0$ (see also \cite[Proposition~7.1]{DKO}).
\end{proof}

For $p=1$, condition (U) is the order continuity condition $\lambda\in(\mathcal D^\times)_a$ of \cite{DKO} for $c_0$-targets; Theorem~\ref{t:ufdd} says that it can be tested one direction field at a time.

\subsection{Reflexive block models: reduction to finite windows}
Now let $X$ be reflexive. Then the decomposition is shrinking.

\begin{lemma}\label{l:shr}
Let $W\subseteq X$ be closed and $\ell_\infty$-invariant, and $R:W\to Y$ nuclear. Then $\nu(RP_{>N}|_W)\to0$.
\end{lemma}

\begin{proof}
If $R=\sum_kf_k\otimes c_k$, then $\nu(RP_{>N})\le\sum_k\|f_k\circ P_{>N}\|\|c_k\|\to0$ by dominated convergence, since $\|f\circ P_{>N}\|\to0$ for $f\in W'$.
\end{proof}

\begin{proposition}\label{p:unif}
Let $X$ be reflexive and $T$ block-diagonal and weakly cyclically nuclear. Then $\tau'_N:=\sup_{\|v\|\le1}\nu(TP_{>N}|_{X(v)})\to0$.
\end{proposition}

\begin{proof}
If not, $\tau'_N>2\delta$ for all $N$; by Lemma~\ref{l:shr} there are $N_1<N_2<\cdots$, unit vectors $v^{(k)}$ and $A_k=(N_k,N_{k+1}]$ with $\nu(TP_{A_k}|_{X(v^{(k)})})>\delta$. For $w=\sum_k2^{-k}\mathbf 1_{A_k}v^{(k)}$ we have $P_{A_k}X(w)=P_{A_k}X(v^{(k)})$. Since $TP_{A_k}|_{X(v^{(k)})}=T|_{P_{A_k}X(w)}\circ P_{A_k}|_{X(v^{(k)})}$ and $T|_{P_{A_k}X(w)}$ is the restriction of $TP_{>N_k}|_{X(w)}\circ P_{A_k}|_{X(w)}$ to $P_{A_k}X(w)$, we get $\delta<C^2\nu(TP_{>N_k}|_{X(w)})$ for all $k$, contradicting Lemma~\ref{l:shr}.
\end{proof}

\begin{corollary}\label{c:dich}
Let $X$ be reflexive. If there is $\rho<\infty$ with $\nu(TP_A)\le\rho\sup_z\nu_w(TP_A;z)$ for all finite windows $A$, then every weakly cyclically nuclear block-diagonal $T$ is nuclear: the partial sums $TP_{\le N}$ are Cauchy in nuclear norm by Proposition~\ref{p:unif}.
\end{corollary}

Let $Y$ have a $1$-unconditional decomposition $(Y_n)$ with $T(F_n)\subseteq Y_n$. On a finite window $A$, trace duality gives $\nu(T|_{X_A})=\sup|\tr(TB)|$ over $B:Y_A\to X_A$, $\|B\|\le1$. The blockwise sign changes $M_\epsilon$ on $X$ and $M'_\epsilon$ on $Y$ are isometries with $M'_\epsilon TM_\epsilon=T$; averaging $M_\epsilon BM'_\epsilon$ over $\epsilon$ we may assume that $B$ is block-diagonal, $B(Y_n)\subseteq F_n$.

\begin{proposition}\label{p:rank1}
\begin{enumerate}[label=(\arabic*)]
\item If $\dim Y_n=1$ for all $n$, then $\nu(T|_{X_A})=\sup_z\nu_w(T|_{X_A};z)$ on every finite window.
\item If each $Y_n$ has a basis $(y_{n,i})_{i\le d}$ whose coordinate projections $Q_i:\sum_{n,j}t_{n,j}y_{n,j}\mapsto\sum_nt_{n,i}y_{n,i}$ satisfy $\|Q_i\|\le K$, then $\nu(T|_{X_A})\le dK\sup_z\nu_w(T|_{X_A};z)$.
\end{enumerate}
In both cases, for reflexive $X$, weakly cyclically nuclear block-diagonal operators are nuclear.
\end{proposition}

\begin{proof}
(1) A block-diagonal $B$ maps $\sum_nt_ny_n$ to $\sum_nt_nz_n$, $z_n=By_n\in F_n$, so $B(Y_A)\subseteq X(z)$ for $z=\sum_nz_n$, and $|\tr(TB)|=|\tr(T|_{X(z)}B)|\le\nu_w(T;z)$. (2) $B=\sum_iBQ_i$, and each $BQ_i$ is of the type in (1), with norm at most $K$.
\end{proof}

So a counterexample to the weak form needs a non-resolvable domain (Proposition~\ref{p:res}) \emph{and} a non-decomposable target. By Corollary~\ref{c:dich} and Proposition~\ref{p:rank1}, for reflexive block models the weak form is a question about finite windows; an intrinsic description of the modules for which it holds, for instance in terms of Tzafriri's property~(D) at the atomic level \cite{Tz66}, would be of interest.

\section{The weak form fails: a central operator on $Z_2$}\label{s:Z2ce}

Throughout this section $X=Z_2$ (Section~\ref{ss:Z2}) with the invariant norm $\|\cdot\|$ of Section~\ref{ss:Z2}. Estimates are computed with the quasi-norm $\|\cdot\|_0$ wherever this is convenient (as for $\Phi$ and $\Psi$ in Step~2 below) and transferred to $\|\cdot\|$ at the cost of the factor $C_0^2$, which does not depend on $m$ and is absorbed into the universal constants; $E_m$ is the span of $m$ blocks (by permutation invariance, any $m$ blocks span an isometric copy of $E_m$), and constants $C,C',c,\dots$ are universal. A \emph{direction field} on a set $\Lambda$ of blocks is $z=(z_k)_{k\in\Lambda}$, $0\ne z_k\in F_k$, and $X(z)=\{\sum_kt_kz_k\}$. A projection $P$ onto $X(z)$ is \emph{diagonal} if $P(F_k)\subseteq\spn z_k$ for all $k$.

\begin{theorem}\label{t:proj}
There are $c>0$ and $m_0$ such that for $m\ge m_0$ every diagonal projection of $E_m$ onto a direction-field subspace $X(z)$, $z$ defined on all $m$ blocks, has norm at least $c\log m$ with respect to the norm $\|\cdot\|$. Since $C_0^{-1}\|\cdot\|_0\le\|\cdot\|\le C_0\|\cdot\|_0$, the same holds for the quasi-norm $\|\cdot\|_0$, with $c$ replaced by $c/C_0^2$.
\end{theorem}

\begin{proof}
Let $P$ be such a projection and $M=\|P\|$ its norm with respect to $\|\cdot\|$. Throughout the proof $\|\cdot\|_2$ is the norm of $\ell_2$, and we keep track of which of $\|\cdot\|$ and $\|\cdot\|_0$ is used: averaging (Step~3) requires the convex norm $\|\cdot\|$, while the test vectors (Steps~2 and~4) are evaluated in the quasi-norm $\|\cdot\|_0$. For a linear map $S$ on $E_m$ we have $\|Sz\|_0\le C_0^2\|S\|\,\|z\|_0$, and conversely, if $\|Sz\|_0\le a\|z\|_0$ for all $z$, then $\|S\|\le C_0^2a$ (Section~\ref{ss:Z2}). Put $L=\frac12\log m$.

\emph{Step 1: classes.} Write $z_k=(a_k,b_k)$. If $b_k\ne0$, rescale to $z_k=(\gamma_k,1)$; this changes neither $X(z)$ nor $P$. Split the blocks into the class $\Lambda_\infty$ of those with $b_k=0$ or $|\gamma_k|\ge L^2$, and the classes $\Lambda_j=\{k:\operatorname{Re}\gamma_k\in[\operatorname{Re}j,\operatorname{Re}j+1),\ \operatorname{Im}\gamma_k\in[\operatorname{Im}j,\operatorname{Im}j+1),\ |\gamma_k|<L^2\}$, where $j$ runs over the Gaussian integers $\mathbb Z+i\mathbb Z$ with $|j|\le2L^2$ (for real scalars only $j\in\mathbb Z$ occurs). Thus $|\gamma_k-j|\le\sqrt2$ for $k\in\Lambda_j$. There are at most $C L^4$ classes, so one of them, $\Lambda$, has $m'=|\Lambda|\ge m/(CL^4)$ and $L'=\frac12\log m'\ge\frac12L$ for large $m$. Since $P$ is diagonal and $\|P_\Lambda\|\le1$, $P_\Lambda P|_{E_\Lambda}$ is a diagonal projection of $E_\Lambda$ onto $X(z_\Lambda)$ with $\|P_\Lambda P|_{E_\Lambda}\|\le M$, hence $\|P_\Lambda Pz\|_0\le C_0^2M\|z\|_0$ for $z\in E_\Lambda$.

\emph{Step 2: shear to a constant field.} If $\Lambda=\Lambda_j$, let $t_k=\gamma_k-j$, so $|t_k|\le\sqrt2\le2$ (both the real and the imaginary part of $j$ have been subtracted), and $\Phi(x,y)=(x-t\circ y,y)$. Then $\|\Phi^{\pm1}z\|_0\le3\|z\|_0$, since $\|x\mp t\circ y-F(y)\|_2+\|y\|_2\le\|x-F(y)\|_2+3\|y\|_2$, and $\Phi$ maps $X(z_\Lambda)$ onto $X_j:=\{(jv,v)\}$. If $\Lambda=\Lambda_\infty$, let $t_k=1/\gamma_k$ ($t_k=0$ if $b_k=0$), so $|t_k|\le L^{-2}$, and $\Psi(x,y)=(x,y-t\circ x)$. By \ref{Z1}, \ref{Z2} and $\|x\|_2\le(2+\log m)\|(x,y)\|_0$ on $E_m$,
\[
\|\Psi(x,y)\|_0\le\|x-F(y)\|_2+\|F(t\circ x)\|_2+K_0(\|y\|_2+\|t\circ x\|_2)+\|y\|_2+\|t\circ x\|_2\le C\|(x,y)\|_0,
\]
since $\|t\circ x\|_2\le L^{-2}(2+\log m)\|(x,y)\|_0$ and $\|F(t\circ x)\|_2\le(1+\log m)\|t\circ x\|_2$; the same holds for $\Psi^{-1}$. $\Psi$ maps $X(z_\Lambda)$ onto $S_\Lambda=\{(v,0)\}$. In both cases conjugation gives a projection $P_1$ of $E_\Lambda$ onto a constant-field subspace ($X_j$ or $S_\Lambda$) with $\|P_1z\|_0\le CM\|z\|_0$, and hence $\|P_1\|\le CM$ in the norm $\|\cdot\|$; here and below $C$ denotes universal constants, which may include powers of $C_0$.

\emph{Step 3: symmetrization (in $\|\cdot\|$).} $X_j$ and $S_\Lambda$ are invariant under permutations and sign changes of the blocks in $\Lambda$, which are isometries for $\|\cdot\|$ (and for $\|\cdot\|_0$). Averaging $gP_1g^{-1}$ over this finite group gives a projection $P_0$ onto the same subspace with $\|P_0\|\le\|P_1\|\le CM$; this uses the convexity of $\|\cdot\|$. $P_0$ commutes with the group. Hence $P_0(x,y)=(jw,w)$, resp.\ $(w,0)$, with $w=\alpha x+\beta y$ for scalars $\alpha,\beta$, and $\alpha j+\beta=1$, resp.\ $\alpha=1$. Returning to the quasi-norm, $\|P_0z\|_0\le CM\|z\|_0$ for $z\in E_\Lambda$.

\emph{Step 4: multiscale test vectors (in $\|\cdot\|_0$).} For $S\subseteq\Lambda$ with $|S|=s$ let $y=s^{-1/2}\mathbf 1_S$, so that $\|y\|_2=1$, $F(y)=-\ell y$ with $\ell=\frac12\log s\in[0,L']$, and $u=(F(y),y)$ has $\|u\|_0=1$.

\emph{Case $X_j$.} $P_0u=(jw,w)$ with $w=(\beta-\alpha\ell)y=(1-\alpha r)y$, $r=j+\ell$, which is flat on $S$; so $jw-F(w)=rw$ and $\|P_0u\|_0=|1-\alpha r|\,(|r|+1)$. Thus $|q(r)|\le CM$ for $q(r)=r-\alpha r^2$ and every $r=j+\frac12\log s$, $1\le s\le m'$. Take $r_1=j$, $r_3=j+L'$ and $r_2=j+\frac12\log\lfloor\sqrt{m'}\rfloor$; the gaps $h_1=r_2-r_1$, $h_2=r_3-r_2$ are real and lie in $[\frac{L'}2-1,\frac{L'}2+1]$. Write $CM=\varepsilon L'$, so $|q(r_i)|\le\varepsilon L'$, and let $L'$ be large. The second divided difference of $q$ is $-\alpha$, so $|\alpha|\le\sum_i|q(r_i)|/\prod_{k\ne i}|r_i-r_k|\le24\varepsilon/L'$. The first divided differences give $|1-\alpha(r_1+r_2)|\le2\varepsilon L'/h_1\le5\varepsilon$ and $|1-\alpha(r_2+r_3)|\le5\varepsilon$. Since $(r_1+r_2)+(r_2+r_3)=4r_2+(h_2-h_1)$,
\[
\bigl|\alpha r_2-\tfrac12\bigr|\le\tfrac52\varepsilon+\tfrac14|\alpha|\,|h_2-h_1|\le3\varepsilon .
\]
If $\varepsilon<\frac1{12}$, then $|\alpha r_2|\ge\frac14$ and $|1-\alpha r_2|\ge\frac14$, so $|r_2|\ge1/(4|\alpha|)\ge L'/(96\varepsilon)$ and $\varepsilon L'\ge|q(r_2)|\ge L'/(384\varepsilon)$, i.e.\ $\varepsilon\ge\frac1{20}$. In all cases $\varepsilon\ge\frac1{20}$, that is, $M\ge L'/(20C)$.

\emph{Case $S_\Lambda$.} $P_0u=((\beta-\ell)y,0)$, so $|\beta-\ell|=\|P_0u\|_0\le CM$; and $\|(0,e_k)\|_0=1$, $P_0(0,e_k)=(\beta e_k,0)$, so $|\beta|\le CM$. With $\ell=L'$, $M\ge L'/(2C)$.

Since $L'\ge\frac14\log m$, the theorem follows.
\end{proof}

This is a quantitative, block-compatible form of the theorem of Kalton and Peck that $Z_2$ has no complemented subspace with an unconditional basis \cite[Corollary~6.9]{KP}. Its qualitative core is the observation of Johnson, Lindenstrauss and Schechtman that an operator acting by the same $2\times2$ matrix on every block of $Z_2$ is bounded only if the matrix is of the form $\bigl(\begin{smallmatrix}\alpha&\beta\\0&\alpha\end{smallmatrix}\bigr)$ in the basis $(e_n,0),(0,e_n)$ \cite[Proposition~3]{JLS}; a projection onto a constant-field subspace never has this form, which is what Step~4 quantifies. The same logarithmic scale appears in the result of Gordon, Junge, Meyer and Reisner that the local unconditional structure constant of the span of the first $n$ blocks of $Z_2$ is of order $\log n$ \cite{GJMR}.

For a direction field $z$ in $E_n$ (possibly defined on fewer than $n$ blocks) let $J_z:X(z)\to E_n$ be the inclusion, and put
\[
s(n)=\sup_z\nu(J_z)\le Cn .
\]

\begin{corollary}\label{c:so}
There is $C$ such that
\[
\frac{n}{C(2+\log n)}\le s(n)\le\frac{Cn}{2+\log n}\qquad(n\in\N).
\]
\end{corollary}

\begin{proof}
\emph{Lower bound.} Let $G_n=\{(x,0)\}\cap E_n=X(z)$ with $z=((e_j,0))_{j\le n}$, $J_n:G_n\to E_n$ the inclusion and $R_n:E_n\to G_n$, $R_n(x,y)=(x,0)$. Since $\|(x,0)\|_0=\|x\|_2\le(2+\log n)\|(x,y)\|_0$ (Section~\ref{ss:Z2}), $\|R_n\|\le C(2+\log n)$. As $R_nJ_n=I_{G_n}$ and $\dim G_n=n$, $n=\tr(R_nJ_n)\le\|R_n\|\,\nu(J_n)\le C(2+\log n)s(n)$.

\emph{Upper bound.} Let $z$ be a direction field on $m\le n$ blocks. By trace duality, $\nu(J_z)=\sup\{|\tr(BJ_z)|:B:E_n\to X(z),\ \|B\|\le1\}$. Averaging over block sign changes (isometries of $E_n$ that preserve $X(z)$) we may assume that $B$ is diagonal: $Bv=\sum_k\beta_k(v_k)z_k$. Normalize $\|z_k\|=1$ and put $\mu_k=\beta_k(z_k)$, so that $Bz_k=\mu_kz_k$, $|\mu_k|\le1$ and $\tr(BJ_z)=\sum_k\mu_k$. After multiplying $B$ by a unimodular scalar, $|\tr(BJ_z)|=\operatorname{Re}\sum_k\mu_k$. For $\varepsilon\in(0,1]$ let $\Lambda=\{k:\operatorname{Re}\mu_k\ge\varepsilon\}$. Then
\[
|\tr(BJ_z)|\le\varepsilon m+|\Lambda| .
\]
The operator $D_{1/\mu}\mathbf 1_\Lambda B$ restricted to $E_\Lambda$ is a diagonal projection onto $X(z_\Lambda)$; since $X(z_\Lambda)$ has a $C$-unconditional basis $(z_k)$ and $|1/\mu_k|\le1/\varepsilon$ on $\Lambda$, its norm is at most $C'/\varepsilon$. By Theorem~\ref{t:proj}, $|\Lambda|<m_0$ or $c\log|\Lambda|\le C'/\varepsilon$, so $|\Lambda|\le\max\bigl(m_0,e^{C'/(c\varepsilon)}\bigr)$. If $m\ge e^4$, take $\varepsilon=\min\bigl(1,2C'/(c\log m)\bigr)$; then $e^{C'/(c\varepsilon)}\le\max(e^{C'/c},\sqrt m)$, and
\[
\nu(J_z)\le\frac{2C'}{c}\,\frac{m}{\log m}+m_0+e^{C'/c}+\sqrt m\le\frac{C''m}{2+\log m}.
\]
For $m<e^4$ use $\nu(J_z)\le Cm$. Since $m\mapsto m/(2+\log m)$ is increasing, $s(n)\le C'''n/(2+\log n)$.
\end{proof}

The lower bound in Corollary~\ref{c:so} uses the projection $(x,y)\mapsto(x,0)$ on a window of length $n$, whose norm is of order $\log n$. Damping it by the weight $1/\log(n+1)$ gives a bounded operator on all of $Z_2$. This is the key to the lower bound in Theorem~\ref{t:ce}.

\begin{lemma}\label{l:weight}
Let $m_n=1/\log(n+1)$, $n\in\N$. The operator $B(x,y)=(m\circ x,0)$ is bounded on $Z_2$, with $\|B(x,y)\|_0\le2\|(x,y)\|_0$, hence $\|B\|\le2C_0^2$.
\end{lemma}

\begin{proof}
Since $(x',0)\in Z_2$ with $\|(x',0)\|_0=\|x'\|_2$ for every $x'\in\ell_2$, and $\|m\circ(x-F(y))\|_2\le\|x-F(y)\|_2/\log2$, it suffices to show $\|m\circ F(y)\|_2\le\sqrt2\,\|y\|_2$. By homogeneity let $\|y\|_2=1$, so that $|F(y)_n|=|y_n|\log(1/|y_n|)$ when $y_n\ne0$. If $|y_n|\ge1/(n+1)$, then $\log(1/|y_n|)\le\log(n+1)$ and $m_n|F(y)_n|\le|y_n|$. If $|y_n|<1/(n+1)$ and $n\ge2$, then $|y_n|<1/3<1/e$, and since $t\mapsto t\log(1/t)$ is increasing on $(0,1/e]$, $m_n|F(y)_n|\le1/(n+1)$. For $n=1$, $m_1|F(y)_1|\le1/(e\log2)<0.54$. Hence
\[
\|m\circ F(y)\|_2^2\le\sum_n|y_n|^2+0.3+\sum_{n\ge2}(n+1)^{-2}<2 .\qedhere
\]
\end{proof}

For $\lambda\in c_0$ let $\lambda^*$ be the decreasing rearrangement of $(|\lambda_n|)_n$, with the zero terms omitted if infinitely many terms are nonzero, and put
\[
\Lambda(\lambda)=\sum_n\frac{\lambda^*_n}{\log(n+1)}\in[0,\infty] .
\]

\begin{theorem}\label{t:ce}
Let $\lambda\in c_0$ and let $D_\lambda=\sum_n\lambda_nP_n$ be the corresponding central operator on $Z_2$; it is compact and disjointness preserving.
\begin{enumerate}[label=(\alph*)]
\item If $\Lambda(\lambda)<\infty$, then $D_\lambda|_{X(w)}:X(w)\to Z_2$ is nuclear for every $w\in Z_2$, and $\sup_w\nu_w(D_\lambda;w)\le C\Lambda(\lambda)$.
\item Let $w_0=\sum_n2^{-n}(e_n,0)$, so that $X(w_0)=\{(x,0):x\in\ell_2\}$. If $D_\lambda|_{X(w_0)}:X(w_0)\to Z_2$ is nuclear, then $\Lambda(\lambda)\le C\nu_w(D_\lambda;w_0)$.
\item $D_\lambda$ is nuclear iff $D_\lambda$ is integral iff $\sum_n|\lambda_n|<\infty$.
\end{enumerate}
In particular, $D_\lambda$ is weakly cyclically nuclear iff $\Lambda(\lambda)<\infty$, and then $\sup_w\nu_w(D_\lambda;w)\asymp\Lambda(\lambda)$. For $\lambda_n=1/((n+1)\log(n+1))$, $D_\lambda$ is weakly cyclically nuclear, but neither nuclear nor integral.
\end{theorem}

\begin{proof}
$D_\lambda$ is compact because $\lambda\in c_0$ and the blocks are finite-dimensional, and it is central, hence disjointness preserving.

\emph{Reduction.} Let $M_\sigma$ be multiplication by the unimodular sequence $\sigma=(\operatorname{sign}\lambda_n)$ (with $\operatorname{sign}0=1$); $M_\sigma$ is an isometry, commutes with $\ell_\infty$, maps each cyclic subspace onto itself, and $D_\lambda=M_\sigma D_{|\lambda|}$. Let $N_\lambda=\N$ if only finitely many $\lambda_n$ are nonzero, and $N_\lambda=\{n:\lambda_n\ne0\}$ otherwise; in both cases there is a bijection $\pi:\N\to N_\lambda$ with $|\lambda_{\pi(k)}|=\lambda^*_k$ (in the first case the zeros fill the tail). Let $U_\pi$ map the $k$-th block onto the $\pi(k)$-th block, $U_\pi(x,y)=(x\circ\pi^{-1},y\circ\pi^{-1})$, extended by $0$ off $N_\lambda$. Since $F$ commutes with such relabelings, $U_\pi$ is an isometry of $Z_2$ onto $P_{N_\lambda}Z_2$ for the quasi-norm $\|\cdot\|_0$, and $V=U_\pi^{-1}P_{N_\lambda}$ satisfies $\|Vz\|_0\le\|z\|_0$, because $P_{N_\lambda}$ is a $\|\cdot\|_0$-contraction: with $a=\|\mathbf 1_{N_\lambda}y\|_2/\|y\|_2\in(0,1]$ we have $F(\mathbf 1_{N_\lambda}y)=\mathbf 1_{N_\lambda}F(y)+\mathbf 1_{N_\lambda}y\log(1/a)$, so $\|P_{N_\lambda}(x,y)\|_0\le\|x-F(y)\|_2+\|y\|_2\,a(1+\log(1/a))\le\|(x,y)\|_0$. Hence $V$ maps the unit ball of $\|\cdot\|_0$ into itself, so it is a contraction for the convexified norm $\|\cdot\|$, and $\|z\|=\|VU_\pi z\|\le\|U_\pi z\|\le\|z\|$: $U_\pi$ is a $\|\cdot\|$-isometry onto $P_{N_\lambda}Z_2$. Then $D_{|\lambda|}=U_\pi D_{\lambda^*}V$, and $U_\pi$ and $V$ map cyclic subspaces onto cyclic subspaces and $X(w_0)$ into $X(w_0)$. Hence all three statements are invariant under passing from $\lambda$ to $\lambda^*$, up to universal constants, and we may assume that $\lambda=\lambda^*$ is nonnegative and decreasing.

(a) Let $I_j=[2^j,2^{j+1})\cap\N$, $j\ge0$, so $|I_j|=2^j$. For $w\in Z_2$ put $w_j=\mathbf 1_{I_j}w$; then $P_{I_j}X(w)=X(w_j)$, and $D_\lambda$ maps $X(w_j)$ into itself with norm at most $C\lambda_{2^j}$, since $\ell_\infty$ acts boundedly. So
\[
D_\lambda|_{X(w)}=\sum_jJ_{w_j}\circ D_\lambda|_{X(w_j)}\circ P_{I_j}|_{X(w)},
\]
where $J_{w_j}:X(w_j)\to E_{I_j}\subseteq Z_2$ is the inclusion, and by Corollary~\ref{c:so}
\[
\nu_w(D_\lambda;w)\le C\sum_j\lambda_{2^j}\,s(2^j)\le C'\sum_j\frac{2^j\lambda_{2^j}}{2+j\log2}.
\]
For $j\ge1$ and $n\in I_{j-1}$ we have $\lambda_n\ge\lambda_{2^j}$ and $\log(n+1)\le j\log2$, so $\sum_{n\in I_{j-1}}\lambda_n/\log(n+1)\ge2^{j-1}\lambda_{2^j}/(j\log2)\ge\frac12\cdot2^j\lambda_{2^j}/(2+j\log2)$; the term $j=0$ is $\lambda_1/2\le\Lambda(\lambda)$. Hence the right side is at most $C''\Lambda(\lambda)$.

(b) Let $B$ be the operator of Lemma~\ref{l:weight} and $G_N=\spn\{(e_n,0):n\le N\}=X(\mathbf 1_{[1,N]}w_0)\subseteq X(w_0)$. The operator $W_N=P_{\le N}B\,D_\lambda|_{G_N}:G_N\to G_N$ satisfies $W_N(e_n,0)=m_n\lambda_n(e_n,0)$, so
\[
\sum_{n\le N}\frac{\lambda_n}{\log(n+1)}=\tr W_N\le\|P_{\le N}B\|\,\nu\bigl(D_\lambda|_{G_N}:G_N\to Z_2\bigr)\le C\,\nu_w(D_\lambda;w_0).
\]
Let $N\to\infty$.

(c) If $\sum_n|\lambda_n|<\infty$, then $D_\lambda=\sum_n\lambda_nP_n$ converges in nuclear norm, since $\nu(P_n)\le2\|P_n\|$. Conversely, let $D_\lambda$ be integral. Then $D_{|\lambda|}=M_\sigma^{-1}D_\lambda$ is integral, and so is its restriction $D_N=D_{|\lambda|}|_{E_N}:E_N\to Z_2$, with $i(D_N)\le i(D_\lambda)$. Since $E_N$ is finite-dimensional, $i(D_N)=\nu(D_N)$ by \ref{F1}, and $P_{\le N}D_N\in L(E_N)$ has trace $2\sum_{n\le N}|\lambda_n|$; hence $2\sum_{n\le N}|\lambda_n|\le\|P_{\le N}\|\,\nu(D_N)\le i(D_\lambda)$. So $\sum_n|\lambda_n|<\infty$.

For $\lambda_n=1/((n+1)\log(n+1))$, which is decreasing, $\Lambda(\lambda)=\sum_n1/((n+1)\log^2(n+1))<\infty$ and $\sum_n\lambda_n=\infty$.
\end{proof}

So the weak form fails by exactly one logarithm: on central operators, weak cyclic nuclearity is the summability of $\lambda^*_n/\log(n+1)$, nuclearity that of $\lambda_n$. From now on, $D_\lambda$ denotes the operator of Theorem~\ref{t:ce} with $\lambda_n=1/((n+1)\log(n+1))$, unless stated otherwise. It is nevertheless $1$-summing, and $r$-nuclear for every $r>1$. In (d), $B_q$ denotes the upper Khintchine constant, $(\mathbb E|\sum_j\varepsilon_ja_j|^q)^{1/q}\le B_q\|a\|_2$ for independent signs $\varepsilon_j$ \cite[1.10]{DJT}; $B_q=1$ for $q\le2$, and $B_q\le C\sqrt q$ (for complex $a$ at the cost of a factor $2$). The $r$-nuclear norm is that of \cite[Section~2]{DKO}: $\nu_r(S)=\inf\|\sigma\|_r\,w_{r'}((y_k))$ over representations $S=\sum_k\sigma_kx_k^*\otimes y_k$ with $\|x_k^*\|\le1$.

\begin{proposition}\label{p:Dpi1}
\begin{enumerate}[label=(\alph*)]
\item $s(n)\ge n/(C(2+\log n))$ (Corollary~\ref{c:so}).
\item $\pi_1(I_{E_n})\le C\sqrt n\,(2+\log n)^2$.
\item The operator $D_\lambda$ of Theorem~\ref{t:ce} is $1$-summing; hence $D_\lambda\in\Pi_1\setminus\mathfrak I$, and $D_\lambda\in\Pi_2=\mathfrak I_2$.
\item For $1<r<\infty$, $\nu_r(I_{\ell_2^t})\le B_{r'}\sqrt t$ and $\nu_r(I_{E_n})\le CB_{r'}\sqrt n\,(2+\log n)^2$. Hence $D_\lambda\in\mathfrak N_r\subseteq\mathfrak I_r$ for every $1<r<\infty$.
\end{enumerate}
\end{proposition}

\begin{proof}
(a) This is the lower bound in Corollary~\ref{c:so}.

(b) Let $H_n=\ell_2^n\oplus_2\ell_2^n$ and $U_n:E_n\to H_n$, $U_n(x,y)=(x,y)$. By \ref{Z2} and $\|x\|_2\le(2+\log n)\|(x,y)\|_0$ we get $\|U_n\|,\|U_n^{-1}\|\le C(2+\log n)$. Since $\pi_1(I_{H_n})\le C\sqrt{2n}$, $\pi_1(I_{E_n})\le\|U_n^{-1}\|\,\pi_1(I_{H_n})\,\|U_n\|\le C\sqrt n(2+\log n)^2$.

(c) Let $I_j=[2^j,2^{j+1})\cap\N$ as in the proof of Theorem~\ref{t:ce}. Then $D_\lambda=\sum_jD_\lambda P_{I_j}$, $P_{I_j}Z_2$ is isometric to $E_{2^j}$ by permutation invariance, $\|P_{I_j}\|\le1$, and $D_\lambda$ has norm at most $\lambda_{2^j}\le C2^{-j}/(1+j)$ on $P_{I_j}Z_2$ (Section~\ref{ss:Z2}). So $\pi_1(D_\lambda P_{I_j})\le C2^{-j}(1+j)^{-1}\pi_1(I_{E_{2^j}})$, and by (b)
\[
\pi_1(D_\lambda)\le C\sum_j\frac{(2+j)^2}{(1+j)\,2^{j/2}}<\infty .
\]
Finally $\Pi_1\subseteq\Pi_2=\mathfrak I_2$. The same argument, after the reduction in the proof of Theorem~\ref{t:ce}, shows that $D_\mu\in\Pi_1$ for every $\mu\in c_0$ with $\sum_j\mu^*_{2^j}2^{j/2}(1+j)^2<\infty$.

(d) Let $\mathcal E=\{-1,1\}^t$, $v_\varepsilon=t^{-1/2}\sum_{j\le t}\varepsilon_je_j$ and $f_\varepsilon(x)=t^{-1/2}\sum_{j\le t}\varepsilon_jx_j$, so that $\|v_\varepsilon\|_2=\|f_\varepsilon\|=1$. Since $2^{-t}\sum_\varepsilon\varepsilon_i\varepsilon_j=\delta_{ij}$,
\[
I_{\ell_2^t}=\sum_{\varepsilon\in\mathcal E}t2^{-t}\,f_\varepsilon\otimes v_\varepsilon ,\qquad\bigl\|(t2^{-t})_\varepsilon\bigr\|_{\ell_r}=t\,2^{-t/r'} .
\]
For $\|f\|_2\le1$, Khintchine's inequality gives $\sum_\varepsilon|f(v_\varepsilon)|^{r'}=2^tt^{-r'/2}\,\mathbb E\bigl|\sum_jf_j\varepsilon_j\bigr|^{r'}\le2^tt^{-r'/2}B_{r'}^{r'}$, so $w_{r'}((v_\varepsilon))\le B_{r'}2^{t/r'}t^{-1/2}$ and $\nu_r(I_{\ell_2^t})\le B_{r'}\sqrt t$. With $U_n$ and $H_n=\ell_2^{2n}$ as in (b), $\nu_r(I_{E_n})\le\|U_n^{-1}\|\,\nu_r(I_{H_n})\,\|U_n\|\le CB_{r'}\sqrt n(2+\log n)^2$, and as in (c),
\[
\nu_r(D_\lambda)\le C\sum_j\lambda_{2^j}\,\nu_r(I_{E_{2^j}})\le CB_{r'}\sum_j\frac{(2+j)^2}{(1+j)\,2^{j/2}}<\infty .
\]
Finally $\mathfrak N_r\subseteq\mathfrak I_r$ \cite[Section~2]{DKO}.
\end{proof}

\begin{remark}\label{r:Dr}
(1) For $r=2$ the bound in (d) is exact, since $\nu_2\ge\pi_2$ and $\pi_2(I_{\ell_2^t})=\sqrt t$. As $r\to1$, $B_{r'}\to\infty$, in accordance with $D_\lambda\notin\mathfrak I$. Thus the weak form fails on $Z_2$ for $\mathfrak N$ and $\mathfrak I$, but $D_\lambda$ is not a counterexample for $\mathfrak N_r$ or $\mathfrak I_r$ with $r>1$.

(2) By the argument of Theorem~\ref{t:ce}(a), every $D_\mu$ with $\Lambda(\mu)<\infty$ belongs to every Banach operator ideal $(\mathfrak A,\alpha)$ with $\alpha(I_{E_n})=O(n/\log n)$, that is, by Corollary~\ref{c:so}, with $\alpha(I_{E_n})=O(s(n))$: after the reduction in the proof of Theorem~\ref{t:ce}, which gives $\alpha(D_\mu)\le\alpha(D_{\mu^*})$, we have $\alpha(D_{\mu^*})\le\sum_j\mu^*_{2^j}\alpha(I_{E_{2^j}})\le C\Lambda(\mu)$. For $\mathfrak N$ itself $\nu(I_{E_n})\ge\tr I_{E_n}=2n$, and the gap between $2n$ and $s(n)\asymp n/\log n$ is exactly what Theorem~\ref{t:ce} exploits. Lemma~\ref{l:weight} shows that the lower bounds of Corollary~\ref{c:so} on all dyadic windows are attained simultaneously on the single cyclic subspace $X(w_0)$, with one bounded test operator. The representation of $I_{\ell_2^t}$ by sign averages is the same device as the representation $\mathbb E_\varepsilon\,\varepsilon\otimes\varepsilon$ of the formal identity $\ell_1^n\to\ell_\infty^n$ in \cite[Section~9]{DKO}.
\end{remark}

\begin{remark}\label{r:Z2strict}
$D_\lambda$ is not strictly cyclically nuclear. Let $w$ be a direction field with full support. Then $D_\lambda w$ has the same support, so $Y(D_\lambda w)=X(w)$, and $D_\lambda:X(w)\to X(w)$ is diagonal with respect to an unconditional basis, with diagonal entries $\lambda_n$. Its finite sections have traces $\sum_{n\le N}\lambda_n\to\infty$, so it is not nuclear (by the argument of Lemma~\ref{l:shr}, a nuclear diagonal operator on a space with a shrinking unconditional basis has summable diagonal). More generally, in the block model a central operator $D_\lambda$ with $\sum_n|\lambda_n|<\infty$ is nuclear and strictly cyclically nuclear by Proposition~\ref{p:red}; conversely, if $D_\lambda$ is strictly cyclically nuclear, then testing on a direction field $w$ with full support and using a unimodular diagonal operator on $X(w)$ shows $\sum_n|\lambda_n|\le C\nu_s(D_\lambda;w)<\infty$. So central operators are never counterexamples to the strict form, as long as the block dimension is bounded; compare Example~\ref{e:unb}. By Proposition~\ref{p:Dpi1}, the operator of Theorem~\ref{t:ce} is nevertheless $1$-summing, and $r$-nuclear for every $r>1$.
\end{remark}

The same two estimates show that a nuclear disjointness preserving operator need not be strictly cyclically nuclear, even if its domain is cyclic, and they determine exactly when this happens for diagonal maps.

\begin{example}\label{e:conv}
Let $X=\ell_2$ with the coordinatewise action of $\ell_\infty$, a cyclic Bade complete module of multiplicity one, and $Y=Z_2$. For $\lambda\in c_0$ let
\[
T_\lambda:\ell_2\to Z_2,\qquad T_\lambda e_n=\lambda_n(e_n,0).
\]
$T_\lambda$ is an $\ell_\infty$-module map, hence disjointness preserving.
\begin{enumerate}[label=(\alph*)]
\item \emph{$T_\lambda$ is nuclear iff $\Lambda(\lambda)<\infty$, and then $\nu(T_\lambda)\asymp\Lambda(\lambda)$.} As in the proof of Theorem~\ref{t:ce} (including the case of finitely many nonzero $\lambda_n$, where a permutation of $\N$ is used), a simultaneous relabeling of the coordinates of $\ell_2$ and of the blocks of $Z_2$, and a unimodular multiplier, reduce the claim to decreasing $\lambda=\lambda^*\ge0$. Let $z_j=\sum_{n\in I_j}(e_n,0)$. Then $Y(z_j)=\{(x,0):\supp x\subseteq I_j\}$ is $C_0$-isomorphic to $\ell_2(I_j)$ (Section~\ref{ss:Z2}), and $T_\lambda=\sum_jJ_{z_j}U_jD^{(j)}P_{I_j}$, where $D^{(j)}$ is the diagonal operator on $\ell_2(I_j)$ with entries $\lambda_n$, of norm $\lambda_{2^j}$, $U_j:\ell_2(I_j)\to Y(z_j)$, $x\mapsto(x,0)$, and $J_{z_j}:Y(z_j)\to Z_2$ is the inclusion. By Corollary~\ref{c:so} and the estimate in the proof of Theorem~\ref{t:ce}(a), $\nu(T_\lambda)\le C\sum_j\lambda_{2^j}s(2^j)\le C'\Lambda(\lambda)$. Conversely, with $B$ as in Lemma~\ref{l:weight} and $V_N:\spn\{(e_n,0):n\le N\}\to\ell_2^N$, $(x,0)\mapsto x$, the operator $V_NP_{\le N}BT_\lambda|_{\ell_2^N}$ is diagonal with entries $\lambda_n/\log(n+1)$, so $\sum_{n\le N}\lambda_n/\log(n+1)\le C\nu(T_\lambda)$.
\item \emph{$T_\lambda$ is strictly cyclically nuclear iff it is strictly cyclically integral iff $\sum_n|\lambda_n|<\infty$.} If $\sum_n|\lambda_n|<\infty$, then for every $x$, $T_\lambda|_{X(x)}=\sum_{n:\,x_n\lambda_n\ne0}\lambda_ne_n^*\otimes(e_n,0)$ is a nuclear representation with values in $Y(T_\lambda x)$, since $(e_n,0)\in Y(T_\lambda x)$ whenever $x_n\lambda_n\ne0$. Conversely, let $x=\sum_n2^{-n}e_n$. Then $X(x)=\ell_2$, and $Y(T_\lambda x)=\overline{\operatorname{span}}\{(e_n,0):\lambda_n\ne0\}$ is isomorphic to $\ell_2(\{n:\lambda_n\ne0\})$ via $(x,0)\mapsto x$. As an operator into $Y(T_\lambda x)$, $T_\lambda$ is a diagonal operator on $\ell_2$ with diagonal $(\lambda_n)$, and a diagonal operator on $\ell_2$ is integral only if its diagonal is summable (test with the finite sections, as in the proof of Theorem~\ref{t:ce}(c)).
\end{enumerate}
For $\lambda_n=1/((n+1)\log(n+1))$, $T_\lambda$ is nuclear but not strictly cyclically integral. Here $\kappa(T_\lambda)=1$, since $Y(T_\lambda w)=\spn\{T_\lambda v_n\}$ for every direction field $w$ supported in a window. So Theorem~\ref{t:strict} is not an equivalence: the strict form is sufficient for nuclearity but not necessary. The example is the mirror image of Theorem~\ref{t:ce}: there the weak form fails to imply nuclearity, here nuclearity fails to imply the strict form, and in both cases the two conditions are $\Lambda(\lambda)<\infty$ and $\sum_n|\lambda_n|<\infty$, which differ by exactly one logarithm.
\end{example}

\section{Bade complete modules of finite multiplicity: compactness}\label{s:fm}

In this section $X$ is a Banach space with a Bade complete Boolean algebra of projections $\mathcal B$, regarded as a Banach $C(K)$-module with $Z(X)=C(K)$, $K$ hyperstonian (Section~\ref{ss:bade}); $X$ need not be finitely generated. $Y$ is a Banach $C(K_2)$-module and $T:X\to Y$ is disjointness preserving. All cyclic subspaces of $X$ are order continuous Banach lattices.

\begin{proposition}\label{p:struct}
Let $T$ be cyclically compact.
\begin{enumerate}[label=(\alph*)]
\item If $\chi\in\mathcal B$ dominates no atom of $\mathcal B$, then $T\chi=0$.
\item For every $\varepsilon>0$ there are only finitely many atoms $\chi_k$ of $\mathcal B$ with $\|T\chi_k\|>\varepsilon$. So the atoms with $T\chi_k\ne0$ form a sequence $P_n=\chi_{k_n}$ with $\|TP_n\|\to0$.
\item Let $\chi_U=\sup_nP_n\in\mathcal B$. Then $T=T\chi_U$ and $Tx=\sum_nTP_nx$, with unconditional convergence, for every $x\in X$.
\end{enumerate}
\end{proposition}

\begin{proof}
(a) Let $x\in X$. $T|_{X(\chi x)}$ is a compact disjointness preserving operator on the order continuous Banach lattice $X(\chi x)$ (Theorem~\ref{t:KO6}), which has no atoms by Lemma~\ref{l:atoms}. So $T\chi x=0$ by Theorem~\ref{t:AK} and \cite[Lemma~4.1(d)]{DKO}.

(b) Otherwise there are distinct atoms $\chi_{k_i}$ and $y_i\in X$, $\|y_i\|\le1$, with $\|T\chi_{k_i}y_i\|>\varepsilon$. Put $x=\sum_i2^{-i}\chi_{k_i}y_i$ and $u_i=2^i\chi_{k_i}x=\chi_{k_i}y_i\in X(x)$. The $u_i$ are pairwise disjoint in $X(x)$, of norm at most one, and the $Tu_i$ are pairwise disjoint in $Y(Tx)$, of norm $>\varepsilon$. By \eqref{e:disjnorm}, $T|_{X(x)}$ is not compact.

(c) Let $\chi_a$ be the supremum of all atoms of $\mathcal B$. By (a), $T(I-\chi_a)=0$. By Bade completeness, $\chi_ax=\sum_k\chi_kx$ (over all atoms, unconditionally), and $T\chi_k=0$ unless $\chi_k$ is one of the $P_n$. Hence $Tx=T\chi_ax=\sum_nTP_nx=T\chi_Ux$.
\end{proof}

\begin{theorem}\label{t:ccfm}
Suppose that $\chi X$ is finite-dimensional for every atom $\chi$ of $\mathcal B$ (for instance, $\mathcal B$ of finite multiplicity). If $T$ is cyclically compact, then $T$ is compact, and $T=\sum_nTP_n$ in operator norm, where $P_n$ are the atoms of Proposition~\ref{p:struct} and $\operatorname{rank}TP_n\le\dim P_nX<\infty$.
\end{theorem}

\begin{proof}
Each $TP_n$ has finite rank, since $P_nX$ is finite-dimensional (if $\mathcal B$ has finite multiplicity and $\chi_k\le e_m$, then $\dim\chi_kX=m$; Section~\ref{ss:bade}). For $N\in\N$ put $\tau_N=\|T(\chi_U-P_{\le N})\|$, where $P_{\le N}=\sum_{n\le N}P_n$. By Proposition~\ref{p:struct}(c) and Bade completeness, $\tau_N=\sup\{\|TP_A\|:A\subseteq(N,\infty)\text{ finite}\}$, which is nonincreasing in $N$. If $\tau_N\not\to0$, there are $\delta>0$, finite sets $A_1<A_2<\cdots$ and $y_k$, $\|y_k\|\le1$, with $\|TP_{A_k}y_k\|\ge\delta$. Let $x=\sum_k2^{-k}P_{A_k}y_k$ and $u_k=2^kP_{A_k}x=P_{A_k}y_k\in X(x)$. As in Proposition~\ref{p:struct}(b), the $u_k$ and the $Tu_k$ are pairwise disjoint, $\|u_k\|\le1$ and $\|Tu_k\|\ge\delta$, so $T|_{X(x)}$ is not compact. Hence $\tau_N\to0$, i.e.\ $T=\lim_NTP_{\le N}$ in operator norm.
\end{proof}

\begin{remark}\label{r:fm}
(1) Finite-dimensionality of the atoms is needed. If $X=\ell_2$ and $\mathcal B=\{0,I\}$, which is Bade complete with the single, infinite-dimensional, atom $I$, every cyclic subspace is one-dimensional, so the identity is cyclically compact (and strictly cyclically nuclear), but not compact.

(2) Compared with Theorem~\ref{t:cc}, the proof is much simpler: the blocks are given by projections $P_n\in\mathcal B$ acting on the domain, and the atoms are isolated points of $K$, so no topology of $K$ is involved. On the other hand Theorem~\ref{t:ccfm} applies to modules that are not finitely generated, for instance $(\bigoplus_n\ell_2^n)_{\ell_2}$ with the blockwise action of $\ell_\infty$.

(3) If $\mathcal B$ has no atoms, every cyclically compact disjointness preserving operator on $X$ is zero, by Proposition~\ref{p:struct}(a). This applies, for instance, to the reflexive version of Dieudonn\'e's example \cite{Di}, \cite[Example~3]{KO14}: a module of uniform multiplicity $2$ with property (D) of Tzafriri \cite{Tz66}, in which no nonzero piece is the sum of two cyclic subspaces. Thus, for compactness, complete continuity (Section~\ref{s:ccop}) and nuclearity, only the atomic part of $\mathcal B$ matters, and there a module of finite multiplicity is a block model with finite-dimensional blocks. For weak compactness this is not so (Remark~\ref{r:wc}(4)). The atomic analogue of Dieudonn\'e's example is the Kalton--Peck space of Section~\ref{s:Z2ce}.

(4) By Proposition~\ref{p:bade}, Theorem~\ref{t:ccfm} applies to every finitely generated module whose cyclic subspaces are order continuous; for such modules it is a special case of Theorem~\ref{t:cc}.
\end{remark}

\section{Completely continuous operators}\label{s:ccop}

An operator is \emph{completely continuous} if it maps weakly null sequences to norm null sequences. Since only norm convergence of $(Tx_k)$ is involved, it makes no difference whether $T|_{X(x)}$ is regarded as an operator into $Y$ or into $Y(Tx)$. We call $T$ \emph{cyclically completely continuous} if every restriction $T|_{X(x)}$ is completely continuous. The completely continuous operators form a closed operator ideal, and by Proposition~\ref{p:res} on a resolvable module (for instance a decomposable one, or $\Gamma(E)$ for a locally trivial bundle $E$) cyclically completely continuous operators are completely continuous.

\begin{lemma}\label{l:rad}
Let $E$ be an order continuous Banach lattice without atoms, $F$ a Banach lattice, and $T:E\to F$ a completely continuous disjointness preserving operator. Then $T=0$.
\end{lemma}

\begin{proof}
Let $0<x\in E$. The band generated by $x$ is an order continuous Banach lattice with the weak unit $x$, so it can be represented as a K\"othe function space $G$ over a probability space $(\Omega,\mu)$ with $L_\infty(\mu)\subseteq G\subseteq L_1(\mu)$, in which $x$ corresponds to $\mathbf 1$ \cite[Theorem~1.b.14]{LT2}. Since $E$ has no atoms, $\mu$ has no atoms, so there are sets $A_n$ such that the functions $r_n=\mathbf 1_{A_n}-\mathbf 1_{\Omega\setminus A_n}$ form a Rademacher (independent, symmetric) sequence. The dual of the order continuous lattice $G$ is its K\"othe dual, which is contained in $L_1(\mu)$ because $L_\infty(\mu)\subseteq G$; and $\int gr_n\,d\mu\to0$ for every $g\in L_1(\mu)$, since $(r_n)$ is orthonormal in $L_2(\mu)$ and $L_2(\mu)$ is dense in $L_1(\mu)$. So $(r_n)$ is weakly null in $G$, hence in $E$. Now $r_n=x_n^+-x_n^-$ with $x_n^\pm$ the elements corresponding to $\mathbf 1_{A_n}$ and $\mathbf 1_{\Omega\setminus A_n}$, which are disjoint with $x_n^++x_n^-=x$. Since $T$ preserves disjointness, $Tx_n^+\perp Tx_n^-$, and
\[
|Tr_n|=|Tx_n^+|+|Tx_n^-|=|Tx_n^++Tx_n^-|=|Tx| .
\]
So $\|Tx\|=\|Tr_n\|\to0$, i.e.\ $Tx=0$. As $x>0$ was arbitrary, $T=0$.
\end{proof}

\begin{theorem}\label{t:ccop}
Let $X$ be a Banach space with a Bade complete Boolean algebra of projections $\mathcal B$ such that $\chi_kX$ is finite-dimensional for every atom $\chi_k$ of $\mathcal B$ (for instance, $\mathcal B$ of finite multiplicity). Let $Y$ be a Banach $C(K_2)$-module and $T:X\to Y$ a cyclically completely continuous disjointness preserving operator. Then $T$ is completely continuous.
\end{theorem}

\begin{proof}
Let $\chi_a$ be the supremum of the atoms of $\mathcal B$.

\emph{The non-atomic part.} For $x\in X$, $X((I-\chi_a)x)$ is an order continuous Banach lattice without atoms (Lemma~\ref{l:atoms}), and $T$ maps it into $Y(T(I-\chi_a)x)$ as a completely continuous disjointness preserving operator (Theorem~\ref{t:KO6}). By Lemma~\ref{l:rad}, $T(I-\chi_a)x=0$. So $T=T\chi_a$.

\emph{The atomic part.} Suppose $(x_k)$ is weakly null and $\|Tx_k\|\ge\delta>0$ for all $k$. Then $(\chi_ax_k)$ is weakly null and $Tx_k=T\chi_ax_k$. By Bade completeness, each $\chi_ax_k$ is the unconditionally convergent sum of $\chi x_k$ over the atoms $\chi$ of $\mathcal B$, and only countably many of these are nonzero. Enumerate the atoms that occur for some $k$ as $\chi_1,\chi_2,\dots$, and put $P_A=\sum_{n\in A}\chi_n$ for $A\subseteq\N$ (a supremum in $\mathcal B$). For fixed $N$, $P_{[1,N]}X$ is finite-dimensional, so $\|P_{[1,N]}x_k\|\to0$ as $k\to\infty$; for fixed $k$, $\|\chi_ax_k-P_{[1,M]}x_k\|\to0$ as $M\to\infty$. Hence there are $k_1<k_2<\cdots$ and $0=N_0<N_1<\cdots$ with
\[
\|P_{[1,N_{j-1}]}x_{k_j}\|<2^{-j},\qquad\|\chi_ax_{k_j}-P_{[1,N_j]}x_{k_j}\|<2^{-j}.
\]
Put $A_j=(N_{j-1},N_j]$ and $y_j=P_{A_j}x_{k_j}$. Then $\|\chi_ax_{k_j}-y_j\|<2^{1-j}$, so $(y_j)$ is weakly null and $\|Ty_j\|\ge\delta-2^{1-j}\|T\|$. The series $w=\sum_j2^{-j}y_j$ converges, and $y_j=2^jP_{A_j}w\in X(w)$. A weakly null sequence in $X$ lying in the closed subspace $X(w)$ is weakly null in $X(w)$. Since $T|_{X(w)}$ is completely continuous, $\|Ty_j\|\to0$, a contradiction.
\end{proof}

\begin{remark}\label{r:ccop}
(1) The atomic part of the proof does not use disjointness preservation: if $T:X\to Y$ is any bounded operator with $T=T\chi_a$ that is completely continuous on every cyclic subspace, then $T$ is completely continuous. The same gliding hump, with disjointness of the images, gives Theorem~\ref{t:ccfm}.

(2) Unlike Theorem~\ref{t:strict}, Theorem~\ref{t:ccop} needs neither bounded multiplicity, nor complex scalars, nor a condition on the target. Completely continuous and compact operators are defined through sequences, which a single cyclic subspace can collect by a gliding hump; the nuclear norm instead adds up over the dimensions of the blocks (Example~\ref{e:unb}).

(3) The finite-dimensionality of $\chi_kX$ is needed: on $\ell_2$ with $\mathcal B=\{0,I\}$ every cyclic subspace is one-dimensional, so the identity is cyclically completely continuous, but it is not completely continuous.

(4) Complete continuity on the cyclic subspaces generated by a set of generators is not enough. In Example~\ref{e:gen}, $T$ is compact, hence completely continuous, on $X(x_1)$ and $X(x_2)$, but it maps the isometric copy $\{(0,h):h(\infty)=0\}\cong c_0$ of $c_0$ identically, and the unit vector basis of $c_0$ is weakly null but not norm null.

(5) By Proposition~\ref{p:bade}, Theorem~\ref{t:ccop} applies to every finitely generated module whose cyclic subspaces are order continuous, and by Proposition~\ref{p:res} the conclusion holds on every resolvable module, in particular on the non-decomposable modules of AM-type of Examples~\ref{e:S2} and~\ref{e:hopf} (Corollary~\ref{c:bundle}). For other finitely generated modules, for instance AM-type modules over continuous fields of finite-dimensional spaces that are not locally trivial, we do not know whether cyclically completely continuous disjointness preserving operators are completely continuous. The proof of Theorem~\ref{t:cc} produces disjoint elements $u_k$ of a cyclic subspace with $\|Tu_k\|\ge\varepsilon$, but not a weakly null sequence.
\end{remark}

\section{Weakly compact operators}\label{s:wc}

We call $T$ \emph{cyclically weakly compact} if every restriction $T|_{X(x)}$ is weakly compact. Since a closed subspace is weakly closed, it makes no difference whether $Y$ or $Y(Tx)$ is taken as the target. For $T=I$ the question is whether reflexivity of all cyclic subspaces implies reflexivity of $X$; for finitely generated modules and for Bade complete modules of finite multiplicity this is \cite[Theorems~1 and~2]{KO14}. On resolvable modules every cyclically weakly compact bounded operator is weakly compact, by Proposition~\ref{p:res}(b).

\begin{lemma}\label{l:disjwk}
Let $(v_j)$ be a disjoint sequence in a Banach lattice $F$. If $v_j\to v$ weakly, then $v=0$. Consequently, a relatively weakly compact disjoint sequence is weakly null.
\end{lemma}

\begin{proof}
$F''$ is Dedekind complete; let $Q_m$ be the band projection of $F''$ onto the band generated by $v_m$. For $f\in F'$, $y\mapsto\langle Q_my,f\rangle$ ($y\in F$) is a bounded functional on $F$. Since $Q_mv_j=0$ for $j\ne m$, $\langle Q_mv,f\rangle=\lim_j\langle Q_mv_j,f\rangle=0$; so $Q_mv=0$, i.e.\ $v\perp v_m$ for all $m$. If $Q$ is the band projection of $F''$ onto the band generated by $v$, then $Qv_j=0$ for all $j$, and in the same way $\langle v,f\rangle=\langle Qv,f\rangle=\lim_j\langle Qv_j,f\rangle=0$ for all $f$. The second statement follows from the Eberlein--\v Smulian theorem.
\end{proof}

\begin{lemma}\label{l:genwc}
Let $X$ be generated by $x_1,\dots,x_p$ and let $T:X\to Y$ be bounded with $T|_{X(x_j)}$ weakly compact for $j\le p$. Then $T$ maps the set $\{\sum_jy_j:y_j\in X(x_j),\ |y_j|\le|x_j|\}$, in particular every $\sum_jf_jx_j$ with $\|f_j\|_\infty\le1$, into a relatively weakly compact set.
\end{lemma}

\begin{proof}
Each $\{y\in X(x_j):|y|\le|x_j|\}$ is bounded, and a finite sum of relatively weakly compact sets is relatively weakly compact.
\end{proof}

So the generators control the ``order bounded'' part of $X$. What they do not control are sums of disjoint pieces whose coefficients with respect to the generators blow up. In Example~\ref{e:gen}, $T$ is compact on $X(x_1)$ and $X(x_2)$, but the bounded sequence $s_N=\sum_{k\le N}(0,e_k)$ is mapped onto the summing basis $\sum_{k\le N}e_k$ of $c_0$, which has no weakly convergent subsequence. All $s_N$ lie in the single cyclic subspace generated by $\sum_k2^{-k}(0,e_k)$, on which $T$ is therefore not weakly compact.

\begin{theorem}\label{t:wc}
Let $X$ be a Banach space with a Bade complete Boolean algebra of projections $\mathcal B$ that is atomic (the supremum of its atoms is $I$), such that $\chi X$ is finite-dimensional for every atom $\chi$. Let $Y$ be a Banach $C(K_2)$-module and $T:X\to Y$ a cyclically weakly compact disjointness preserving operator. Then $T$ is weakly compact.
\end{theorem}

\begin{proof}
Let $(x_k)$ be a sequence in $B_X$. Only countably many atoms $\chi_1,\chi_2,\dots$ satisfy $\chi_nx_k\ne0$ for some $k$; put $F_n=\chi_nX$ and $P_A=\sum_{n\in A}\chi_n$ for $A\subseteq\N$. Then $x_k=\sum_n\chi_nx_k$ unconditionally, and $\|P_A\|\le1$.

\emph{Coordinates.} Since the $F_n$ are finite-dimensional, after passing to a subsequence $\chi_nx_k\to z_n\in F_n$ in norm for every $n$. Put $u_N=\sum_{n\le N}z_n=\lim_kP_{[1,N]}x_k$; then $\|u_N\|\le1$. With $w=\sum_n2^{-n}z_n$ we have $z_n=2^n\chi_nw\in X(w)$, so all $u_N$ lie in the unit ball of $X(w)$. Since $T|_{X(w)}$ is weakly compact, there are $N_1<N_2<\cdots$ and $y\in Y$ with $Tu_{N_i}\to y$ weakly.

\emph{Gliding hump.} Choose inductively $i_1<i_2<\cdots$, $k_1<k_2<\cdots$ and $M_j$ with $N_{i_j}\le M_j<N_{i_{j+1}}$ such that
\[
\|P_{[1,N_{i_j}]}x_{k_j}-u_{N_{i_j}}\|<2^{-j},\qquad\|x_{k_j}-P_{[1,M_j]}x_{k_j}\|<2^{-j}.
\]
With $b_j=P_{(N_{i_j},M_j]}x_{k_j}$ we get $x_{k_j}=u_{N_{i_j}}+b_j+d_j$, $\|d_j\|<2^{1-j}$, and the $b_j$, of norm at most one, are supported on pairwise disjoint sets of atoms.

\emph{The disjoint part.} Let $w'=\sum_j2^{-j}b_j$. Then $b_j=2^jP_{(N_{i_j},M_j]}w'\in X(w')$, and the $b_j$ are pairwise disjoint in the Banach lattice $X(w')$. By Theorem~\ref{t:KO6} the $Tb_j$ are pairwise disjoint in $Y(Tw')$, and they form a relatively weakly compact set. By Lemma~\ref{l:disjwk}, $Tb_j\to0$ weakly. Hence $Tx_{k_j}\to y$ weakly, and $T$ is weakly compact by the Eberlein--\v Smulian theorem.
\end{proof}

\begin{remark}\label{r:wc}
(1) Disjointness preservation is used only for the disjoint part, and finite multiplicity of $\mathcal B$ is not needed. The two steps of the proof correspond to the two halves of James' characterization of reflexive spaces with an unconditional basis (boundedly complete and shrinking).

(2) The finite-dimensionality of the atoms is needed: on $c_0$ with $\mathcal B=\{0,I\}$ every cyclic subspace is one-dimensional, so the identity is cyclically weakly compact, but $c_0$ is not reflexive.

(3) For $T=I$, Theorem~\ref{t:wc} gives a new proof of the atomic case of \cite[Theorem~2]{KO14}. It applies to all block models of Section~\ref{s:block}, in particular to $Z_2$ and to $(\bigoplus_n\ell_2^n)_{\ell_2}$.

(4) \emph{Boolean algebras without atoms.} If $\chi_a$ is the supremum of the atoms, then $X=\chi_aX\oplus(I-\chi_a)X$, so the general Bade complete case reduces to the case without atoms. There, in contrast to Proposition~\ref{p:struct}(a) and Lemma~\ref{l:rad}, cyclically weakly compact disjointness preserving operators need not vanish (the identity of $L_2$). For $T=I$ the answer is positive by \cite[Corollary~1, Theorem~2]{KO14}, but that proof uses the three-space property of reflexivity and Lotz's theorem on quotient lattices, which have no analogue for operators. By Lemmas~\ref{l:disjwk} and~\ref{l:genwc}, a module version of the subsequence splitting lemma (every bounded sequence has a subsequence that splits into a part that is order bounded with respect to the generators, up to $\varepsilon$, and a part supported on pairwise disjoint elements of $\mathcal B$) would settle the finitely generated case.
\end{remark}

\section{The strict form: nuclearity}\label{s:strict}

\emph{Setting.} In this section the scalars are complex. $X$ is a Banach space with a Bade complete Boolean algebra $\mathcal B$ of projections such that $\dim\chi X\le p$ for every atom $\chi$ of $\mathcal B$. Nothing is assumed about the non-atomic part of $\mathcal B$, since cyclically compact disjointness preserving operators vanish there (Proposition~\ref{p:struct}(a)). This holds in particular if $\mathcal B$ has multiplicity at most $p$ (Section~\ref{ss:bade}). By Proposition~\ref{p:bade} this includes every finitely generated Banach $C(K)$-module with $p$ generators whose cyclic subspaces are order continuous, in particular every reflexive finitely generated module \cite[Theorem~1]{KO14}, and $Z_2$. $Y$ is a Banach $C(K_2)$-module, and $T:X\to Y$ is disjointness preserving and cyclically compact, hence compact (Theorem~\ref{t:ccfm}). We use the notation of Section~\ref{s:fm}: $P_n=\chi_{k_n}$, $F_n=P_nX$ with $\dim F_n\le p$, $T_n=TP_n$, $P_A=\sum_{n\in A}P_n$ for $A\subseteq\N$ (a supremum in $\mathcal B$ if $A$ is infinite), and $P_{A^c}=\chi_U-P_A$. A \emph{window} is a finite set $A\subseteq\N$, $X_A=P_AX$, and a direction field $w=\sum_{n\in A}v_n$, $v_n\in F_n$, is \emph{supported in} $A$. For such $w$, $C(K)$ acts on each $F_n$ by scalars, so $X(w)=\spn\{v_n\}$.

For $x\in X$ and $A\subseteq\N$ we write
\[
\nu_s(TP_A;x)=\nu\bigl(T|_{X(P_Ax)}:X(P_Ax)\to Y(TP_Ax)\bigr),
\]
so that $\nu_s(TP_A;x)=\nu_s(T;P_Ax)$. It depends only on the cyclic subspace $X(P_Ax)$, not on the generator.

\subsection{The projection constant of the target}
Let $w=\sum_{n\in A}v_n$ be a direction field supported in a window and $u_n=Tv_n$. The elements $v_n=P_nw$ are pairwise disjoint in the Banach lattice $X(w)$, so by Theorem~\ref{t:KO6} the $u_n$ lie in $Y(Tw)$ and are pairwise disjoint there.

\begin{definition}\label{d:kappa}
$\kappa(T;w)$ is the least norm of a projection of $Y(Tw)$ onto $\spn\{u_n:n\in A\}$ if $Tw\ne0$, and $\kappa(T;w)=1$ if $Tw=0$; $\kappa(T)=\sup_w\kappa(T;w)\in[1,\infty]$, the supremum over all direction fields supported in windows.
\end{definition}

$\kappa(T)=1$ in the following cases.
\begin{itemize}
\item $Y$ is a block model with $C(K_2)$ acting by scalars on the blocks and $T$ maps $F_n$ into the $n$-th block: then $Y(Tw)=\spn\{u_n\}$.
\item Every cyclic subspace of $Y$ is lattice isometric to an AM-space or to an $L_q(\eta)$-space, $1\le q<\infty$: then the span of finitely many disjoint elements is $1$-complemented \cite[Section~5]{DKO}, \cite[Lemma~1.b.9]{LT2}.
\end{itemize}
By \cite[Remark~5.6]{DKO}, finite disjoint families need not be uniformly complemented in reflexive Orlicz and Lorentz lattices, so $\kappa(T)=\infty$ is possible.

\begin{example}[$\kappa$ and the cycle constant $\rho$ of \cite{DKO}]\label{e:kapparho}
The constant $\kappa(T)$ is independent of the constant $\rho(T)=\sup_A\|R_A\|$ of \cite[Section~9]{DKO}, which measures the cycle permutations of a compact disjointness preserving operator on a Banach lattice.
\begin{enumerate}[label=(\alph*)]
\item $\kappa=1$, $\rho=n$: on $X_n=\ell_1^n\oplus_\infty\ell_\infty^n$, a module over $C(\{1,\dots,2n\})$, let $T_ne_j=f_j$, $T_nf_j=n^{-1}e_j$ ($e_j$, $f_j$ the unit vectors of the two summands). The blocks are one-dimensional and $C(K)$ acts on them by scalars, so $\kappa(T_n)=1$; but $R_A(x,y)=(y,x)$ has norm $n$ (take $x=0$, $y=(1,\dots,1)$).
\item $\kappa=\infty$, $\rho=1$, $T$ nuclear: let $Y_k$, $u_1,\dots,u_k$ and $G_k$ be as in \cite[Lemma~5.2]{DKO}, so that every projection of the band generated by $\sum_ju_j$ onto $G_k=\spn\{u_j\}$ has norm $\ge\sqrt k/2$ (the test vectors in its proof lie in that band). Put $X_k=\C\oplus_\infty\ell_\infty^k\oplus_\infty Y_k$, $X=(\bigoplus_{k\ge2}X_k)_{c_0}$, an atomic order continuous Banach lattice, $T_k(a,b,y)=(a,0,\sum_jb_ju_j)$ and $T=\bigoplus_kc_kT_k$ with $c_k=2^{-k}/(k+1)$. Then $\nu(T_k)\le k+1$, so $\nu(T)\le\frac12$; $T$ is compact and disjointness preserving; its only cycles are the fixed one-dimensional summands $\C$, so $\rho(T)=1$; and for $w_k=(0,(1,\dots,1),0)\in X_k$, $\kappa(T;w_k)\ge\sqrt k/2$, so $\kappa(T)=\infty$.
\end{enumerate}
In (b) the multiplicity is $1$, so Remark~\ref{r:p1} applies and $\kappa(T)=\infty$ does not prevent the conclusion of Theorem~\ref{t:strict}: the condition $\kappa(T)<\infty$ is sufficient, not necessary.
\end{example}

\subsection{Finite windows}
\begin{theorem}\label{t:eig}
For every window $A$,
\[
\nu(TP_A)\ \le\ p\,\kappa(T)\,\sup\bigl\{\nu_s(T;w):\ w\ \text{a direction field supported in}\ A\bigr\}.
\]
\end{theorem}

\begin{proof}
Let $Y_A=\spn\bigcup_{n\in A}T(F_n)$, a finite-dimensional subspace of $Y$, and $T'=T|_{X_A}:X_A\to Y_A$. Since $\|P_A\|\le1$ and $Y_A\subseteq Y$, $\nu(TP_A)\le\nu(T')$.

\emph{Unimodular multipliers.} For $u=(u_n)\in\T^A$ let $M_u=\sum_{n\in A}u_nP_n$ on $X_A$, an isometry (it is an element of $C(K)$ of modulus one, with inverse $M_{\bar u}$). If $y_n=Ta_n$ with $a_n\in F_n$ ($n\in A$), then $a_n=P_n(\sum_ma_m)$ are pairwise disjoint in $X(\sum_ma_m)$, since the $P_n$ are disjoint idempotents of $C(K)$; so by Theorem~\ref{t:KO6} the $y_n$ are pairwise disjoint in the Banach lattice $Y(\sum_my_m)$, and $|\sum_nu_ny_n|=\sum_n|y_n|=|\sum_ny_n|$ there for $|u_n|=1$. In particular $\sum_ny_n=0$ implies $y_n=0$ for all $n$, so $Y_A=\bigoplus_{n\in A}T(F_n)$ is a direct sum, and $M'_u(\sum_ny_n)=\sum_nu_ny_n$, $y_n\in T(F_n)$, is a well defined isometry of $Y_A$. Clearly $T'M_u=M'_uT'$.

\emph{Averaging.} By trace duality there is $B:Y_A\to X_A$ with $\|B\|\le1$ and $\tr(T'B)=\nu(T')$. Let $\bar B=\int_{\T^A}M_uBM'_{\bar u}\,du$ (Haar measure). Then $\|\bar B\|\le1$, $\tr(T'\bar B)=\tr(T'B)$, and $\bar B$ is block-diagonal: $\bar B(T(F_n))\subseteq F_n$. Write $\bar B_n=\bar B|_{T(F_n)}$, so that $\nu(T')=\sum_{n\in A}\tr(\bar B_nT_n)$ with $\bar B_nT_n\in L(F_n)$. Replacing $\bar B$ by $\bar BM'_u$ for suitable unimodular $u$, we may assume that $a_n:=\tr(\bar B_nT_n)\ge0$ for all $n$; then $\nu(T')\le\sum_na_n$.

\emph{Eigenvectors.} Since $\dim F_n\le p$ and the scalars are complex, $\bar B_nT_n$ has an eigenvector $v_n\ne0$ (if $F_n\ne0$) whose eigenvalue $\mu_n$ satisfies $\operatorname{Re}\mu_n\ge a_n/\dim F_n\ge a_n/p$. Put $w=\sum_{n\in A}v_n$ and $u_n=Tv_n$; then $X(w)=\spn\{v_n\}$ and $\bar Bu_n=\mu_nv_n$. Let $R$ be a projection of $Y(Tw)$ onto $\spn\{u_n\}$ with $\|R\|\le(1+\varepsilon)\kappa(T;w)$, and $S=\bar BR:Y(Tw)\to X(w)$. Then $\|S\|\le(1+\varepsilon)\kappa(T)$, and $ST|_{X(w)}$ is diagonal in the basis $(v_n)$ with entries $\mu_n$. By trace duality on the finite-dimensional space $X(w)$,
\[
\nu(T')\le\sum_na_n\le p\sum_n\operatorname{Re}\mu_n=p\operatorname{Re}\tr(ST|_{X(w)})\le p\,\bigl|\tr(ST|_{X(w)})\bigr|\le p(1+\varepsilon)\kappa(T)\,\nu_s(T;w).\qedhere
\]
\end{proof}

In the strict form the test operator $S$ only has to be defined on $Y(Tw)$, and an eigenvector field makes it map $Y(Tw)$ back into $X(w)$. In the weak form it would have to be defined on all of $Y$, and Section~\ref{s:Z2ce} shows that this is a real obstruction. Example~\ref{e:Cp} shows that the factor $p$ is optimal. The proof gives slightly more: $p$ may be replaced by $\max_{n\in A}\dim F_n$.

\begin{remark}[an extension constant]\label{r:ext}
In the proof of Theorem~\ref{t:eig} the projection $R$ is used only to extend the diagonal operator $G=\bar B|_{\spn\{u_n\}}:\spn\{u_n\}\to X(w)$, $Gu_n=\mu_nv_n$, which has norm at most one, to an operator $S:Y(Tw)\to X(w)$. If $Tw\ne0$, let $e(T;w)$ be the least $c$ such that every operator $G:\spn\{u_n\}\to X(w)$ with $Gu_n\in\C v_n$ for all $n$ has an extension to $Y(Tw)$ of norm at most $c\|G\|$; let $e(T;w)=1$ if $Tw=0$, and $e(T)=\sup_we(T;w)$. Then Theorem~\ref{t:eig}, and hence Theorem~\ref{t:strict}, Proposition~\ref{p:weighted} and the part of Theorem~\ref{t:ideal}(b) concerning $\mathfrak I$ (where $\mathfrak I^*=\mathfrak L$, so that only the operator norm of the extension matters), hold with $e(T)$ in place of $\kappa(T)$; the tail estimates do not involve $\kappa(T)$. Clearly $e(T;w)\le\kappa(T;w)$ (take $S=GR$), and $e(T;w)\le\iota(X(w))$, where $\iota(X(w))$ is the injectivity constant of the finite-dimensional space $X(w)$ (the least $c$ such that every operator into $X(w)$ extends from any subspace of any Banach space with norm multiplied by at most $c$); for instance $e(T;w)=1$ if $X(w)$ is isometric to $\ell_\infty^{|A|}$. So the target condition can be traded against a domain condition, and a counterexample to the strict form without the assumption $\kappa(T)<\infty$ (Section~\ref{s:open}, problem~(3)) must have $e(T)=\infty$: diagonal maps from finite disjoint families must fail to extend with uniformly bounded norms.
\end{remark}

\subsection{The tails}
\begin{lemma}\label{l:Qtail}
Let $x\in X$ and $A\subseteq\N$. There is a band projection $Q_A$ of the Banach lattice $Y(Tx)$ with $\|Q_A\|\le1$, $Q_AY(Tx)=Y(TP_Ax)$, $Q_A(gTx)=g\,TP_Ax$ for $g\in C(K_2)$, and $Q_AT|_{X(x)}=TP_A|_{X(x)}$. Moreover $\|Q_{(N,\infty)}c\|\to0$ for every $c\in Y(Tx)$.
\end{lemma}

\begin{proof}
By Proposition~\ref{p:struct}(c), $Tx=e_1+e_2$ with $e_1=TP_Ax$ and $e_2=TP_{A^c}x$. Since $P_Ax$ and $P_{A^c}x$ are disjoint in $X(x)$, $e_1\perp e_2$ in the Banach lattice $Y(Tx)$, in which $Tx$ is a quasi-interior point. By the Riesz decomposition, $Y(Tx)$ has a band projection $Q_A$ onto the band generated by $e_1$, with $\|Q_A\|\le1$. Since $C(K_2)$ acts on $Y(Tx)$ by elements of the ideal center, $ge_i$ lies in the ideal generated by $e_i$, so $Q_A(gTx)=ge_1$. As the elements $gTx$ are dense, $Q_AY(Tx)=\cl\{ge_1\}=Y(e_1)$. By Theorem~\ref{t:KO6}, $T$ maps $X(P_Ax)$ into $Y(e_1)$ and $X(P_{A^c}x)$ into $Y(e_2)\subseteq\ker Q_A$ (note $Q_A(ge_2)=Q_A(gTx)-ge_1=0$). Moreover $X(x)=X(P_Ax)\oplus X(P_{A^c}x)\oplus X((I-\chi_U)x)$, and $T$ vanishes on the last summand by Proposition~\ref{p:struct}(c). Hence $Q_AT=TP_A$ on $X(x)$. Finally,
\[
\|Q_{(N,\infty)}(gTx)\|=\|g\,TP_{(N,\infty)}x\|\le\|g\|_\infty\|TP_{(N,\infty)}x\|\to0
\]
by Proposition~\ref{p:struct}(c), and density together with $\|Q_{(N,\infty)}\|\le1$ gives the claim for every $c$.
\end{proof}

So $Y(Tx)$ is ``order continuous along the blocks'', whether or not it is order continuous; for instance $Y(Tx)$ may be $(\bigoplus_nL_\infty(B_n))_{c_0}$. The reason is that $Tx=\sum_nTP_nx$ converges in norm.

\begin{lemma}\label{l:ttail}
Let $T$ be strictly cyclically nuclear and $x\in X$. Then $\nu_s(TP_{(N,\infty)};x)\to0$.
\end{lemma}

\begin{proof}
Let $R=T|_{X(x)}=\sum_kf_k\otimes c_k$ with $c_k\in Y(Tx)$ and $\sum_k\|f_k\|\|c_k\|<\infty$. Put $E_N=X(P_{(N,\infty)}x)\subseteq X(x)$. For $z\in E_N$ we have $z=P_{(N,\infty)}z$, so $Tz=TP_{(N,\infty)}z=Q_{(N,\infty)}Tz=Q_{(N,\infty)}Rz$ by Lemma~\ref{l:Qtail}. Hence
\[
T|_{E_N}=\sum_k\bigl(f_k|_{E_N}\bigr)\otimes Q_{(N,\infty)}c_k,
\]
a nuclear representation with values in $Q_{(N,\infty)}Y(Tx)=Y(TP_{(N,\infty)}x)$. So $\nu_s(TP_{(N,\infty)};x)\le\sum_k\|f_k\|\,\|Q_{(N,\infty)}c_k\|\to0$ by Lemma~\ref{l:Qtail} and dominated convergence.
\end{proof}

We use two elementary properties of $\nu_s$. (i) If $A=A_1\cup A_2$ disjointly, then $\nu_s(TP_A;x)\le\nu_s(TP_{A_1};x)+\nu_s(TP_{A_2};x)$, because $T|_{X(P_Ax)}=T|_{X(P_{A_1}x)}P_{A_1}+T|_{X(P_{A_2}x)}P_{A_2}$ and $Y(TP_{A_i}x)\subseteq Y(TP_Ax)$. (ii) If $A'\subseteq A$, then $\nu_s(TP_{A'};x)\le\nu_s(TP_A;x)$, by Lemma~\ref{l:Qtail} applied to $P_Ax$.

\begin{lemma}\label{l:beta}
If $T$ is strictly cyclically nuclear, then $\beta:=\sup_{x\in X}\nu_s(T;x)<\infty$.
\end{lemma}

\begin{proof}
For a window $A\subseteq[1,N]$, $\dim X(P_Ax)\le N$, so $\nu_s(TP_A;x)\le N\|T\|$ (Auerbach). Since $T$ vanishes on $(I-\chi_U)X$, $\nu_s(T;x)=\nu_s(TP_{\N};x)$, where $P_{\N}=\sup_nP_n=\chi_U$, so (ii) and (i) give
\[
\nu_s(TP_{[1,N]};x)\le\nu_s(T;x)\le\nu_s(TP_{[1,N]};x)+\nu_s(TP_{(N,\infty)};x),
\]
and by Lemma~\ref{l:ttail}, $\nu_s(T;x)=\sup_N\nu_s(TP_{[1,N]};x)$. Suppose $\beta=\infty$. Then $\nu_s(TP_A;x)$ is unbounded over $x\in X$ and windows $A$. Inductively choose $N_1=0$, unit vectors $x^{(k)}$ and windows $A_k\subseteq(N_k,\infty)$ with $\nu_s(TP_{A_k};x^{(k)})\ge4^k$ (possible by (i), since the part of a window in $[1,N_k]$ contributes at most $N_k\|T\|$), and put $N_{k+1}=\max A_k$. Let $w=\sum_k2^{-k}P_{A_k}x^{(k)}$. Then $X(P_{A_k}w)=X(P_{A_k}x^{(k)})$, so by (ii), $\nu_s(T;w)\ge\nu_s(TP_{A_k};w)=\nu_s(TP_{A_k};x^{(k)})\ge4^k$ for all $k$, a contradiction.
\end{proof}

\begin{proposition}\label{p:stricttail}
If $T$ is strictly cyclically nuclear, then $\sigma_N:=\sup_x\nu_s(TP_{(N,\infty)};x)\to0$.
\end{proposition}

\begin{proof}
If not, $\sigma_N>2\delta$ for all $N$. Inductively, with $N_1=0$, choose $x^{(k)}$ of norm one with $\nu_s(TP_{(N_k,\infty)};x^{(k)})>2\delta$ (we may normalize, since $\nu_s(TP_A;x)$ depends only on the cyclic subspace $X(P_Ax)$, which does not change if $x$ is multiplied by a nonzero scalar), then by Lemma~\ref{l:ttail} an $M>N_k$ with $\nu_s(TP_{(M,\infty)};x^{(k)})<\delta$, so that $\nu_s(TP_{A_k};x^{(k)})>\delta$ for $A_k=(N_k,M]$ by (i); put $N_{k+1}=M$. For $w=\sum_k2^{-k}P_{A_k}x^{(k)}$, (ii) gives $\nu_s(TP_{(N_k,\infty)};w)\ge\nu_s(TP_{A_k};w)=\nu_s(TP_{A_k};x^{(k)})>\delta$ for all $k$, contradicting Lemma~\ref{l:ttail} for $w$.
\end{proof}

\begin{theorem}\label{t:strict}
Let $X$ be a complex Banach space with a Bade complete Boolean algebra of projections $\mathcal B$ such that $\dim\chi X\le p$ for every atom $\chi$ of $\mathcal B$ (for instance, of multiplicity at most $p$), $Y$ a Banach $C(K_2)$-module, and $T:X\to Y$ a strictly cyclically nuclear disjointness preserving operator with $\kappa(T)<\infty$. Then $T$ is nuclear, $TP_{[1,N]}\to T$ in nuclear norm, and
\[
\nu(T)\le p\,\kappa(T)\,\sup_{x\in X}\nu\bigl(T|_{X(x)}:X(x)\to Y(Tx)\bigr)<\infty .
\]
\end{theorem}

\begin{proof}
$T$ is compact by Theorem~\ref{t:ccfm}. For a window $A\subseteq(N,\infty)$ and $w$ supported in $A$, $\nu_s(T;w)=\nu_s(TP_{(N,\infty)};w)\le\sigma_N$. By Theorem~\ref{t:eig} and Proposition~\ref{p:stricttail}, $\nu(TP_{(N,M]})\le p\kappa(T)\sigma_N\to0$, so $(TP_{[1,N]})$ is Cauchy in nuclear norm. Its limit is $T$, since $TP_{[1,N]}x\to Tx$ for every $x$ (Proposition~\ref{p:struct}(c)). The bound follows from Theorem~\ref{t:eig} and Lemma~\ref{l:beta}.
\end{proof}

\begin{corollary}\label{c:fg}
Let $X$ be a complex finitely generated Banach $C(K)$-module whose cyclic subspaces are order continuous (for instance a reflexive one), $Y$ a Banach module and $T:X\to Y$ disjointness preserving with $\kappa(T)<\infty$ (for instance $Y$ with AM- or $L_q$-type cyclic subspaces). If $T$ is strictly cyclically nuclear, then $T$ is nuclear.
\end{corollary}

\begin{remark}[domains with a Radon--Nikod\'ym dual]\label{r:refl}
Suppose that $X'$ has the Radon--Nikod\'ym property, for instance that $X$ is reflexive. As throughout this section, $T$ is assumed to be cyclically compact; in this remark the assumption is automatic. If $T$ is strictly cyclically nuclear, the restrictions $T|_{X(x)}$ are nuclear, hence compact. If $T$ is strictly cyclically integral, each $T|_{X(x)}$ is $1$-summing, hence completely continuous; since $X(x)$ contains no copy of $\ell_1$ (see below), every bounded sequence in $X(x)$ has a weakly Cauchy subsequence by Rosenthal's $\ell_1$ theorem, so $T|_{X(x)}$ is compact. Compare Corollary~\ref{c:ideal}(1). Recall that $X'$ has the Radon--Nikod\'ym property iff every separable subspace of $X$ has a separable dual \cite[Corollary~III.3.6, Theorem~VII.2.6]{DU}, so this property passes to closed subspaces of $X$, and $X$ contains no copy of $\ell_1$. We use Grothendieck's theorem \cite[Theorem~VIII.4.6]{DU}: \emph{if $W'$ has the approximation property, then $W'$ has the Radon--Nikod\'ym property iff every integral operator from $W$ into any Banach space is nuclear, and then $\nu=i$ on $\mathfrak I(W,Z)$ for every $Z$.}

\begin{enumerate}[label=(\alph*)]
\item \emph{Strict cyclic integrality and strict cyclic nuclearity coincide, with $\nu_s(T;x)=i_s(T;x)$.} Let $x\in X$. Since $T$ vanishes on $X((I-\chi_U)x)$ (Proposition~\ref{p:struct}), $T|_{X(x)}=T|_{X(\chi_Ux)}\circ\chi_U|_{X(x)}$, with $\|\chi_U\|\le1$. $W=X(\chi_Ux)$ is an atomic order continuous Banach lattice with a quasi-interior point, so its atoms (Lemma~\ref{l:atoms}) form a countable unconditional basis; since $W$ contains no copy of $\ell_1$, the basis is shrinking, so $W'$ has a basis, hence the approximation property, and $W'$ has the Radon--Nikod\'ym property. By Grothendieck's theorem, $\nu(T|_W:W\to Y(Tx))=i(T|_W:W\to Y(Tx))\le i_s(T;x)$, so $\nu_s(T;x)\le i_s(T;x)$.
\item \emph{Theorem~\ref{t:strict} follows from Theorem~\ref{t:ideal}(b), without the tail estimates.} Let $T$ be strictly cyclically nuclear with $\kappa(T)<\infty$. By Theorem~\ref{t:ideal}(b) with $\mathfrak A=\mathfrak I$, $T$ is integral with $i(T)\le p\,\kappa(T)\sup_xi_s(T;x)$. Now $T=T|_{\chi_UX}\circ\chi_U$, and $\chi_UX$ has the unconditional finite-dimensional decomposition $(F_n)$, which is shrinking because $\chi_UX$ contains no copy of $\ell_1$ (James' argument: otherwise there are $\varphi$, $\delta>0$ and normalized $x_k$ in successive finite sums of blocks with $\operatorname{Re}\varphi(x_k)\ge\delta$, and unconditionality gives $\|\sum_ka_kx_k\|\ge c\sum_k|a_k|$); so $(\chi_UX)'$ has a finite-dimensional decomposition, hence the approximation property, and it has the Radon--Nikod\'ym property. By Grothendieck's theorem,
\[
\nu(T)\le\nu(T|_{\chi_UX})=i(T|_{\chi_UX})\le i(T)\le p\,\kappa(T)\sup_xi_s(T;x)\le p\,\kappa(T)\sup_x\nu_s(T;x).
\]
\end{enumerate}
This argument uses only the window estimate and the gliding hump bound in the proof of Theorem~\ref{t:ideal}, and none of Lemmas~\ref{l:ttail}, \ref{l:beta} and Proposition~\ref{p:stricttail}; Lemma~\ref{l:Qtail} enters only through property~(ii). The convergence $TP_{[1,N]}\to T$ in nuclear norm also follows: since $(F_n)$ is shrinking on $\chi_UX$, the argument of Lemma~\ref{l:shr} applied to a nuclear representation of $T|_{\chi_UX}$ gives $\nu(T(\chi_U-P_{[1,N]}))\to0$. So the tail estimates are needed only when $X'$ fails the Radon--Nikod\'ym property, for instance for $\ell_1$-sums of the blocks.
\end{remark}

\begin{remark}\label{r:conv}
(1) \emph{The converse.} If $T$ is nuclear, then $T$ is weakly cyclically nuclear, but in general not strictly cyclically nuclear, because the nuclear norm depends on the target: see Example~\ref{e:conv}, where the domain is $\ell_2$ and the target is $Z_2$. The converse does hold if $\sum_n\|TP_n\|<\infty$ (as in Proposition~\ref{p:red}), or if the subspaces $Y(Tx)$ are complemented in $Y$ with a common bound.

(2) \emph{Real scalars.} The proof of Theorem~\ref{t:eig} uses, for each $n$, an eigenvalue $\mu_n$ of $\bar B_nT_n$ with $\operatorname{Re}\mu_n\ge a_n/\dim F_n$; over $\C$ it exists because $a_n=\tr(\bar B_nT_n)$ is the sum of the eigenvalues. Over $\mathbb R$ one needs a \emph{real} eigenvalue $\mu_n\ge a_n/\dim F_n$, and this may fail even if real eigenvalues exist: a $3\times3$ matrix with eigenvalues $-\varepsilon$ and $1\pm i$ has trace $2-\varepsilon$, but its only real eigenvalue is negative. It exists automatically when $\dim F_n=1$; for $p=1$ see Remark~\ref{r:p1}. For real scalars, Proposition~\ref{p:real} below replaces the eigenvector by a norming pair, at the cost of a domain constant.

(3) \emph{Comparison with the weak form.} On $Z_2$ both Theorem~\ref{t:strict} and Theorem~\ref{t:ce} apply: the operator $D_\lambda$ of Theorem~\ref{t:ce} is weakly but not strictly cyclically nuclear (Remark~\ref{r:Z2strict}).

(4) \emph{Order continuity.} In Lemma~\ref{l:ttail} the strict form supplies exactly the order continuity of the target along the blocks that the converse part of \cite[Theorem~3.6(iii)]{DKO} requires as condition (N1). In the weak form the vectors $c_k$ are arbitrary elements of $Y$.
\end{remark}

\subsection{Real scalars}
For a finite-dimensional real normed space $F$ and $M\in L(F)$ let $v(M)=\max\{\varphi(Mv):\ v\in F,\ \varphi\in F',\ \|v\|=\|\varphi\|=\varphi(v)=1\}$ (the numerical radius in the sense of Lumer; the maximum exists by compactness).

\begin{lemma}\label{l:numrange}
Let $F$ be a real normed space of dimension $d$ and $M\in L(F)$. Then $v(M)\ge\tr M/d$.
\end{lemma}

\begin{proof}
Let $(e_j,e_j^*)_{j=1}^d$ be an Auerbach basis of $F$: $\|e_j\|=\|e_j^*\|=e_j^*(e_j)=1$ and $e_i^*(e_j)=0$ for $i\ne j$. Each pair $(e_j,e_j^*)$ is admissible in the definition of $v(M)$, so $e_j^*(Me_j)\le v(M)$, and $\tr M=\sum_{j=1}^de_j^*(Me_j)\le d\,v(M)$.
\end{proof}

For a window $A$ let $\kappa'_X(A)$ be the supremum of $\|\sum_{n\in A}(v_n\otimes\varphi_n)P_n\|$ over all unit vectors $v_n\in F_n$ and $\varphi_n\in F_n'$ with $\|\varphi_n\|=\varphi_n(v_n)=1$, where $(v\otimes\varphi)P_nx=\varphi(P_nx)v$, and put $\kappa'_X=\sup_A\kappa'_X(A)$. Each such operator is a projection of $X_A$ onto $X(w)$, $w=\sum_nv_n$, so $\kappa'_X\ge\kappa_X$ (Definition~\ref{d:kappaX}). If $p=1$, then $\kappa'_X=1$, since the operator is $P_A$; and $\kappa'_X=1$ whenever $X_A$ is a K\"othe--Bochner sum of its blocks, $\|\sum_nx_n\|=\|(\|x_n\|)_n\|_E$, since $|\varphi_n(x_n)|\le\|x_n\|$.

\begin{proposition}[real scalars]\label{p:real}
Keep the setting of this section, but with real scalars. Then for every window $A$,
\[
\nu(TP_A)\le p\,\kappa'_X\,\kappa(T)\sup\{\nu_s(T;w):\ w\ \text{a direction field supported in}\ A\}.
\]
Consequently, if $\kappa'_X\kappa(T)<\infty$ and $T$ is strictly cyclically nuclear, then $T$ is nuclear and $\nu(T)\le p\,\kappa'_X\,\kappa(T)\sup_x\nu_s(T;x)$.
\end{proposition}

\begin{proof}
Follow the proof of Theorem~\ref{t:eig}, averaging over the sign changes $M_\varepsilon$, $\varepsilon\in\{-1,1\}^A$, in place of $\T^A$ (they are elements of $C(K)$ of modulus one), and using $M'_\varepsilon$ with $\varepsilon_n=\operatorname{sign}a_n$ to make all $a_n=\tr(\bar B_nT_n)\ge0$. By Lemma~\ref{l:numrange} there are unit vectors $v_n\in F_n$ and norming functionals $\varphi_n$ with $\varphi_n(\bar B_nT_nv_n)\ge a_n/\dim F_n\ge a_n/p$. Put $w=\sum_nv_n$, $u_n=Tv_n$, let $R$ be a projection of $Y(Tw)$ onto $\spn\{u_n\}$ with $\|R\|\le(1+\varepsilon)\kappa(T)$, $\Pi=\sum_n(v_n\otimes\varphi_n)P_n$ and $S=\Pi\bar BR:Y(Tw)\to X(w)$. Then $\|S\|\le(1+\varepsilon)\kappa'_X\kappa(T)$ and $STv_n=\Pi\bar B_nT_nv_n=\varphi_n(\bar B_nT_nv_n)v_n$, so by trace duality on $X(w)$
\[
\nu(T')\le\sum_na_n\le p\,\tr(ST|_{X(w)})\le p(1+\varepsilon)\kappa'_X\kappa(T)\,\nu_s(T;w).
\]
The tail estimates (Lemmas~\ref{l:Qtail}, \ref{l:ttail}, \ref{l:beta} and Proposition~\ref{p:stricttail}) do not use complex scalars, and the proof of Theorem~\ref{t:strict} applies.
\end{proof}

So the real case of Theorem~\ref{t:strict} holds for multiplicity one and for K\"othe--Bochner sums of the blocks, in particular for $E(F)$-type modules over sequence lattices. On $Z_2$, $\kappa'_X\ge\kappa_X=\infty$ (Section~\ref{s:ideals}), and the real case is open there.

\begin{remark}[multiplicity one]\label{r:p1}
If $p=1$, much more is true: neither $\kappa(T)$ nor complex scalars are needed, the weak form suffices, and the ideal is arbitrary. Indeed, $T$ is compact (Theorem~\ref{t:ccfm}) and $T=TP_U$ with $P_U=\sup_nP_n$ (Proposition~\ref{p:struct}). Each $P_nX$ is one-dimensional; choose $v_n\in P_nX$ with $\|v_n\|=1$ and put $w=\sum_n2^{-n}v_n$. Then $v_n=2^nP_nw\in X(w)$, and by Bade completeness $P_UX=\cl\spn\{v_n\}=X(w)$. Hence $T=T|_{X(w)}\circ P_U$ with $\|P_U\|\le1$, and for every Banach operator ideal $(\mathfrak A,\alpha)$
\[
\alpha(T)\le\alpha_w(T;w)\le\alpha_s(T;w).
\]
So for $p=1$ a single cyclic subspace carries $T$. For $p\ge2$ a single direction field does not span $P_UX$, and the eigenvector field of Theorem~\ref{t:eig}, together with the projection $R$ onto $\spn\{u_n\}$, is needed; this is where $\kappa(T)$ enters.
\end{remark}

\section{The strict form for other operator ideals}\label{s:ideals}

We keep the setting of Section~\ref{s:strict}; in particular $T$ is assumed cyclically compact. For a general ideal the trace duality argument of Theorem~\ref{t:eig} pairs $T|_{X(w)}$ with an operator $S$ that takes values in $X(w)$, while the averaged operator $\bar B$ is controlled only as an operator into $X_A$. For the operator norm, which is injective, this makes no difference; for a general adjoint ideal $\mathfrak A^*$ it does, and we need a projection on the domain side.

\begin{definition}\label{d:kappaX}
For a window $A$ and a direction field $w$ supported in $A$, let $\kappa_X(w)$ be the least norm of a projection of $X_A$ onto $X(w)$ if $w\ne0$, and $\kappa_X(0)=1$; let $\kappa_X=\sup_w\kappa_X(w)\in[1,\infty]$.
\end{definition}

$\kappa_X=1$ if $p=1$ (then $X(w)=X_A$ when all $v_n\ne0$), and whenever $X_A$ is a K\"othe--Bochner sum of its blocks, $\|\sum_nx_n\|=\|(\|x_n\|)_n\|_E$ for a Banach sequence lattice $E$ (for instance $\ell_r$- or $c_0$-sums): then $\sum_n\pi_n$, with norm-one projections $\pi_n$ of $F_n$ onto $\spn\{v_n\}$ (Hahn--Banach), is a projection of norm one. On $Z_2$, $\kappa_X=\infty$: averaging over the block sign changes, which preserve $X(w)$, turns any projection onto $X(w)$ into a diagonal one of no larger norm, and Theorem~\ref{t:proj} applies.

\begin{theorem}\label{t:ideal}
Let $(\mathfrak A,\alpha)$ be a maximal right-accessible Banach operator ideal and let $T$ be strictly cyclically in $\mathfrak A$.
\begin{enumerate}[label=(\alph*)]
\item If $\kappa_X\kappa(T)<\infty$, then $T\in\mathfrak A$ and $\alpha(T)\le p\,\kappa_X\,\kappa(T)\,\sup_{x}\alpha_s(T;x)<\infty$.
\item If $\mathfrak A^*$ is injective on finite-dimensional spaces (for instance $\mathfrak A=\mathfrak I$, since $\mathfrak I^*=\mathfrak L$) and $\kappa(T)<\infty$, the factor $\kappa_X$ can be omitted: $\alpha(T)\le p\,\kappa(T)\sup_x\alpha_s(T;x)$.
\item If $\mathfrak A$ is injective and $\kappa_X<\infty$, the weak form suffices and $\kappa(T)$ can be omitted: if $T$ is weakly cyclically in $\mathfrak A$, then $T\in\mathfrak A$ and $\alpha(T)\le p\,\kappa_X\sup_x\alpha_w(T;x)$.
\end{enumerate}
\end{theorem}

\begin{proof}
\emph{Finite windows.} The proof of Theorem~\ref{t:eig} works with $\alpha$ in place of $\nu$. On the finite-dimensional spaces $X_A$, $Y_A$, $\alpha(T')=\sup\{|\tr(T'B)|:\alpha^*(B)\le1\}$ \cite[17.9]{DF}. Averaging and multiplication by $M'_u$ do not increase $\alpha^*$ (ideal property, isometries, convexity). Let $w$, $u_n=Tv_n$ and $R$ be as there, and let $\Pi_w$ be a projection of $X_A$ onto $X(w)$ with $\|\Pi_w\|\le(1+\varepsilon)\kappa_X(w)$. Put $S=\Pi_w\bar BR:Y(Tw)\to X(w)$. Since $\bar Bu_n=\mu_nv_n\in X(w)$, $ST|_{X(w)}$ is again diagonal with entries $\mu_n$, and by the ideal property of $\mathfrak A^*$, with $S$ regarded as an operator into $X(w)$,
\[
\alpha^*(S)\le\|\Pi_w\|\,\alpha^*(\bar B)\,\|R\|\le(1+\varepsilon)^2\kappa_X\kappa(T).
\]
Since $X(w)$ is finite-dimensional and $\mathfrak A$ is maximal and right-accessible, $|\tr(ST|_{X(w)})|\le\alpha^*(S)\,\alpha_s(T;w)$ by \ref{F1}. So $\alpha(TP_A)\le p\kappa_X\kappa(T)\sup_w\alpha_s(T;w)$. This proves the window estimate in (a). In (b), $\bar BR$ already takes values in $X(w)$, and its $\mathfrak A^*$-norm as an operator into $X(w)$ equals its norm as an operator into $X_A$ by injectivity of $\mathfrak A^*$; so $\Pi_w$ is not needed. In (c), take $S=\Pi_w\bar B|_{\spn\{u_n\}}:\spn\{u_n\}\to X(w)$ and regard $T|_{X(w)}$ as an operator into $\spn\{u_n\}$, whose $\alpha$-norm is $\alpha_w(T;w)$ by injectivity of $\mathfrak A$; then $R$ is not needed.

\emph{Uniform bound.} Lemma~\ref{l:beta} cannot be quoted, since its proof uses Lemma~\ref{l:ttail}, which is specific to nuclear representations. Instead put
\[
\beta_{\mathfrak A}=\sup\{\alpha_s(TP_A;x):x\in X,\ A\ \text{a window}\}.
\]
Then $\beta_{\mathfrak A}<\infty$. Otherwise, choose inductively $N_1=0$, $x^{(k)}\in X$ of norm one (as in Proposition~\ref{p:stricttail}, normalizing does not change $\alpha_s(TP_A;x)$) and windows $A_k\subseteq(N_k,\infty)$ with $\alpha_s(TP_{A_k};x^{(k)})\ge4^k$, and put $N_{k+1}=\max A_k$; this is possible by (i), because the part of a window in $[1,N_k]$ contributes at most $N_k\|T\|$, by the bound $\alpha(U)\le N\|U\|$ for operators with $N$-dimensional domain (Auerbach). For $w=\sum_k2^{-k}P_{A_k}x^{(k)}$ we have $X(P_{A_k}w)=X(P_{A_k}x^{(k)})$, so by (ii) $\alpha_s(T;w)\ge\alpha_s(TP_{A_k};x^{(k)})\ge4^k$ for all $k$, contradicting $T|_{X(w)}\in\mathfrak A(X(w),Y(Tw))$. Moreover $\beta_{\mathfrak A}=\sup_x\alpha_s(T;x)$: the inequality $\le$ is (ii); conversely, $TP_{[1,N]}|_{X(x)}\to T|_{X(x)}$ in the strong operator topology as operators into $Y(Tx)$ (Proposition~\ref{p:struct}(c)), and their $\alpha$-norms into $Y(Tx)$ are at most $\alpha_s(TP_{[1,N]};x)\le\beta_{\mathfrak A}$, so $\alpha_s(T;x)\le\beta_{\mathfrak A}$ by \ref{F3}. In the injective case the same argument applies to $\alpha_w$, and (ii) holds trivially, since $X(P_{A'}x)\subseteq X(P_Ax)$.

\emph{Limit.} $TP_{[1,N]}\to T$ pointwise and $\alpha(TP_{[1,N]})$ is bounded by the respective constant times $\beta_{\mathfrak A}$, so $T\in\mathfrak A$ with the same bound by \ref{F3}.
\end{proof}

No tail estimate is needed: a maximal ideal is determined by its finite-dimensional pieces. Tails are needed only to pass from a maximal ideal to its minimal kernel, and for minimal kernels they are always small. Recall that for a Banach operator ideal $(\mathfrak A,\alpha)$ the minimal kernel is $\mathfrak A^{\min}=\overline{\mathfrak F}\circ\mathfrak A\circ\overline{\mathfrak F}$, where $\overline{\mathfrak F}$ denotes the approximable operators, with the norm $\alpha^{\min}(S)=\inf\|R\|\alpha(S_0)\|U\|$ over all factorizations $S=RS_0U$ with $R,U$ approximable \cite[Section~22]{DF}. We have $\|S\|\le\alpha(S)\le\alpha^{\min}(S)$, and the finite rank operators are $\alpha^{\min}$-dense in $\mathfrak A^{\min}(E,F)$: if $R_k\to R$ and $U_k\to U$ in operator norm with $R_k,U_k$ of finite rank, then $\alpha^{\min}(RS_0U-R_kS_0U_k)\le\|R-R_k\|\alpha(S_0)\|U\|+\|R_k\|\alpha(S_0)\|U-U_k\|\to0$. In particular every operator in $\mathfrak A^{\min}$ is approximable, hence compact. We write $\alpha^{\min}_s(T;x)=\alpha^{\min}(T|_{X(x)}:X(x)\to Y(Tx))$ and $\alpha^{\min}_s(TP_A;x)=\alpha^{\min}_s(T;P_Ax)$.

\begin{lemma}\label{l:mintail}
Let $(\mathfrak A,\alpha)$ be a Banach operator ideal and let $T$ be strictly cyclically in $\mathfrak A^{\min}$.
\begin{enumerate}[label=(\alph*)]
\item For every $x\in X$, $\alpha^{\min}_s(TP_{(N,\infty)};x)\to0$ as $N\to\infty$.
\item $\beta_{\min}:=\sup_{x\in X}\alpha^{\min}_s(T;x)<\infty$ and $\sigma^{\min}_N:=\sup_{x\in X}\alpha^{\min}_s(TP_{(N,\infty)};x)\to0$.
\end{enumerate}
\end{lemma}

\begin{proof}
(a) Let $x\in X$, $\varepsilon>0$, and $S_x=T|_{X(x)}:X(x)\to Y(Tx)$. By density there is a finite rank operator $S=\sum_{j=1}^mf_j\otimes c_j$, $f_j\in X(x)'$, $c_j\in Y(Tx)$, with $\alpha^{\min}(S_x-S)<\varepsilon$. Let $E_N=X(P_{(N,\infty)}x)$, $H_N=Y(TP_{(N,\infty)}x)$, and let $Q_N=Q_{(N,\infty)}$ be the band projection of Lemma~\ref{l:Qtail}, regarded as a contraction of $Y(Tx)$ onto $H_N$. For $z\in E_N$ we have $Tz=TP_{(N,\infty)}z=Q_NTz$, so
\[
T|_{E_N}=Q_N(S_x-S)|_{E_N}+\sum_{j=1}^m\bigl(f_j|_{E_N}\bigr)\otimes Q_Nc_j:\ E_N\to H_N .
\]
By the ideal property and the rank one norm, $\alpha^{\min}_s(TP_{(N,\infty)};x)\le\varepsilon+\sum_j\|f_j\|\,\|Q_Nc_j\|$, and $\|Q_Nc_j\|\to0$ by Lemma~\ref{l:Qtail}. Hence $\limsup_N\alpha^{\min}_s(TP_{(N,\infty)};x)\le\varepsilon$.

(b) The properties (i) and (ii) of $\nu_s$ stated after Lemma~\ref{l:ttail} hold for $\alpha^{\min}_s$, with the same proofs (ideal property and Lemma~\ref{l:Qtail}), and so does the bound $\alpha^{\min}(U)\le N\|U\|$ for operators with $N$-dimensional domain (Auerbach). With these facts and (a) in place of Lemma~\ref{l:ttail}, the proofs of Lemma~\ref{l:beta} and Proposition~\ref{p:stricttail} apply verbatim.
\end{proof}

For $\mathfrak A=\mathfrak I$ we have $\mathfrak I^{\min}=\mathfrak N$, and (a) is Lemma~\ref{l:ttail}; the proof above avoids the dominated convergence argument used there.

\begin{theorem}\label{t:min}
Let $(\mathfrak A,\alpha)$ be a maximal right-accessible Banach operator ideal and let $T$ be strictly cyclically in $\mathfrak A^{\min}$ (in (c), weakly cyclically in $\mathfrak A^{\min}$).
\begin{enumerate}[label=(\alph*)]
\item If $\kappa_X\kappa(T)<\infty$, then $T\in\mathfrak A^{\min}$, $TP_{[1,N]}\to T$ in $\alpha^{\min}$, and
\[
\alpha^{\min}(T)\le p\,\kappa_X\,\kappa(T)\sup_{x\in X}\alpha^{\min}_s(T;x)<\infty .
\]
\item If $\mathfrak A^*$ is injective on finite-dimensional spaces and $\kappa(T)<\infty$, the same holds without the factor $\kappa_X$.
\item If $\mathfrak A$ is injective and $\kappa_X<\infty$, the weak form suffices and $\kappa(T)$ can be omitted: if $T|_{X(x)}\in\mathfrak A^{\min}(X(x),Y)$ for every $x\in X$, then $T\in\mathfrak A^{\min}$, $TP_{[1,N]}\to T$ in $\alpha^{\min}$, and
\[
\alpha^{\min}(T)\le p\,\kappa_X\sup_{x\in X}\alpha_w(T;x)<\infty .
\]
\end{enumerate}
\end{theorem}

\begin{proof}
Let $A$ be a window, $X_A=P_AX$, $Y_A=\spn\bigcup_{n\in A}T(F_n)$ and $T'=T|_{X_A}:X_A\to Y_A$. Then $TP_A=J_AT'P_A$ with the inclusion $J_A:Y_A\to Y$ and $\|P_A\|,\|J_A\|\le1$, so $\alpha^{\min}(TP_A)\le\alpha^{\min}(T')$. Since $X_A$ is finite-dimensional, $\alpha^{\min}(T')=\alpha(T')$ by \ref{F1}. The window estimate in the proof of Theorem~\ref{t:ideal}(a), resp.\ (b), and the inequality $\alpha\le\alpha^{\min}$ give
\begin{equation}\label{e:minwin}
\alpha^{\min}(TP_A)\le p\,c\,\kappa(T)\sup\{\alpha^{\min}_s(T;w):\ w\ \text{a direction field supported in}\ A\},
\end{equation}
with $c=\kappa_X$ in (a) and $c=1$ in (b). If $A\subseteq(N,\infty)$ and $w$ is supported in $A$, then $\alpha^{\min}_s(T;w)=\alpha^{\min}_s(TP_{(N,\infty)};w)\le\sigma^{\min}_N$. Hence, for $M>N$, $\alpha^{\min}(TP_{[1,M]}-TP_{[1,N]})=\alpha^{\min}(TP_{(N,M]})\le p\,c\,\kappa(T)\,\sigma^{\min}_N\to0$ by Lemma~\ref{l:mintail}(b), so $(TP_{[1,N]})$ is Cauchy in the Banach space $\mathfrak A^{\min}(X,Y)$. Its limit $S_0$ satisfies $\|TP_{[1,N]}-S_0\|\le\alpha^{\min}(TP_{[1,N]}-S_0)\to0$, while $TP_{[1,N]}\to T$ in operator norm by Theorem~\ref{t:ccfm}; so $S_0=T$. Finally \eqref{e:minwin} with $A=[1,N]$ gives $\alpha^{\min}(TP_{[1,N]})\le p\,c\,\kappa(T)\beta_{\min}$, and letting $N\to\infty$ yields the bound.

(c) In the weak form the operators $T|_{X(x)}$ are approximated by finite rank operators with values in $Y$ rather than in $Y(Tx)$, so the proof of Lemma~\ref{l:mintail}(a) does not apply; we use instead the compact factorization and injectivity argument of \cite[Theorem~3.6(ii)]{DKO}. Write $\alpha_w(TP_A;x)=\alpha_w(T;P_Ax)$.

\emph{Tails for a fixed $x$.} Let $x\in X$ and $E_N=X(P_{(N,\infty)}x)$. Since $T|_{X(x)}\in\mathfrak A^{\min}(X(x),Y)=\overline{\mathfrak F}\circ\mathfrak A\circ\overline{\mathfrak F}$, absorbing the right approximable factor into the middle one we get $T|_{X(x)}=KU$ with $U\in\mathfrak A(X(x),Z)$ and $K:Z\to Y$ compact, for some Banach space $Z$. Let $Z_N$ be the closure of $U(E_N)$ and $\eta_N=\|K|_{Z_N}\|$; the sequence $(\eta_N)$ decreases. We claim $\eta_N\to0$. Let $H=Y(Tx)$ and $Q_N=Q_{(N,\infty)}$ (Lemma~\ref{l:Qtail}). By continuity and Theorem~\ref{t:KO6}, $K(Z_N)\subseteq\cl T(E_N)\subseteq Y(TP_{(N,\infty)}x)=Q_NH$. If the claim fails, there are $\varepsilon>0$, $N_1<N_2<\cdots$ and $z_j\in Z_{N_j}$ with $\|z_j\|\le1$ and $\|Kz_j\|\ge2\varepsilon$. Since $K$ is compact and $H$ is closed, passing to a subsequence we may assume $Kz_j\to y\in H$. As $Kz_j\in Q_{N_j}H$ and $\|Q_{N_j}\|\le1$,
\[
2\varepsilon\le\|Kz_j\|=\|Q_{N_j}Kz_j\|\le\|Kz_j-y\|+\|Q_{N_j}y\|\to0
\]
by Lemma~\ref{l:Qtail}, a contradiction. Now $T|_{E_N}=K|_{Z_N}\circ U_N$, where $U_N:E_N\to Z_N$ is the corestriction of $U|_{E_N}$; by injectivity of $\mathfrak A$, $\alpha(U_N)=\alpha(U|_{E_N})\le\alpha(U)$. Hence
\[
\alpha_w(TP_{(N,\infty)};x)=\alpha(T|_{E_N}:E_N\to Y)\le\eta_N\,\alpha(U)\to0 .
\]

\emph{Uniformity.} The properties (i) and (ii) stated after Lemma~\ref{l:ttail} hold for $\alpha_w$: (ii) trivially, since $X(P_{A'}x)\subseteq X(P_Ax)$, and (i) because $T|_{X(P_Ax)}=T|_{X(P_{A_1}x)}P_{A_1}+T|_{X(P_{A_2}x)}P_{A_2}$. So does the bound $\alpha(V)\le N\|V\|$ for operators with $N$-dimensional domain. With the tail estimate just proved in place of Lemma~\ref{l:ttail}, the proofs of Lemma~\ref{l:beta} and Proposition~\ref{p:stricttail} apply verbatim and give
\[
\beta_w:=\sup_{x\in X}\alpha_w(T;x)<\infty,\qquad \sigma^w_N:=\sup_{x\in X}\alpha_w(TP_{(N,\infty)};x)\to0 ,
\]
where in the proof of Lemma~\ref{l:beta} the contradiction is with $T|_{X(w)}\in\mathfrak A^{\min}(X(w),Y)\subseteq\mathfrak A(X(w),Y)$.

\emph{Windows and limit.} For a window $A$ let $T_A=T|_{X_A}:X_A\to Y$. Then $\alpha^{\min}(TP_A)\le\alpha^{\min}(T_A)=\alpha(T_A)$ by \ref{F1}, and the window estimate of Theorem~\ref{t:ideal}(c) gives
\[
\alpha^{\min}(TP_A)\le p\,\kappa_X\sup\{\alpha_w(T;w):\ w\ \text{a direction field supported in}\ A\}.
\]
If $A\subseteq(N,\infty)$ and $w$ is supported in $A$, then $\alpha_w(T;w)=\alpha_w(TP_{(N,\infty)};w)\le\sigma^w_N$. As in (a), $(TP_{[1,N]})$ is Cauchy in $\mathfrak A^{\min}(X,Y)$ and its limit is $T$ (Theorem~\ref{t:ccfm}), and $\alpha^{\min}(TP_{[1,N]})\le p\,\kappa_X\beta_w$ yields the bound.
\end{proof}

\begin{remark}\label{r:minweak}
(1) In (c) neither $\kappa(T)$ nor any property of $Y$ or of $X'$ is used; the target enters only through the band projections $Q_{(N,\infty)}$ of Lemma~\ref{l:Qtail}, applied to the ranges of the compact factors. Write $\alpha^{\min}_w(T;x)=\alpha^{\min}(T|_{X(x)}:X(x)\to Y)$. Then $\alpha_w(T;x)\le\alpha^{\min}_w(T;x)\le\alpha^{\min}_s(T;x)$, so the bound in (c) is stated in terms of the smallest of these three quantities; for an operator satisfying the hypotheses of both (a) and (c) it is sharper than the bound in (a) (and has no factor $\kappa(T)$).

(2) Even if $\mathfrak A$ is injective, $\mathfrak A^{\min}$ need not be, so the weak and the strict forms in (c) are different hypotheses. For $\mathfrak A=\mathfrak I$, which is not injective, the weak form fails on $Z_2$ (Theorem~\ref{t:ce}); but there $\kappa_X=\infty$ as well, so we do not know whether injectivity is needed in (c) when $\kappa_X<\infty$.
\end{remark}

\begin{corollary}\label{t:Nr}
\begin{enumerate}[label=(\arabic*)]
\item ($\mathfrak A=\mathfrak I$.) Since $\mathfrak I^{\min}=\mathfrak N$ and $\mathfrak I^*=\mathfrak L$ is injective, Theorem~\ref{t:min}(b) contains Theorem~\ref{t:strict}.
\item ($\mathfrak A=\mathfrak I_r$, $1<r<\infty$.) Let $T$ be strictly cyclically $r$-nuclear, with $\nu_{r,s}(T;x)=\nu_r(T|_{X(x)}:X(x)\to Y(Tx))$. If $\kappa_X\kappa(T)<\infty$, then $T$ is $r$-nuclear, $TP_{[1,N]}\to T$ in $\nu_r$, and $\nu_r(T)\le p\,\kappa_X\,\kappa(T)\sup_x\nu_{r,s}(T;x)<\infty$.
\end{enumerate}
\end{corollary}

\begin{proof}
(2) $\mathfrak I_r$ is maximal and right-accessible, and $\mathfrak I_r^{\min}=\mathfrak N_r$ (Section~\ref{s:prel}); apply Theorem~\ref{t:min}(a).
\end{proof}

For real scalars the window estimate of Proposition~\ref{p:real} gives Theorem~\ref{t:min} with the additional factor $\kappa'_X$; Lemma~\ref{l:mintail} does not use complex scalars.

\begin{corollary}\label{c:ideal}
In the setting of Section~\ref{s:strict}:
\begin{enumerate}[label=(\arabic*)]
\item If $\kappa(T)<\infty$ and $T$ is strictly cyclically integral, then $T$ is integral. If $\kappa_X\kappa(T)<\infty$ and $T$ is strictly cyclically $r$-integral, then $T$ is $r$-integral. If $X$ is reflexive, cyclic compactness need not be assumed: each $T|_{X(x)}$ is $r$-summing, hence completely continuous, hence compact on the reflexive space $X(x)$.
\item If $\kappa_X<\infty$ and $T$ is weakly cyclically $q$-summing, then $T$ is $q$-summing and $\pi_q(T)\le p\,\kappa_X\sup_x\pi_q(T|_{X(x)})$, for every target $Y$. If $p=1$, $\kappa_X=1$ (Remark~\ref{r:p1}).
\item The operator $D_\lambda$ of Theorem~\ref{t:ce} on $Z_2$ is weakly cyclically $1$-summing, since $\pi_1(D_\lambda|_{X(w)})\le\nu_w(D_\lambda;w)\le C$ for all $w$, but it is not integral; so the weak form fails for $\mathfrak I$. Nevertheless $D_\lambda$ is $1$-summing, and $r$-nuclear, hence $r$-integral, for every $1<r<\infty$ (Proposition~\ref{p:Dpi1}), although $\kappa_X=\infty$ on $Z_2$, so that (2) does not apply. So $D_\lambda$ is not a counterexample for $\Pi_1$, nor for $\mathfrak N_r$ or $\mathfrak I_r$ with $r>1$, and it suggests that the factor $\kappa_X$ may not be needed.
\end{enumerate}
\end{corollary}

For $q=1$ the domain constant $\kappa_X$ can be avoided altogether: weak cyclic $1$-summability always gives a factorization through $\ell_1$, by the argument of Johnson, Lindenstrauss and Schechtman for the Gordon--Lewis property of spaces with a finite-dimensional unconditional decomposition \cite[Proposition~1]{JLS}. No disjointness preservation, eigenvectors, complex scalars or condition on the target is needed for the factorization.

\begin{proposition}\label{p:GL}
Let $X$ be a Banach space with a Bade complete Boolean algebra of projections $\mathcal B$ such that $\dim\chi X\le p$ for every atom $\chi$ of $\mathcal B$ (e.g.\ of multiplicity at most $p$), let $\chi_a$ be the supremum of the atoms, and let $T:X\to Y$ be a bounded operator into a Banach space $Y$ with $T=T\chi_a$. Put $\beta=\sup_{x\in X}\pi_1(T|_{X(x)})$.
\begin{enumerate}[label=(\alph*)]
\item If $\beta<\infty$, then $T$ factors through a space $\ell_1(\Gamma)$: $T=AB$ with $\|A\|\,\|B\|\le p\beta$.
\item If moreover $Y$ is a Hilbert space, then $T$ is $1$-summing and $\pi_1(T)\le K_Gp\beta$, where $K_G$ is Grothendieck's constant.
\end{enumerate}
If $Y$ is a Banach $C(K_2)$-module and $T$ is disjointness preserving, the condition $T=T\chi_a$ holds automatically when $\beta<\infty$.
\end{proposition}

\begin{proof}
(a) Let $(\chi_k)_{k\in\Gamma_0}$ be the atoms of $\mathcal B$, $G_k=T(\chi_kX)$, $\dim G_k\le p$. For $x\in X$ the elements $\chi_kx$ lie in $X(x)$, only countably many are nonzero, and $x':=\chi_ax=\sum_k\chi_kx$ unconditionally by Bade completeness. They are weakly $1$-summable in $X(x)$ with constant $\|x\|$: for $\|\varphi\|\le1$ and a finite set $F$ of atoms, $\sum_{k\in F}|\varphi(\chi_kx)|=|\varphi(\sum_{k\in F}\varepsilon_k\chi_kx)|\le\|x\|$ for suitable unimodular $\varepsilon_k$, because $\sum_{k\in F}\varepsilon_k\chi_k\in C(K)$ has norm at most one. Hence
\[
\sum_k\|T\chi_kx\|\le\pi_1(T|_{X(x)})\,\|x\|\le\beta\|x\| .
\]
So $B_0:X\to\ell_1(G_k)$, $B_0x=(T\chi_kx)_k$, is bounded with $\|B_0\|\le\beta$, and $A_0:\ell_1(G_k)\to Y$, $(g_k)\mapsto\sum_kg_k$, has norm at most one. Since $T=T\chi_a$, $Tx=\sum_kT\chi_kx=A_0B_0x$. Finally, an Auerbach basis in each $G_k$ gives an isomorphism $J$ of $\ell_1(\Gamma)$, for a suitable index set $\Gamma$, onto $\ell_1(G_k)$ with $\|J\|\le1$ and $\|J^{-1}\|\le p$. Put $A=A_0J$ and $B=J^{-1}B_0$.

(b) By Grothendieck's theorem every operator from $\ell_1(\Gamma)$ into a Hilbert space is $1$-summing with $\pi_1\le K_G\|\cdot\|$ \cite[Theorem~3.4]{DJT}. Hence $\pi_1(T)\le\pi_1(A)\|B\|\le K_Gp\beta$.

For the last statement: a $1$-summing operator is completely continuous, so for $x\in X$ the restriction of $T$ to the atomless order continuous Banach lattice $X((I-\chi_a)x)$ (Lemma~\ref{l:atoms}) is a completely continuous disjointness preserving operator, and it vanishes by Lemma~\ref{l:rad}.
\end{proof}

\begin{remark}\label{r:GL}
(1) Proposition~\ref{p:GL} locates the difficulty in the weak form for $\Pi_1$ entirely in the target: $T=AB$ with $B$ bounded into $\ell_1$, and $T$ is $1$-summing as soon as $A$ is, e.g.\ for Hilbert targets, without any assumption on $\kappa_X$. On $Z_2$ the natural target is $Z_2$ itself, which is not a Hilbert space; there the question remains open (Section~\ref{s:open}).

(2) The proof is the converse direction of \cite[Proposition~1]{JLS}, where it is shown that every $1$-summing operator on a space with an unconditional decomposition into subspaces of bounded dimension factors through $\ell_1$; in particular $Z_2$ has the Gordon--Lewis property \cite{GL}, although it fails Gordon--Lewis local unconditional structure \cite[Theorem~4]{JLS}. Gordon, Junge, Meyer and Reisner \cite{GJMR} show that the Gordon--Lewis constant of the span of the first $n$ blocks of $Z_2$ is bounded while its local unconditional structure constant is of order $\log n$.
\end{remark}

\begin{center}\small
\begin{tabular}{lll}
ideal & weak form & strict form\\ \hline
$\mathfrak N$ & fails ($Z_2$) & holds if $\kappa(T)<\infty$ (Theorem~\ref{t:strict})\\
$\mathfrak I$ & fails ($Z_2$) & holds if $\kappa(T)<\infty$ (Theorem~\ref{t:ideal}(b))\\
$\mathfrak I_r$, $r>1$ & open ($Z_2$ is no counterexample) & holds if $\kappa_X\kappa(T)<\infty$ (Theorem~\ref{t:ideal}(a))\\
$\mathfrak N_r$, $r>1$ & open ($Z_2$ is no counterexample) & holds if $\kappa_X\kappa(T)<\infty$ (Corollary~\ref{t:Nr})\\
$\mathfrak A^{\min}$, $\mathfrak A$ max.\ r.-acc. & fails ($\mathfrak N$, $Z_2$); open if $\kappa_X<\infty$ & holds if $\kappa_X\kappa(T)<\infty$ (Theorem~\ref{t:min}(a))\\
$\mathfrak A^{\min}$, $\mathfrak A$ also inj. & holds if $\kappa_X<\infty$ (Thm.~\ref{t:min}(c)) & holds if $\kappa_X<\infty$\\
$\Pi_q$ (injective) & holds if $\kappa_X<\infty$ & same as weak (Theorem~\ref{t:ideal}(c))\\
$\Pi_1$, Hilbert target & holds (Proposition~\ref{p:GL}) & holds\\
any ideal, $p=1$ & holds & holds (Remark~\ref{r:p1})
\end{tabular}
\end{center}

\section{Unbounded multiplicity}\label{s:unb}

If $\mathcal B$ has finite but unbounded multiplicity, cyclically compact operators are still compact (Theorem~\ref{t:ccfm}), but the factor $p$ in Theorems~\ref{t:eig} and~\ref{t:ideal} cannot be replaced by a constant independent of the multiplicity.

\begin{example}\label{e:unb}
Let $X=Y=(\bigoplus_n\ell_2^n)_{\ell_2}$, a Hilbert space, with $\ell_\infty$ acting blockwise. The Boolean algebra $\mathcal B$ of the idempotents of $\ell_\infty$ is Bade complete, the $n$-th block projection $e_n$ is an atom of $\mathcal B$, and $\mathcal B$ has uniform multiplicity $n$ on $e_nX$; so $\mathcal B$ has finite, unbounded multiplicity. Let $T=\sum_n\lambda_ne_n$ with $\lambda_n>0$, $\lambda_n\to0$, a compact central operator. A cyclic subspace is $X(w)=\cl\spn\{w_n\}$, $w_n=e_nw$, an orthogonal sum of lines; if $w_n\ne0$ for all $n$, then $Y(Tw)=X(w)$, and $T|_{X(w)}$ is diagonal in an orthogonal basis with entries $\lambda_n$. Hence, for every $x$,
\[
\nu_s(T;x)\le\sum_n\lambda_n,\qquad\pi_2(T|_{X(x)})\le\Bigl(\sum_n\lambda_n^2\Bigr)^{1/2},
\]
while
\[
\nu(T)=i(T)=\sum_nn\lambda_n,\qquad\pi_2(T)=\Bigl(\sum_nn\lambda_n^2\Bigr)^{1/2}.
\]
With $\lambda_n=n^{-2}$, $T$ is strictly (and weakly) cyclically nuclear, with $\sup_x\nu_s(T;x)\le\pi^2/6$, but neither nuclear nor integral. With $\lambda_n=n^{-1}$, $T$ is cyclically $2$-summing but not $2$-summing. Here $\kappa(T)=1$, $X$ is reflexive, and $T$ is even central.
\end{example}

The example also shows that the factor $m$ in the following sufficient condition is sharp.

\begin{proposition}\label{p:weighted}
Let $X$ be a complex Banach space with a Bade complete Boolean algebra $\mathcal B$ of projections such that $\chi X$ is finite-dimensional for every atom $\chi$ of $\mathcal B$ (for instance, of finite multiplicity). For $m\in\N$ let $\chi^{(m)}\in\mathcal B$ be the supremum of the atoms $\chi$ with $\dim\chi X=m$. Let $T:X\to Y$ be a strictly cyclically nuclear disjointness preserving operator with $\kappa(T)<\infty$, and put $\beta_m=\sup\{\nu_s(T;x):x\in\chi^{(m)}X\}$. If $\sum_mm\beta_m<\infty$, then $T$ is nuclear and $\nu(T)\le\kappa(T)\sum_mm\beta_m$.
\end{proposition}

\begin{proof}
$\chi^{(m)}X$, with the restriction of $\mathcal B$, is a Bade complete module whose atoms have dimension $m$, its cyclic subspaces are cyclic subspaces of $X$, and $\kappa(T|_{\chi^{(m)}X})\le\kappa(T)$. By Theorem~\ref{t:strict}, $\nu(T\chi^{(m)})\le\nu(T|_{\chi^{(m)}X})\le m\kappa(T)\beta_m$. So $\sum_mT\chi^{(m)}$ converges in nuclear norm. Its sum is $T$: the $\chi^{(m)}$ are pairwise disjoint with supremum $\chi_a$, the supremum of all atoms, so $\sum_m\chi^{(m)}x=\chi_ax$ by Bade completeness, and $T=T\chi_a$ by Proposition~\ref{p:struct}.
\end{proof}

If $\mathcal B$ has finite multiplicity with Bade decomposition $(e_m)$, the atoms below $e_m$ are exactly the atoms of dimension $m$, so $\chi^{(m)}\le e_m$ and the proposition contains the corresponding statement with $e_m$ in place of $\chi^{(m)}$. In Example~\ref{e:unb}, $\nu(Te_m)=m\lambda_m=m\beta_m$, so the condition of Proposition~\ref{p:weighted} is also necessary there; in general we do not know a characterization of the strictly cyclically nuclear operators that are nuclear when the multiplicity is unbounded. The analogous statements hold for integral operators and, with the additional factor $\kappa_X$ of Definition~\ref{d:kappaX}, for maximal right-accessible ideals; for injective ideals the factor is $\kappa_X$ instead of $\kappa(T)$.

\section{Open problems}\label{s:open}
\begin{enumerate}[leftmargin=*]
\item \emph{Real scalars.} Does Theorem~\ref{t:strict} hold for real scalars without the constant $\kappa'_X$ of Proposition~\ref{p:real}, in particular on the real Kalton--Peck space? The obstruction is that a real matrix need not have a real eigenvalue at least the average of its trace (Remark~\ref{r:conv}(2)).
\item \emph{The domain constant.} Can $\kappa_X$ be omitted in Theorems~\ref{t:ideal}(a),(c) and~\ref{t:min}(a),(c)? Is injectivity of $\mathfrak A$ needed in Theorem~\ref{t:min}(c) when $\kappa_X<\infty$ (Remark~\ref{r:minweak}(2))? Weakly cyclically $1$-summing operators factor through $\ell_1$ and are $1$-summing for Hilbert targets (Proposition~\ref{p:GL}), and the operator $D_\lambda$ of Theorem~\ref{t:ce} is $1$-summing although $\kappa_X=\infty$ on $Z_2$ (Proposition~\ref{p:Dpi1}). Is every block-diagonal operator $Z_2\to Z_2$ that is uniformly $1$-summing on the cyclic subspaces $1$-summing?
\item \emph{The target constant.} Does Theorem~\ref{t:strict} hold without any assumption on the target, in particular without the assumption $e(T)<\infty$ of Remark~\ref{r:ext}, which is weaker than $\kappa(T)<\infty$? A counterexample would need $p\ge2$, a target in which finite disjoint families are not uniformly complemented, such as a reflexive Orlicz or Lorentz lattice, and domain windows $X(w)$ that are not uniformly injective.
\item \emph{Other finitely generated modules.} Does the strict form hold for finitely generated modules that are neither Bade complete nor of AM-type? By Theorem~\ref{t:cc} the operator is compact, but its blocks may sit at non-isolated points, and neither the projections $P_n$ on the domain nor the estimate \eqref{e:AM} are available.
\item \emph{Resolvability and properties defined by sequences.} Is every finitely generated module of AM-type resolvable (Definition~\ref{d:res})? Is every cyclically completely continuous disjointness preserving operator on a finitely generated module completely continuous (Remark~\ref{r:ccop}(5))? By Proposition~\ref{p:res} a counterexample must live on a non-resolvable module. On a Bade complete module of finite multiplicity whose Boolean algebra has no atoms, is every cyclically weakly compact disjointness preserving operator weakly compact (Remark~\ref{r:wc}(4))? For the identity the latter is \cite[Theorem~2]{KO14}.
\end{enumerate}

\subsection*{Acknowledgement}
Several of the results, and a first draft of this paper, were obtained with the help of Claude, an AI assistant developed by Anthropic. The authors have verified all arguments and take full responsibility for the content.


\begin{thebibliography}{99}
\bibitem{AAK} Y.~A.~Abramovich, E.~L.~Arenson and A.~K.~Kitover, \emph{Banach $C(K)$-modules and Operators Preserving Disjointness}, Pitman Res.\ Notes Math.\ Ser.\ 277, Longman, Harlow, 1992.
\bibitem{AB} C.~D.~Aliprantis and O.~Burkinshaw, \emph{Positive Operators}, Springer, Dordrecht, 2006.
\bibitem{AK} E.~L.~Arenson and A.~K.~Kitover, \emph{Compact disjointness preserving operators}, Funct.\ Anal.\ Appl.\ \textbf{26} (1992), 119--121.
\bibitem{Ba1} W.~G.~Bade, \emph{On Boolean algebras of projections and algebras of operators}, Trans.\ Amer.\ Math.\ Soc.\ \textbf{80} (1955), 345--360.
\bibitem{Ba2} W.~G.~Bade, \emph{A multiplicity theory for Boolean algebras of projections in Banach spaces}, Trans.\ Amer.\ Math.\ Soc.\ \textbf{92} (1959), 508--530.
\bibitem{DF} A.~Defant and K.~Floret, \emph{Tensor Norms and Operator Ideals}, North-Holland Math.\ Stud.\ 176, North-Holland, Amsterdam, 1993.
\bibitem{Di} J.~Dieudonn\'e, \emph{Champs de vecteurs non localement triviaux}, Arch.\ Math.\ \textbf{7} (1956), 6--10.
\bibitem{DJT} J.~Diestel, H.~Jarchow and A.~Tonge, \emph{Absolutely Summing Operators}, Cambridge Stud.\ Adv.\ Math.\ 43, Cambridge Univ.\ Press, 1995.
\bibitem{DS3} N.~Dunford and J.~T.~Schwartz, \emph{Linear Operators, Part III: Spectral Operators}, Wiley, New York, 1971.
\bibitem{DU} J.~Diestel and J.~J.~Uhl, Jr., \emph{Vector Measures}, Math.\ Surveys 15, Amer.\ Math.\ Soc., Providence, RI, 1977.
\bibitem{DKO} H.~Duru, A.~Kitover and M.~Orhon, \emph{Compact disjointness preserving operators in operator ideals: nuclearity, spectrum and trace}, arXiv:2612.02635.
\bibitem{GL} Y.~Gordon and D.~R.~Lewis, \emph{Absolutely summing operators and local unconditional structures}, Acta Math.\ \textbf{133} (1974), 27--48.
\bibitem{GJMR} Y.~Gordon, M.~Junge, M.~Meyer and S.~Reisner, \emph{The GL-l.u.st.\ constant and asymmetry of the Kalton--Peck twisted sum in finite dimensions}, Proc.\ Amer.\ Math.\ Soc.\ \textbf{139} (2011), 2793--2805.
\bibitem{JLS} W.~B.~Johnson, J.~Lindenstrauss and G.~Schechtman, \emph{On the relation between several notions of unconditional structure}, Israel J.\ Math.\ \textbf{37} (1980), 120--129.
\bibitem{KP} N.~J.~Kalton and N.~T.~Peck, \emph{Twisted sums of sequence spaces and the three space problem}, Trans.\ Amer.\ Math.\ Soc.\ \textbf{255} (1979), 1--30.
\bibitem{KO14} A.~Kitover and M.~Orhon, \emph{Reflexivity of Banach $C(K)$-modules via the reflexivity of Banach lattices}, Positivity \textbf{18} (2014), 475--488.
\bibitem{KO6} A.~Kitover and M.~Orhon, \emph{Spectrum of weighted composition operators part VI: essential spectra of $d$-endomorphisms of Banach $C(K)$-modules}, Positivity \textbf{25} (2021), 2173--2219.
\bibitem{KO} A.~Kitover and M.~Orhon, \emph{Compact disjointness preserving operators on Banach $C(K)$-modules}, Positivity \textbf{30} (2026), Paper No.~82.
\bibitem{KOarx} A.~Kitover and M.~Orhon, \emph{Compact disjointness preserving operators on Banach $C(K)$-modules}, revised version, arXiv:2606.22093.
\bibitem{KOc} A.~Kitover and M.~Orhon, \emph{Corrigendum to ``Compact disjointness preserving operators on Banach $C(K)$-modules''}, Positivity, to appear.
\bibitem{LT1} J.~Lindenstrauss and L.~Tzafriri, \emph{Classical Banach Spaces I. Sequence Spaces}, Springer, Berlin, 1977.
\bibitem{LT2} J.~Lindenstrauss and L.~Tzafriri, \emph{Classical Banach Spaces II. Function Spaces}, Springer, Berlin, 1979.
\bibitem{MN} P.~Meyer-Nieberg, \emph{Banach Lattices}, Universitext, Springer, Berlin, 1991.
\bibitem{Or83} M.~Orhon, \emph{Boolean algebras of commuting projections}, Math.\ Z.\ \textbf{183} (1983), 531--537.
\bibitem{Or10} M.~Orhon, \emph{The ideal center of the dual of a Banach lattice}, Positivity \textbf{14} (2010), 841--847.
\bibitem{dP} B.~de Pagter, \emph{Compact Riesz homomorphisms}, preprint, Leiden, 1979.
\bibitem{P} A.~Pietsch, \emph{Operator Ideals}, North-Holland, Amsterdam, 1980.
\bibitem{Sch} H.~H.~Schaefer, \emph{Banach Lattices and Positive Operators}, Springer, Berlin, 1974.
\bibitem{To} A.~E.~Tong, \emph{Diagonal nuclear operators on $l_p$ spaces}, Trans.\ Amer.\ Math.\ Soc.\ \textbf{143} (1969), 235--247.
\bibitem{Tz66} L.~Tzafriri, \emph{On multiplicity theory for Boolean algebras of projections}, Israel J.\ Math.\ \textbf{4} (1966), 217--224.
\bibitem{W1} A.~W.~Wickstead, \emph{Extremal structure of cones of operators}, Quart.\ J.\ Math.\ Oxford Ser.~(2) \textbf{32} (1981), 239--253.
\end{thebibliography}
\end{document}